\documentclass[10pt]{article}
\usepackage{amsfonts}
\usepackage[leqno]{amsmath}
\usepackage{graphicx}
\usepackage{latexsym}
\usepackage{amsmath,amsfonts,amssymb,amsthm,mathrsfs,euscript,makeidx,color}
\usepackage{enumerate}
\usepackage{bbm}

\usepackage{tikz}
\usetikzlibrary{positioning,arrows,calc}

\allowdisplaybreaks[1]
\usepackage{multirow}

\def\sqr#1#2{{\vcenter{\vbox{\hrule height.#2pt
				\hbox{\vrule width.#2pt height#1pt \kern#1pt \vrule width.#2pt}
				\hrule height.#2pt}}}}
\def\signed #1{{\unskip\nobreak\hfil\penalty50
		\hskip2em\hbox{}\nobreak\hfil#1
		\parfillskip=0pt \finalhyphendemerits=0 \par}}
\def\endpf{\signed {$\sqr69$}}
\def\Prob{\mathsf{P}}

\def\3n{\negthinspace \negthinspace \negthinspace }
\def\2n{\negthinspace \negthinspace }
\def\1n{\negthinspace }
\def\bel{\begin{equation}\label}
\def\dbA{\mathbb{A}}
\def\dbB{\mathbb{B}}
\def\dbC{\mathbb{C}}
\def\dbD{\mathbb{D}}
\def\dbE{\mathbb{E}}
\def\dbF{\mathbb{F}}
\def\dbG{\mathbb{G}}

\def\dbK{\mathbb{K}}
\def\dbL{\mathbb{L}}
\def\dbM{\mathbb{M}}

\def\dbP{\mathbb{P}}
\def\dbQ{\mathbb{Q}}
\def\dbR{\mathbb{R}}
\def\dbS{\mathbb{S}}

\def\sP{\mathscr{P}}

\def\sU{\mathscr{U}}

\def\fD{\mathfrak{D}}

\def\ds{\displaystyle}

\def\ns{\noalign{\ss}}
\def\a{\alpha}
\def\b{\beta }

\def\d{\delta}
\def\e{\varepsilon}

\def\m{\mu}

\def\si{\sigma}
\def\t{\tau}
\def\f{\varphi}

\def\i{\infty}
\def\O{\Omega}
\def\cB{{\cal B}}

\def\cD{{\cal D}}

\def\cF{{\cal F}}

\def\cL{{\cal L}}

\def\cS{{\cal S}}

\def\cX{{\cal X}}
\def\cY{{\cal Y}}

\def\BF{{\bf F}}
\def\BG{{\bf G}}

\def\BM{{\bf M}}

\def\BQ{{\bf Q}}
\def\BR{{\bf R}}
\def\BS{{\bf S}}

\def\Bg{{\bf g}}

\def\Bq{{\bf q}}
\def\Br{{\bf r}}

\def\O{\Omega}

\def\no{\noindent}

\def\ss{\smallskip}
\def\ms{\medskip}
\def\bs{\bigskip}
\def\q{\quad}
\def\qq{\qquad}

\def\h1{\outline{$1$}}

\def\hh1{\outline{$1$}}
\def\hh2{\outline{$2$}}
\def\hh3{\outline{$3$}}
\def\hh4{\outline{$4$}}
\def\hh5{\outline{$5$}}
\def\hh6{\outline{$6$}}
\def\hh7{\outline{$7$}}
\def\hh8{\outline{$8$}}
\def\hh9{\outline{$9$}}
\def\hh0{\outline{$0$}}

\newcommand{\ThSpace}{\boldsymbol{\Theta}}

\def\lan{{\langle}}
\def\ran{{\rangle}}

\def\h{\widehat}

\def\les{\leqslant}
\def\ges{\geqslant}

\def\({\Big (}
\def\){\Big )}
\def\[{\Big[}
\def\]{\Big]}
\def\lan{\langle}
\def\ran{\rangle}

\def\bde{\begin{definition}\label}
	\def\ede{\end{definition}}
\def\bel{\begin{equation}\label}
		\def\ee{\end{equation}}
	\def\bt{\begin{theorem}\label}
		\def\et{\end{theorem}}
	\def\bc{\begin{corollary}\label}
		\def\ec{\end{corollary}}
	\def\bl{\begin{lemma}\label}
		\def\el{\end{lemma}}
	\def\bp{\begin{proposition}\label}
		\def\ep{\end{proposition}}
	\def\bex{\begin{example}\label}
		\def\ex{\end{example}}
	\def\bas{\begin{assumption}}
		\def\eas{\end{assumption}}
	\def\br{\begin{remark}\label}
		\def\er{\end{remark}}
	\def\ba{\begin{array}}
		\def\ea{\end{array}}
	\def\ed{\end{document}}

\def\rf{\eqref}

\def\square#1{\vbox{\hrule\hbox{\vrule height#1%
			\kern#1\vrule}\hrule}}
\def\rectangle#1#2{\vbox{\hrule\hbox{\vrule height#1%
			\kern#2\vrule}\hrule}}

\font\tenbb=msbm10 \font\sevenbb=msbm7 \font\fivebb=msbm5

\newfam\bbfam
\scriptscriptfont\bbfam=\fivebb \textfont\bbfam=\tenbb
\scriptfont\bbfam=\sevenbb

\newtheorem{theorem}{Theorem}[section]
\newtheorem{corollary}[theorem]{Corollary}

\newtheorem{lemma}[theorem]{Lemma}
\newtheorem{proposition}[theorem]{Proposition}

\theoremstyle{definition}
\newtheorem{definition}[theorem]{Definition}

\newtheorem{remark}[theorem]{Remark}

\newtheorem{example}[theorem]{Example}

\makeatletter

\@addtoreset{equation}{section}
\makeatother

\usepackage{xcolor}
\makeatletter

\input pdf-trans
\newbox\qbox
\def\usecolor#1{\csname\string\color@#1\endcsname\space}
\newcommand\bordercolor[1]{\colsplit{1}{#1}}
\newcommand\fillcolor[1]{\colsplit{0}{#1}}
\newcommand\outline[1]{\leavevmode%
	\def\maltext{#1}%
	\setbox\qbox=\hbox{\maltext}%
	\boxgs{Q q 2 Tr \thickness\space w \fillcol\space \bordercol\space}{}%
	\copy\qbox%
}
\makeatother
\newcommand\colsplit[2]{\colorlet{tmpcolor}{#2}\edef\tmp{\usecolor{tmpcolor}}%
	\def\tmpB{}\expandafter\colsplithelp\tmp\relax%
	\ifnum0=#1\relax\edef\fillcol{\tmpB}\else\edef\bordercol{\tmpC}\fi}
\def\colsplithelp#1#2 #3\relax{%
	\edef\tmpB{\tmpB#1#2 }%
	\ifnum `#1>`9\relax\def\tmpC{#3}\else\colsplithelp#3\relax\fi
}
\bordercolor{black}
\fillcolor{white}
\def\thickness{.3}

\def\hTh{\ensuremath{\mathord{\mathchoice
  {\outline{$\Theta$}}%
  {\outline{$\Theta$}}%
  {\hbox{\scalebox{0.75}{\outline{$\Theta$}}}}%
  {\hbox{\scalebox{0.50}{\outline{$\Theta$}}}}}}}

\providecommand{\MFrev}{\color{blue}}

\begin{document}

\title{\bf Mean-Field Stochastic Linear-Quadratic Control Problems with
Random Coefficients: An Operator-Theoretic Lyapunov--Riccati Framework}


	\author{Qingmeng Wei\footnote{School of Mathematical Sciences, Northeast Normal University, Changchun 130024, China; email: {\tt weiqm100@nenu.edu.cn}. This author  is supported by  the National Key R\&D Program of China (No. 2023YFA1009002),  the
National Natural Science Foundation of China (No. 12371443) and the Changbai
Talent Program of Jilin Province.} ~~~\text{ and }~~~
Jiongmin Yong\footnote{Department of Mathematics, University of Central Florida, Orlando, FL 32816, USA; email: {\tt jiongmin.yong@ucf.edu}. This author is supported in part by NSF Grant DMS-2305475.} }
	
\maketitle


\no\bf Abstract: \rm
This paper investigates the open-loop and closed-loop
solvability of mean-field stochastic linear-quadratic
(LQ) optimal control problems with random coefficients,
allowing random matrix weights both inside and outside
the expectations of the state and control processes.
In such problems, the marginal distributions of the
state and control alone need not determine the
mean-field terms, and the classical mean--centered
decomposition approach is no longer applicable
in general.
We therefore embed these problems in a more
general framework of stochastic LQ control with
bounded operator coefficients acting on spaces of
random variables and stochastic processes.
The operators are local in time but possibly
nonlocal in the probability variable.
Due to such nonlocality, the classical It\^o formula
cannot, in general, be applied directly to the
associated quadratic forms, and the mixed and
quadratic contributions arising from the diffusion
term need to be characterized separately from the
value operator.
For this purpose, generalized operator-valued backward
equations are introduced, together with a transposition
solution theory that distinguishes the value operator,
the mixed diffusion response, and the pure diffusion
response.

On this basis, we develop an operator-theoretic
Lyapunov--Riccati framework.
Under suitable positivity conditions, we characterize
closed-loop solvability through generalized Lyapunov
equations and a feedback stationarity condition.
Under appropriate diffusion compatibility conditions,
we further establish a Riccati-type characterization
of closed-loop solvability and construct optimal
feedback strategies that are independent of the
initial pair.
These strategies yield explicit closed-loop
representations of open-loop optimal controls.
The global well-posedness of the generalized
Riccati equation is established by policy iteration
under a suitable structural condition.
The theory thus developed recovers the classical
coupled matrix Riccati equations for mean-field LQ
problems with deterministic coefficients.
For randomly weighted mean-field models, we derive
explicit representations of open-loop optimal
controls in terms of the optimal state and adjoint
processes and characterize closed-loop solvability
through a feedback stationarity condition.

\ms


\ms

\no\bf AMS Mathematics Subject Classification. \rm
93E20, 49N10, 49N80, 49N35.

\section{Introduction}

In large populations, individual agents often
interact through aggregate quantities such as
the average state or control.
The McKean--Vlasov formulation captures such
interactions by allowing the dynamics and cost
of a representative agent to depend on the
marginal distributions of the state and the
control or on their joint distribution.
Carmona and Delarue give a systematic account
of the probabilistic theory of mean-field games
and control in their two-volume monograph.
The first volume \cite{Carmona-Delarue 2018 I}
covers, among other topics, mean-field forward-backward
stochastic differential equations (FBSDEs) and
differential calculus on Wasserstein space,
while the second volume
\cite{Carmona-Delarue 2018 II} treats random
environments, common noise, and master equations.
In mean-field stochastic control problems,
the coefficients of the state equation and
the cost functional may themselves be random.
In this paper, we consider such problems in
the linear--quadratic (LQ) setting and investigate
the existence and construction of optimal
feedback strategies.

Early studies of LQ control include
\cite{Bellman-Glicksberg-Gross 1958,Kalman 1960}
in the deterministic setting and
\cite{Kushner 1962,Wonham 1968} in the stochastic
setting.
An important feature of stochastic LQ problems,
as shown in \cite{Chen-Li-Zhou 1998}, is that
well-posedness may hold even when the control
weighting matrix is indefinite.
Systematic treatments of stochastic LQ control
can be found in \cite{Yong-Zhou 1999,Sun-Yong 2023},
and the open-loop and closed-loop solvability of
such problems was studied in
\cite{Sun-Li-Yong 2016,Sun-Yong 2020}.
For stochastic LQ problems with random coefficients,
the Riccati equation takes the form of a backward
stochastic Riccati equation (BSRE), introduced by
Bismut \cite{Bismut 1976} and further studied by
Tang \cite{Tang 2003,Tang 2015}.
Under a uniform convexity condition on the cost
functional with respect to the control, Sun, Xiong,
and Yong \cite{Sun-Xiong-Yong 2021} established
the solvability of the BSRE and obtained closed-loop
representations of open-loop optimal controls.

For mean-field LQ problems with deterministic coefficients,
Yong \cite{Yong 2013} derived two coupled matrix Riccati
equations by decomposing the state and control into
their mean and centered parts. This mean--centered
decomposition approach has since played an important
role in the study of mean-field LQ control.
Further results on infinite-horizon problems and
open-loop and closed-loop solvability can be found in
\cite{Huang-Li-Yong 2015,Li-Sun-Yong 2016,Sun 2017}.
Basei and Pham \cite{Basei-Pham 2019} developed
a weak martingale approach to McKean--Vlasov
LQ control problems.
For mean-field LQ problems with random coefficients,
conditional mean-field structures were considered in
\cite{Pham 2016,Mei-Wei-Yong 2024}.
The conditional mean--centered decomposition approach
developed in \cite{Mei-Wei-Yong 2024} was further applied
to infinite-horizon problems with regime switching in
\cite{Mei-Wei-Yong 2025,Mei-Wang-Wei-Yong 2026}.
We also refer to \cite{Xiong-Xu 2025} for an extended
Lagrange multiplier approach to mean-field LQ problems
with random coefficients.

In a more general random-coefficient setting, the
mean-field terms may depend on more than the marginal
distributions of the state and control.
For example, let $H(s)$ be a random matrix representing
some individual characteristics and consider the weighted
mean $\dbE[H(s)X(s)]$.
Two random states with the same distribution may have
different weighted means, depending on their joint
distributions with $H(s)$.
Although such an interaction can be described through
the joint distribution of $(H(s),X(s))$, augmenting
the state by $H(s)$ does not, in general, yield a
Markovian system when $H(\cdot)$ is a general adapted
process.
In this paper, random matrix weights are allowed both
inside and outside the expectations of the state and
control processes.
For such problems, the classical mean--centered
decomposition approach is no longer applicable in
general.
We therefore formulate these problems in a more general
framework of stochastic LQ control with bounded operator
coefficients acting on spaces of random variables and
stochastic processes, without relying on a particular
conditional mean--centered decomposition.

A key difficulty in the present framework arises
from the fact that the operators need not act
pointwise in $\omega$.
This nonlocality limits the applicability of
some standard tools of stochastic LQ theory.
In particular, as the following example shows,
the classical It\^o formula does not, in general,
extend directly to such operators.
\begin{example}\label{ex:nonlocal-operator}\sl
Let $W(\cdot)$ be a standard one-dimensional Brownian
motion on a filtered probability space
$(\O,\cF,\dbF,\Prob)$, and define a bounded self-adjoint
operator on $L^2_{\cF_T}(\O;\dbR)$ by
$\mathcal P[\xi]:=\dbE[\xi]$, where $\dbE[\xi]$ is
identified with a constant random variable.
Note that $\mathcal P$ is the Hessian operator
associated with the quadratic functional
$\frac12|\dbE[\xi]|^2$ on $L^2_{\cF_T}(\O;\dbR)$
and is the orthogonal projection onto the subspace
of constant random variables.

Consider the state equation
$$
\mathrm{d}X(s)=\mathrm{d}W(s),\q X(0)=0.
$$
Since $X(s)=W(s)$, we have
$$
\dbE\lan\mathcal P[X(s)],X(s)\ran
=|\dbE[X(s)]|^2=0.
$$
However, formally replacing the constant matrix in
the classical It\^o formula for quadratic forms by
$\mathcal P$ would yield
$$
\mathrm{d}\big(\dbE\lan\mathcal P[X(s)],X(s)\ran\big)
=\dbE\lan\mathcal P[1],1\ran \mathrm{d}s=\mathrm{d}s,
$$
which contradicts the preceding identity.
Indeed, for any Brownian increment $\Delta W$,
$$
\mathcal P[\Delta W]=0,\q
\mathcal P[1]\Delta W=\Delta W.
$$
This discrepancy persists even though $\mathcal P$
is deterministic and independent of time.
\end{example}
In classical stochastic LQ theory, a standard
approach to deriving the Riccati equation is
to decouple the optimality system.
For the homogeneous problem, this involves
setting $\bar Y(s)=P(s)\bar X(s)$ and applying
It\^o's formula to $P(s)\bar X(s)$.
As the preceding example illustrates, the latter
step does not carry over directly to the present
operator framework.

To address this difficulty, we introduce generalized
operator-valued backward equations of Lyapunov
and Riccati type through a transposition formulation
based on SDE--BSDE duality and the Riesz
representation theorem.
Building on this formulation, we derive closed-loop
representations of open-loop optimal controls
and characterize closed-loop solvability.
Under suitable structural conditions, we further
construct feedback strategies that are optimal
for all admissible initial pairs.

We begin with a mean-field LQ model involving random
weights and then introduce the general operator
formulation.

\subsection{Motivating mean-field LQ problem}
\label{subsec:motivating-mf-lq}

Let $(\O,\cF,\dbF,\Prob  )$ be a complete filtered
probability space on which a standard one-dimensional
Brownian motion $W(\cdot)$ is defined, and let
$\dbF:=\{\cF_s\}_{s\ges0}$ be the natural filtration
of $W(\cdot)$ augmented by all the $\Prob$-null sets
in $\cF$. We denote by $\dbE$ the expectation with respect
to $\Prob$.
For a fixed finite time horizon $T>0$, consider
the following controlled mean-field stochastic
differential equation (SDE):
\bel{MFSDE}
\left\{\begin{aligned}
&\mathrm{d}X(s)
=\big(
A(s)X(s)+\widehat A(s)\dbE[\widetilde A(s)X(s)]
+B(s)u(s)+\widehat B(s)\dbE[\widetilde B(s)u(s)]+b(s)
\big)\mathrm{d}s\\
&\qq+\big(
C(s)X(s)+\widehat C(s)\dbE[\widetilde C(s)X(s)]
+D(s)u(s)+\widehat D(s)\dbE[\widetilde D(s)u(s)]+\si(s)
\big)\mathrm{d}W(s),\q s\in[t,T],\\
&X(t)=\xi,
\end{aligned}\right.
\ee
where all coefficient matrices and the inhomogeneous
terms $b(\cdot)$ and $\si(\cdot)$ are allowed to be
random and are assumed to be $\dbF$-progressively
measurable.
Here $(t,\xi)$ is the initial pair, with
$t\in[0,T]$ and
$\xi\in L^2_{\cF_t}(\O;\dbR^n)$, and $u(\cdot)$
is an admissible control belonging to
$
\sU[t,T]:=L^2_\dbF(\O;L^2(t,T;\dbR^m)).
$
Associated with the state equation \rf{MFSDE},
we consider the following quadratic cost functional
with random weighting matrices and mean-field terms:
\bel{MFCOST}
\begin{aligned}
&J(t,\xi;u(\cdot))
:={1\over2}\dbE\Big[
\lan GX(T),X(T)\ran
+2\lan X(T),\widehat G_1\dbE[\widetilde G_1X(T)]\ran
+\big\lan G_2\widehat G_2\dbE[\widetilde G_2X(T)],
\widehat G_2\dbE[\widetilde G_2X(T)]\big\ran\\
&\qq\qq\qq\qq
+2\lan g,X(T)\ran
+2\lan g_1,\widehat g_1\dbE[\widetilde g_1X(T)]\ran\\
&\qq\qq\qq
+\int_t^T\Big(
\lan QX,X\ran
+2\big\lan Q_1X,\widehat Q_1\dbE[\widetilde Q_1X]\big\ran
+\big\lan Q_2\widehat Q_2\dbE[\widetilde Q_2X],
\widehat Q_2\dbE[\widetilde Q_2X]\big\ran\\
&\qq\qq\qq\qq+2\lan SX,u\ran
+2\big\lan S_1\widehat S_1\dbE[\widetilde S_1X],u\big\ran
+2\big\lan S_2X,\widehat S_2\dbE[\widetilde S_2u]\big\ran
+2\big\lan S_3\widehat S_3\dbE[\widetilde S_3X],
\widehat S_4\dbE[\widetilde S_4u]\big\ran\\
&\qq\qq\qq\qq+\lan Ru,u\ran
+2\big\lan R_1u,\widehat R_1\dbE[\widetilde R_1u]\big\ran
+\big\lan R_2\widehat R_2\dbE[\widetilde R_2u],
\widehat R_2\dbE[\widetilde R_2u]\big\ran
\\
&\qq\qq\qq\qq+2\lan q,X\ran
+2\big\lan q_1,\widehat q_1\dbE[\widetilde q_1X]\big\ran+2\lan r,u\ran
+2\big\lan r_1,\widehat r_1\dbE[\widetilde r_1u]\big\ran
\Big)\mathrm{d}s\Big],
\end{aligned}
\ee
where the time argument $s$ is suppressed in the
running integrand.
All matrices and vectors are of compatible dimensions.
The terminal weighting matrices and vectors are
$\cF_T$-measurable, and the running weighting
matrices and vectors are $\dbF$-progressively
measurable.
The precise boundedness and integrability conditions
will be specified in Section~\ref{sec:mf-application}.

We formulate the following mean-field LQ control
problem.

\ms

\no{\bf Problem (MF-LQ).}
Given  an initial pair $(t,\xi)$, find an admissible
control $\bar u(\cdot)\in\sU[t,T]$ such that
$$
J(t,\xi;\bar u(\cdot))
=\inf_{u(\cdot)\in\sU[t,T]}J(t,\xi;u(\cdot)),
$$
where the state equation and cost functional
are given by \rf{MFSDE} and \rf{MFCOST},
respectively.

\ms

Problem (MF-LQ) reduces to a classical stochastic LQ
problem with random coefficients when the mean-field
terms are absent, and to the usual mean-field LQ
problem when all coefficients are deterministic.
In the latter case, the classical mean--centered
decomposition approach is based on the orthogonal
decompositions
$$
X=(X-\dbE[X])+\dbE[X],\q
u=(u-\dbE[u])+\dbE[u],
$$
which lead to a coupled system consisting of an
SDE for the centered state and an ODE for the
mean state. This forms the basis of the coupled
Riccati theory developed in
\cite{Yong 2013,Li-Sun-Yong 2016,Sun 2017}.

For mean-field LQ problems with random coefficients,
however, we have
$$
\dbE[AX]
=\dbE[A(X-\dbE[X])]+\dbE[A]\dbE[X],
$$
where the first term on the right-hand side need
not vanish. Thus, the classical mean--centered
decomposition approach is no longer directly
applicable in general.

For mean-field LQ problems with a suitable filtration
and coefficient structure, a conditional mean--centered
decomposition approach was developed in
\cite{Mei-Wei-Yong 2024} and further applied in
\cite{Mei-Wei-Yong 2025,Mei-Wang-Wei-Yong 2026}.
In these works, the mean-field terms are described
by conditional expectations with respect to a
subfiltration.
An alternative approach, based on an extended
Lagrange multiplier method, was developed in
\cite{Xiong-Xu 2025} for mean-field LQ problems
with random coefficients.
The resulting Riccati-based representation of the
optimal control, however, depends on the optimal
mean trajectory and Lagrange multiplier associated
with the given initial pair.
An operator approach to mean-field LQ problems
with randomly weighted expectations was developed
in \cite{Wei-Yong-Yu 2019}, allowing random matrix
weights both inside and outside the expectations.
Open-loop solvability was characterized in terms
of an FBSDE with operator coefficients and a
convexity condition on the cost functional.
The corresponding closed-loop solvability was not
addressed therein.

The present paper continues this line of research.
Our main concern is whether and under what conditions
Problem (MF-LQ) admits an optimal feedback strategy
independent of the initial pair, without relying
on a mean--centered decomposition or introducing
an auxiliary filtration for conditional decomposition.
To this end, we develop an operator-theoretic
Lyapunov--Riccati framework for closed-loop
representations of open-loop optimal controls,
the characterization of closed-loop solvability,
and the construction of optimal feedback strategies.

\subsection{The general operator framework}

We now formulate Problem (MF-LQ) in terms of operators
acting on spaces of random variables and stochastic
processes.
The coefficient terms in \rf{MFSDE} can be represented
by operators of the form
$$
\dbM[\f(\cdot)](s)
=M(s)\f(s)+\widehat M(s)
\dbE[\widetilde M(s)\f(s)],\q M=A,B,C,D.
$$
Similar operator representations are available
for the weighting terms in \rf{MFCOST}.

The operator formulation also accommodates other
mean-field interaction structures. For instance,
one may consider
$$
\dbM[X(\cdot)](s)
=M(s)X(s)+\int_\a^\b
\widehat M(s,\theta)
\dbE[\widetilde M(s,\theta)X(s)]\m(\mathrm{d}\theta),
$$
where $\m$ is a nonnegative Radon measure on
a compact interval $[\a,\b]$.
Taking $\m$ to be a Dirac measure or a finite sum
of Dirac measures recovers individual expectation-type
terms or their finite sums, respectively.
More generally, the parameter $\theta$ indexes
a family of population statistics
$\dbE[\widetilde A(s,\theta)X(s)]$, whose contributions
to the state dynamics are weighted by
$\widehat A(s,\theta)$.
The corresponding interaction-kernel representation
and adjoint formula are given in
Section~\ref{sec:mf-application}.

These observations lead us to consider stochastic
LQ problems with the general operator-coefficient
state equation
$$
\left\{\begin{aligned}
&\mathrm{d}X(s)
=\big(\dbA[X(\cdot)](s)+\dbB[u(\cdot)](s)+b(s)\big)\mathrm{d}s +\big(\dbC[X(\cdot)](s)+\dbD[u(\cdot)](s)
+\si(s)\big)\mathrm{d}W(s),\q s\in[t,T],\\
&X(t)=\xi,
\end{aligned}\right.
$$
and a quadratic cost functional involving bounded
weighting operators $\dbG,\dbQ,\dbS,\dbR$ and
appropriate linear weighting terms.
The resulting stochastic LQ problem with operator
coefficients, referred to as Problem (OLQ), is
formally introduced in Section~\ref{sec:operator-lq}.

In \cite{Wei-Yong-Yu 2019}, the coefficient operators
are formulated at each fixed time on spaces of
square-integrable random variables.
For the study of closed-loop solvability, we formulate
the coefficient and running weighting operators
directly on stochastic process spaces, so that their
restrictions to different time intervals can be
handled within the same framework.
To this end, these operators are required to be
time-local, in the sense that
$
\dbM[\mathbf{1}_I(\cdot)\f(\cdot)]
=\mathbf{1}_I(\cdot)\dbM[\f(\cdot)]
$
for every deterministic time subinterval $I$.
This property ensures that the restrictions of
the operators to time subintervals are well defined,
while allowing nonlocality in the probability variable.

Within this framework, an operator feedback strategy
is given by a pair $(\hTh,v(\cdot))$, which generates
a control of the form
$
u(\cdot)=\hTh[X(\cdot)]+v(\cdot),
$
where $\hTh$ is a bounded time-local operator
from the state process space to the control process
space, and $v(\cdot)$ is an admissible control process.
Unlike an open-loop optimal control associated
with a prescribed initial pair, a closed-loop
optimal strategy $(\hTh,v(\cdot))$ on $[t,T]$
is required to be independent of the initial state.
Moreover, its restriction to any subinterval
$[s,T]\subseteq[t,T]$ is required to generate an
optimal control for every admissible initial state
at time $s$.
The time-locality of the operators thus provides
the structural basis for formulating and studying
closed-loop solvability.

\subsection{Main results and contributions}

In stochastic LQ theory, Lyapunov and Riccati
equations play fundamental roles in the
characterization and construction of optimal
feedback strategies. For finite-dimensional
problems, we refer to
\cite{Yong-Zhou 1999,Tang 2003,Tang 2015,
Sun-Xiong-Yong 2021}.
For infinite-dimensional stochastic LQ problems
with random coefficients, L\"u and Zhang
\cite{Lv-Zhang 2024} developed a transposition
solution theory for operator-valued backward
stochastic Riccati equations and established
its connection with optimal feedback operators.
L\"u and Wang \cite{Lv-Wang 2023} further developed
this theory under a contraction semigroup assumption
by characterizing optimal feedback operators
in terms of operator-valued backward stochastic
Lyapunov equations and a feedback stationarity
condition.
In these works, the coefficient and value
operators act pointwise in the probability
variable on a fixed state space.

In the present framework, the operators act
directly on spaces of random variables and
stochastic processes and may be nonlocal in
the probability variable.
In particular, the value operator at time $s$
acts on $L^2_{\cF_s}(\O;\dbR^n)$ and need not
admit a pointwise random-matrix representation.
As illustrated in Example~\ref{ex:nonlocal-operator},
such nonlocality introduces an essential difficulty
in characterizing the diffusion contributions
through the classical It\^o formula for quadratic
forms.

This motivates the introduction of a generalized
operator-valued backward equation, denoted by
{\bf(GOBE)}, whose solution is defined through
a transposition identity involving a triple of
operator families $(\dbP,\dbL,\dbK)$.
The roles of these three components in the
transposition identity \rf{ob-transposition}
are as follows:
\begin{itemize}
\item
$\dbP$ represents the quadratic form associated
with homogeneous forward trajectories and
characterizes the contributions of the drift inputs;

\item
$\dbL$ characterizes the mixed contributions
between the diffusion inputs and the initial
states or drift inputs;

\item
$\dbK$ characterizes the quadratic contributions
of the diffusion inputs.
\end{itemize}
Neither an operator-valued semimartingale
representation nor an operator-valued stochastic
integral is required in this transposition
formulation.
A comparison with the transposition formulation
in the pointwise operator setting is given in
Remark~\ref{classical-framework}.

 We develop two classes of generalized operator-valued
backward equations, which play the respective roles
of Lyapunov and Riccati equations in classical
stochastic LQ theory.

\ms

\no{\rm (i)} {\it Lyapunov-type generalized
operator-valued backward equations.}
For a prescribed feedback operator $\hTh$, define
the associated closed-loop coefficient and weighting
operators by
$$
\widehat{\dbA}^{\hTh}:=\dbA+\dbB\hTh,\q
\widehat{\dbC}^{\hTh}:=\dbC+\dbD\hTh,\q
\widehat{\dbQ}^{\hTh}:=\dbQ+\dbS^*\hTh
+\hTh^*\dbS+\hTh^*\dbR\hTh.
$$
The linear {\bf(GOBE)} associated with
$(\widehat{\dbA}^{\hTh},\widehat{\dbC}^{\hTh};
\dbG,\widehat{\dbQ}^{\hTh})$, denoted by
$\text{\bf(GOBE)}_{\hTh}$, plays the role of
the classical Lyapunov equation for the system
under the prescribed feedback operator.

We establish the well-posedness of linear
{\bf(GOBE)}  in the sense of generalized
transposition solutions, together with
representation formulas, duality relations,
and stability estimates.
On the basis of this linear theory, we obtain
a necessary and sufficient characterization
of closed-loop solvability under {\bf(H1)--(H3)}.
More precisely, Problem (OLQ) is closed-loop
solvable on $[t,T]$ if and only if there exists
a feedback operator $\hTh\in\ThSpace[t,T]$ such
that the unique generalized transposition solution
$(\dbP^{\hTh},\dbL^{\hTh},\dbK^{\hTh})$
to $\text{\bf(GOBE)}_{\hTh}$ satisfies the
generalized feedback stationarity condition
\rf{generalized-feedback-stationary} along the
homogeneous closed-loop trajectories for all
admissible initial pairs.
Moreover, all closed-loop optimal strategies
and the associated value functions are characterized
in terms of such solutions
(see Theorems~\ref{closed-loop-characterization}
and~\ref{closed-loop-representation}).

An important feature of this characterization
is that no additional diffusion compatibility
conditions are required.
However, the generalized feedback stationarity
condition is imposed along homogeneous closed-loop
trajectories, which themselves depend on the
unknown feedback operator.
Consequently, it does not directly yield an
explicit formula for the optimal feedback operator
on the entire state process space.
This motivates the development of a Riccati-type
theory.

 \ms

\no{\rm (ii)} {\it Riccati-type generalized operator-valued
backward equations.}
The derivation of a Riccati-type equation requires
an appropriate representation of the control-dependent
diffusion contributions in the generalized transposition
identity. Since these contributions cannot, in general,
be expressed directly through the value operator
$\dbP$, we introduce a prescribed diffusion-weight
mapping
$
\fD:\sP[0,T]\to\sP[0,T],
$
which is bounded, positive, linear and compatible
with restrictions to time subintervals.
For the control-dependent diffusion contributions,
we use $\fD(\dbP)\dbC$ and $\fD(\dbP)$ as the
effective mixed and quadratic diffusion weights,
respectively.

For $M\in\sP[0,T]$, define the effective weighting
operators
$$
\widetilde{\dbR}(M)
:=\dbR+\dbD^*\fD(M)\dbD,\q
\widetilde{\dbS}(M)
:=\dbB^*M+\dbD^*\fD(M)\dbC+\dbS.
$$
Whenever $\widetilde{\dbR}(M)$ is uniformly
positive, define the Riccati-type generator
$$
\BF(M):=\dbQ-\widetilde{\dbS}(M)^*
\widetilde{\dbR}(M)^{-1}\widetilde{\dbS}(M).
$$
The {\bf(GOBE)} associated with
$(\dbA,\dbC;\dbG,\BF(\dbP))$ is referred to as
the Riccati-type generalized operator-valued
backward equation, denoted by
$\text{\bf(GOBE)}_{\rm Ric}$.
The corresponding candidate  feedback operator is given by
\bel{intro-optimal-feedback}
\bar{\hTh}
:=-\widetilde{\dbR}(\dbP)^{-1}
\widetilde{\dbS}(\dbP).
\ee

Although the Riccati-type generator depends only
on the value operator $\dbP$, the generalized
transposition solution still consists of the
triple $(\dbP,\dbL,\dbK)$.
The connection between the Riccati-type equation
and optimal feedback strategies relies on
appropriate compatibility conditions relating
the diffusion contributions characterized by
$\dbL$ and $\dbK$ to the prescribed diffusion
weight $\fD(\dbP)$.
Under {\bf(H1)--(H3)}, the main results concerning
$\text{\bf(GOBE)}_{\rm Ric}$ are summarized as follows.

\begin{itemize}
\item
{\it Closed-loop representations of open-loop
optimal controls.}
Suppose that $\text{\bf(GOBE)}_{\rm Ric}$ admits
a generalized transposition solution satisfying
the diffusion compatibility condition {\bf(RC)}.
Then the unique open-loop optimal control admits
a closed-loop representation
$
\bar u(\cdot)=\bar{\hTh}[\bar X(\cdot)]
+\bar v(\cdot),
$
where both the feedback operator $\bar{\hTh}$
and the additional control $\bar v(\cdot)$
are independent of the initial pair.
Explicit formulas for the feedback operator,
the additional control, and the associated
value function are obtained
(see Proposition~\ref{ol-feedback-riccati}).

\item
{\it Riccati characterization of closed-loop
solvability.}
A generalized transposition solution to
$\text{\bf(GOBE)}_{\rm Ric}$ satisfying {\bf(RC)}
yields a closed-loop optimal strategy for Problem
(OLQ), together with a completion-of-squares
identity and a value function representation.
Conversely, if Problem (OLQ) is closed-loop solvable
and ${\bf(RC)}_{\bar{\hTh}}$ holds for an optimal
feedback operator $\bar{\hTh}$, then
$\text{\bf(GOBE)}_{\rm Ric}$ admits a unique
generalized transposition solution satisfying
{\bf(RC)}.
In both cases, the optimal feedback operator
is given by \rf{intro-optimal-feedback}
(see Theorems~\ref{closed-loop-explicit}
and~\ref{ob-policy-riccati-necessity}).

\item
{\it Global well-posedness via policy iteration.}
Under the structural condition {\bf(PI)}, which
ensures diffusion compatibility at each step
of the policy iteration, we establish the
global existence and uniqueness of the generalized
transposition solution to
$\text{\bf(GOBE)}_{\rm Ric}$.
The resulting solution satisfies {\bf(RC)}
and yields a closed-loop optimal strategy on
$[0,T]$, without assuming closed-loop solvability
in advance.
\end{itemize}

Thus, the Lyapunov-type theory provides a
necessary and sufficient characterization of
closed-loop solvability without additional
diffusion compatibility conditions, while the
Riccati-type theory further provides a constructive
approach to determining optimal feedback operators
on the entire state process space under suitable
structural conditions.
Together, they constitute an operator-theoretic
Lyapunov--Riccati framework for stochastic LQ
control problems with nonlocal operator coefficients.

\subsection{Applications to mean-field LQ problems}

We now return to the mean-field LQ problems that
motivated the operator formulation and present
some consequences of the Lyapunov--Riccati theory
developed above.

\ms

\no{\rm (i)} {\it Mean-field LQ problems with
deterministic coefficients.}
For mean-field LQ problems with deterministic
coefficients, an appropriate choice of the
diffusion-weight mapping reduces the generalized
Riccati equation to the classical system of two
coupled matrix Riccati equations under
{\bf(H1)--(H3)}, without further assumptions.

In this setting, the value operator and the
diffusion-weight operator take the respective
forms
$$
\begin{aligned}
&\dbP[\f(\cdot)](s)
=P_1(s)\f(s)+(P_2(s)-P_1(s))\dbE[\f(s)],\\
&\fD(\dbP)[\f(\cdot)](s)=P_1(s)\f(s),
\end{aligned}
$$
where $P_1$ and $P_2$ are deterministic symmetric
matrix-valued functions satisfying the classical
coupled Riccati equations.

The value operator thus involves both $P_1$ and
$P_2$, whereas the quadratic diffusion contributions
are weighted solely by $P_1$.
This illustrates the role of the diffusion-weight
mapping in the operator formulation. In particular,
replacing $\fD(\dbP)$ by $\dbP$ would not, in general,
recover the classical coupled Riccati equations.

\ms

\no{\rm (ii)} {\it Mean-field LQ problems with
random coefficients.}
The general theory developed above applies to
Problem (MF-LQ) introduced in
Section~\ref{subsec:motivating-mf-lq}, as well as
to mean-field models with Radon-measure kernels,
provided that the associated operators satisfy
the corresponding assumptions.

For the expectation-type model in Problem (MF-LQ),
we obtain the following results under {\bf(H4)--(H6)}.
\begin{itemize}
\item
{\it Finite-dimensional inversion.}
The nonlocal part of the control weight has
finite rank at almost every time. This allows us
to express $\dbR^{-1}$ in terms of $R(s)^{-1}$
and the inverse of a deterministic matrix
associated with the weighted expectations.

\item
{\it Optimal controls and feedback stationarity.}
The inverse formula yields an explicit representation
of the unique open-loop optimal control in terms
of the optimal state and adjoint processes, as well
as a concrete form of the feedback stationarity
condition in terms of the original random matrix
coefficients and weighted expectations.

\item
{\it Riccati equation and optimal feedback strategies.}
For a prescribed diffusion-weight mapping, we
write the generalized Riccati equation in
transposition form. A solution satisfying {\bf(RC)}
yields an optimal feedback strategy expressed in
terms of the original coefficients and weighted
expectations.
\end{itemize}

The rest of this paper is organized as follows.
Section~\ref{sec:operator-sde-bsde} establishes the well-posedness of SDEs
and BSDEs with operator coefficients.
Section~\ref{sec:operator-lq} formulates stochastic LQ problems within
the general operator framework and introduces
the notions of open-loop and closed-loop solvability.
Section~\ref{sec:open-loop-solvability} investigates open-loop solvability through
the associated FBSDEs.
Section~\ref{sec:operator-backward} introduces generalized operator-valued
backward equations and develops the linear
generalized transposition theory.
Section~\ref{sec:open-loop-feedback} investigates closed-loop representations
of open-loop optimal controls.
Section~\ref{sec:closed-loop-solvability} characterizes closed-loop solvability,
develops the Riccati-type theory and establishes
its global well-posedness under additional structural
conditions.
 Section 8 recovers the coupled matrix Riccati equations for deterministic mean-field coefficients.
In Section~\ref{sec:mf-application},  we  apply the preceding results to
mean-field LQ problems with random coefficients.
Finally, Section~\ref{sec:conclusion} concludes the research.

 \section{SDEs and BSDEs with operator coefficients}\label{sec:operator-sde-bsde}
For Banach spaces $\cX$ and $\cY$, let
$\cL(\cX;\cY)$ denote the Banach space of bounded
linear operators from $\cX$ to $\cY$, equipped
with the operator norm
$$
\|M\|_{\cL(\cX;\cY)}
:=\sup_{\|x\|_{\cX}\les1}\|Mx\|_{\cY}.
$$
We write $\cL(\cX):=\cL(\cX;\cX)$.
When $\cX$ is a Hilbert space, $\cS(\cX)$ denotes
the space of bounded self-adjoint operators on $\cX$.
Fix $T>0$. Let $\mathbb H$ be a finite-dimensional normed
space with norm $|\cdot|_{\mathbb H}$, and let
$1\les p,q\les\infty$. For $0\les t<s\les T$, we introduce
the following spaces, with the norms below written for
finite exponents.

\begin{itemize}
  \item $L^p_{\cF_t}(\O;\mathbb H)$ denotes the space of
  $\cF_t$-measurable $\mathbb H$-valued random variables
  $\xi$ with
  $\ds
  \|\xi\|_{L^p_{\cF_t}(\O;\mathbb H)}
  :=\big(\dbE|\xi|_{\mathbb H}^p\big)^{\frac{1}{p}}<\infty.
  $

  \item $L^p_\dbF(\O;L^q(t,s;\mathbb H))$ denotes the space
  of $\dbF$-progressively measurable $\mathbb H$-valued
  processes $X$ on $[t,s]$ with
  $$
  \|X\|_{L^p_\dbF(\O;L^q(t,s;\mathbb H))}
  :=\Big\{\dbE\Big(\int_t^s |X(r)|_{\mathbb H}^q\,\mathrm{d}r
  \Big)^{\frac{p}{q}}\Big\}^{\frac{1}{p}}<\infty.
  $$

  \item $L^p_\dbF(\O;C([t,s];\mathbb H))$ denotes the space
  of $\dbF$-adapted $\mathbb H$-valued processes $X$
  on $[t,s]$ with almost surely continuous paths and
  $$
  \|X\|_{L^p_\dbF(\O;C([t,s];\mathbb H))}
  :=\Big(\dbE\[\sup_{r\in[t,s]}|X(r)|_{\mathbb H}^p\]
  \Big)^{\frac{1}{p}}<\infty.
  $$
\end{itemize}
When $p=\infty$ or $q=\infty$, the corresponding norms
are defined using the usual essential-supremum convention.
In particular,
$$
\|X\|_{L^\infty_\dbF(\O;L^2(t,s;\mathbb H))}
:=\mathop{\rm ess\,sup}_{\omega\in\O}
\Big(\int_t^s|X(r,\omega)|_{\mathbb H}^2\,\mathrm{d}r\Big)^{\frac{1}{2}}.
$$

Let $I\subseteq[0,T]$ be a deterministic time interval.
A linear operator $M$ between stochastic process
spaces on $I$ is called {\it time-local} if
$
M[\mathbf{1}_J(\cdot)X(\cdot)]
=\mathbf{1}_J(\cdot)M[X(\cdot)]
$
for every deterministic subinterval $J\subseteq I$
and every process $X(\cdot)$ in its domain, with both sides well defined in the target
process space.
Here $\mathbf{1}_J$ denotes the indicator function
of $J$, and the equality is understood in the
target process space.
This property ensures that $M$ is compatible
with restrictions to time subintervals.
Unless explicitly stated otherwise, the coefficient
operators $\dbA,\dbB,\dbC,\dbD$, the running
weighting operators $\dbQ,\dbS,\dbR$, and all
admissible linear feedback operators are assumed
to be time-local.

For a bounded time-local operator $M$ acting on
process spaces over $I$ and any deterministic
subinterval $J\subseteq I$, its restriction $M|_J$
is well defined by extending the input process
by zero outside $J$, applying $M$, and restricting
the resulting process to $J$. Moreover,
\bel{time-local}
\|M|_J\|\les\|M\|.
\ee
 Restriction commutes with addition and composition
of compatible bounded time-local operators, and
with bounded inverses whenever they exist.
On the corresponding $L^2$ Hilbert spaces, it also
commutes with taking adjoints.
We use the same notation for an operator and its
restrictions unless otherwise specified.

For any $0\les a<b\les T$, define
$$
\sP[a,b]
:=\big\{
M\in\cS\big(L^2_\dbF(\O;L^2(a,b;\dbR^n))\big)
\mid M\ \hbox{is time-local}
\big\}.
$$
Since both self-adjointness and time-locality
are preserved under convergence in the operator
norm, $\sP[a,b]$ is a closed subspace of
$\cL\big(L^2_\dbF(\O;L^2(a,b;\dbR^n))\big)$
and hence a Banach space under the operator norm.
Moreover, restriction and zero extension yield,
respectively,
$$
\begin{aligned}
&M\in\sP[0,T]
\quad\Longrightarrow\quad
M|_{[a,b]}\in\sP[a,b],\\
&M\in\sP[a,b]
\quad\Longrightarrow\quad
\widetilde M\in\sP[0,T],\q
\|\widetilde M\|=\|M\|,
\end{aligned}
$$
where $\widetilde M$ denotes the zero extension
of $M$ from $[a,b]$ to $[0,T]$.

\subsection{SDEs with operator coefficients}

For any $t\in[0,T]$ and any $\cF_t$-measurable
$\dbR^n$-valued random variable $\xi$, consider
the following linear SDE with operator coefficients:
\bel{operator-SDE}
\left\{\3n\ba{ll}
\ns\ds
\mathrm{d}X(s)=\big(\dbA[X(\cdot)](s)+b(s)\big)\mathrm{d}s
+\big(\dbC[X(\cdot)](s)+\si(s)\big)\mathrm{d}W(s),
\q s\in[t,T],\\
\ns\ds X(t)=\xi.
\ea\right.
\ee
Here, $\dbA$ and $\dbC$ are time-local linear
operators acting on stochastic process spaces,
but need not act pointwise in the probability
variable.
We impose the following assumption.

\ms

\no{\bf(H1)}$_p$ Let $p\in[2,\i)$ and suppose that
$
\dbA,\dbC\in
\cL\big(L^p_\dbF(\O;L^2(0,T;\dbR^n))\big).
$

\ms
For $p=2$, we simply write {\bf(H1)}.
Under {\bf(H1)}$_p$, by
\eqref{time-local}, for any $0\les t<\tau\les T$,
$\dbM=\dbA,\dbC$, and
$\f(\cdot)\in L^p_\dbF(\O;L^2(t,\tau;\dbR^n))$,
we have
\bel{M-f}
\begin{aligned}
&\dbE\Big(\int_t^\tau
|\dbM[\f(\cdot)](s)|^2\mathrm{d}s\Big)^{\frac p2} \les\|\dbM|_{[t,\tau]}\|^p
\dbE\Big(\int_t^\tau|\f(s)|^2\mathrm{d}s\Big)^{\frac p2} \les K
\dbE\Big(\int_t^\tau|\f(s)|^2\mathrm{d}s\Big)^{\frac p2},
\end{aligned}
\ee
where $K>0$ depends only on $p$, $\|\dbA\|$ and
$\|\dbC\|$, and is independent of $t$ and $\tau$.

\ss

The following proposition establishes the well-posedness
of \rf{operator-SDE}.

\bp{state-wellposed}\sl
Let {\bf(H1)}$_p$ hold. For any $t\in[0,T]$ and
\bel{Con-b-si}
\xi\in L^p_{\cF_t}(\O;\dbR^n),\q
b(\cdot)\in L^p_\dbF(\O;L^1(t,T;\dbR^n)),\q
\si(\cdot)\in L^p_\dbF(\O;L^2(t,T;\dbR^n)),
\ee
SDE \rf{operator-SDE}
admits a unique solution
$
X(\cdot)\in L^p_\dbF(\O;C([t,T];\dbR^n)).
$
Furthermore,
\bel{state-estimate}
\dbE\Big[\sup_{s\in[t,T]}|X(s)|^p\Big]
\les K\Big\{
\dbE|\xi|^p
+\dbE\Big(\int_t^T|b(s)|\mathrm{d}s\Big)^p
+\dbE\Big(\int_t^T|\si(s)|^2\mathrm{d}s\Big)^{\frac{p}{2}}
\Big\},
\ee
where $K>0$ depends only on $T$, $p$, and the
operator norms of $\dbA$ and $\dbC$.

For $i=1,2$, let $X_i(\cdot)$ be the solution to
\rf{operator-SDE} corresponding to the data
$(\xi_i,b_i(\cdot),\si_i(\cdot))$ satisfying
\rf{Con-b-si}. Then
\bel{state-difference-estimate}
\begin{aligned}
&\dbE\Big[\sup_{s\in[t,T]}|X_1(s)-X_2(s)|^p\Big]\\
&\les K\Big\{
\dbE|\xi_1-\xi_2|^p
+\dbE\Big(\int_t^T|b_1(s)-b_2(s)|\mathrm{d}s\Big)^p
+\dbE\Big(\int_t^T|\si_1(s)-\si_2(s)|^2\mathrm{d}s\Big)^{\frac{p}{2}}
\Big\}.
\end{aligned}
\ee
\ep

\it Proof. \rm
For any subinterval $[t_0,t_1]\subseteq[t,T]$,
equip the Banach space
$L^p_\dbF(\O;C([t_0,t_1];\dbR^n))$ with the norm
$$
\|X(\cdot)\|_{p,[t_0,t_1]}
:=\Big(\dbE\sup_{s\in[t_0,t_1]}|X(s)|^p
\Big)^{\frac1p}.
$$
For any $\xi_0\in L^p_{\cF_{t_0}}(\O;\dbR^n)$,
define the mapping $\Gamma$ by
$$
\Gamma[X(\cdot)](s)
:=\xi_0
 +\int_{t_0}^s
\big(\dbA[X(\cdot)](\t)+b(\t)\big)\mathrm{d}\t +\int_{t_0}^s
\big(\dbC[X(\cdot)](\t)+\si(\t)\big)\mathrm{d}W(\t),
\q s\in[t_0,t_1].
$$
By {\bf(H1)}$_p$ and \rf{Con-b-si},
$\Gamma$ maps
$L^p_\dbF(\O;C([t_0,t_1];\dbR^n))$
into itself.

\ss

Let $\delta:=t_1-t_0$ and
$\Delta X(\cdot):=X_1(\cdot)-X_2(\cdot)$.
By the Burkholder--Davis--Gundy inequality,
H\"older's inequality, and \rf{M-f}, we have
$$
\begin{aligned}
&\dbE\Big[\sup_{s\in[t_0,t_1]}
|\Gamma[X_1(\cdot)](s)-\Gamma[X_2(\cdot)](s)|^p\Big]\\
&\les K\dbE\Big[
\Big(\int_{t_0}^{t_1}
|\dbA[\Delta X(\cdot)](s)|\mathrm{d}s\Big)^p
+\Big(\int_{t_0}^{t_1}
|\dbC[\Delta X(\cdot)](s)|^2\mathrm{d}s\Big)^{\frac{p}{2}}
\Big]\\
&\les K\dbE\Big[
\delta^{\frac{p}{2}}\Big(\int_{t_0}^{t_1}
|\dbA[\Delta X(\cdot)](s)|^2\mathrm{d}s\Big)^{\frac{p}{2}}
+\Big(\int_{t_0}^{t_1}
|\dbC[\Delta X(\cdot)](s)|^2\mathrm{d}s\Big)^{\frac{p}{2}}
\Big]\\
&\les K(1+\delta^{\frac{p}{2}})
\dbE\Big(\int_{t_0}^{t_1}|\Delta X(s)|^2\mathrm{d}s\Big)^{\frac{p}{2}}
\les K(\delta^p+\delta^{\frac{p}{2}})
\dbE\Big[\sup_{s\in[t_0,t_1]}|\Delta X(s)|^p\Big].
\end{aligned}
$$
Consequently, choosing $\delta_0>0$ sufficiently small,
independent of $t_0,t_1$ and $\xi_0$, such that
$
K(\delta_0^p+\delta_0^{\frac{p}{2}})\les 2^{-p},
$
we see that $\Gamma$ is a contraction whenever
$t_1-t_0\les\delta_0$.

By the contraction mapping theorem, \rf{operator-SDE}
admits a unique solution on any subinterval of length
at most $\delta_0$.
By a standard continuation argument, we obtain
a unique solution
$
X(\cdot)\in L^p_\dbF(\O;C([t,T];\dbR^n)).
$
Moreover, by \rf{operator-SDE}, the Burkholder--Davis--Gundy
inequality, H\"older's inequality and \rf{M-f},
we have, for any $\tau\in[t,T]$,
$$
 \dbE\Big[\sup_{s\in[t,\tau]}|X(s)|^p\Big]
 \les K\dbE\Big[
|\xi|^p
+\int_t^\tau\sup_{v\in[t,s]}|X(v)|^p\mathrm{d}s
+\Big(\int_t^T|b(s)|\mathrm{d}s\Big)^p
+\Big(\int_t^T|\si(s)|^2\mathrm{d}s\Big)^{\frac{p}{2}}
\Big].
$$
Gronwall's inequality then yields \rf{state-estimate},
and \rf{state-difference-estimate} follows by linearity.

\endpf

\subsection{BSDEs with operator coefficients}
For any $t\in[0,T]$ and
$\eta\in L^p_{\cF_T}(\O;\dbR^n)$, consider the
following linear BSDE with operator coefficients:
\bel{operator-BSDE}
\left\{\3n\ba{ll}
\ns\ds
\mathrm{d}Y(s)=-\big(\dbA_1[Y(\cdot)](s)
+\dbC_1[Z(\cdot)](s)+h(s)\big)\mathrm{d}s
+Z(s)\mathrm{d}W(s),
\quad s\in[t,T],\\
\ns\ds Y(T)=\eta.
\ea\right.
\ee
Throughout this subsection, we assume that
$\dbA_1$ and $\dbC_1$ are time-local and satisfy,
for some $p\in[2,\i)$,
\bel{bsde-coefficients}
\dbA_1,\dbC_1\in
\cL\big(L^p_\dbF(\O;L^2(0,T;\dbR^n))\big).
\ee

The following proposition establishes the well-posedness
of \rf{operator-BSDE}.

\bp{bsde-wellposed}\sl
Let \rf{bsde-coefficients} hold.
For any $t\in[0,T]$ and
\bel{bsde-data}
\eta\in L^p_{\cF_T}(\O;\dbR^n),\q
h(\cdot)\in L^p_\dbF(\O;L^1(t,T;\dbR^n)),
\ee
equation \rf{operator-BSDE} admits a unique adapted
solution
$
(Y(\cdot),Z(\cdot))\in
L^p_\dbF(\O;C([t,T];\dbR^n))
\times L^p_\dbF(\O;L^2(t,T;\dbR^n)).
$
Moreover, there exists a $K>0$ depending only on $T$, $p$, and the operator
norms of $\dbA_1$ and $\dbC_1$, such that
\bel{bsde-estimate}
\dbE\Big[
\sup_{s\in[t,T]}|Y(s)|^p
+\Big(\int_t^T|Z(s)|^2\mathrm{d}s\Big)^{\frac{p}{2}}
\Big]
\les K\dbE\Big[
|\eta|^p+\Big(\int_t^T|h(s)|\mathrm{d}s\Big)^p
\Big].
\ee

For $i=1,2$, let $(Y_i(\cdot),Z_i(\cdot))$ be the
solution to \rf{operator-BSDE} corresponding to the
data $(\eta_i,h_i(\cdot))$ satisfying \rf{bsde-data}.
Then
\bel{bsde-difference-estimate}
 \dbE\Big[
\sup_{s\in[t,T]}|Y_1(s)-Y_2(s)|^p
+\Big(\int_t^T|Z_1(s)-Z_2(s)|^2\mathrm{d}s\Big)^{\frac{p}{2}}
\Big] \les K\dbE\Big[
|\eta_1-\eta_2|^p
+\Big(\int_t^T|h_1(s)-h_2(s)|\mathrm{d}s\Big)^p
\Big].
\ee
\ep

\it Proof. \rm
For any subinterval $[t_0,t_1]\subseteq[t,T]$ and
$\eta_1\in L^p_{\cF_{t_1}}(\O;\dbR^n)$, we define
a mapping
$
\Gamma[y(\cdot),z(\cdot)]:=(Y(\cdot),Z(\cdot)),
$
where $(Y(\cdot),Z(\cdot))$ is the adapted solution
to the following BSDE:
$$
\left\{\3n\ba{ll}
\ns\ds
\mathrm{d}Y(s)=-\big(\dbA_1[y(\cdot)](s)
+\dbC_1[z(\cdot)](s)+h(s)\big)\mathrm{d}s
+Z(s)\mathrm{d}W(s),
\quad s\in[t_0,t_1],\\
\ns\ds Y(t_1)=\eta_1.
\ea\right.
$$
Similar to \eqref{time-local}, by \rf{bsde-coefficients} and \eqref{bsde-data}, for any
$
(y(\cdot),z(\cdot))\in
L^p_\dbF(\O;C([t_0,t_1];\dbR^n))
\times L^p_\dbF(\O;L^2(t_0,t_1;\dbR^n)),
$
we have
$$
\dbA_1[y(\cdot)]+\dbC_1[z(\cdot)]+h(\cdot)
\in L^p_\dbF(\O;L^1(t_0,t_1;\dbR^n)).
$$
The martingale representation theorem therefore yields
a unique adapted solution $$(Y(\cdot),Z(\cdot))\in
L^p_\dbF(\O;C([t_0,t_1];\dbR^n))
\times L^p_\dbF(\O;L^2(t_0,t_1;\dbR^n))$$ satisfying
\bel{bsde-frozen-estimate}
\begin{aligned}
&\dbE\Big[
\sup_{s\in[t_0,t_1]}|Y(s)|^p
+\Big(\int_{t_0}^{t_1}|Z(s)|^2\mathrm{d}s\Big)^{\frac{p}{2}}
\Big]\\
&\les K\dbE\Big[
|\eta_1|^p
+\Big(\int_{t_0}^{t_1}
|\dbA_1[y(\cdot)](s)
+\dbC_1[z(\cdot)](s)+h(s)|\mathrm{d}s\Big)^p
\Big].
\end{aligned}
\ee
Consequently, $\Gamma$ maps the Banach space
$
L^p_\dbF(\O;C([t_0,t_1];\dbR^n))
\times L^p_\dbF(\O;L^2(t_0,t_1;\dbR^n)),
$ into itself,
endowed with the norm
$$
\|(y(\cdot),z(\cdot))\|_{p,[t_0,t_1]}
=\Big(\dbE\Big[
\sup_{s\in[t_0,t_1]}|y(s)|^p
+\Big(\int_{t_0}^{t_1}|z(s)|^2\mathrm{d}s\Big)^{\frac{p}{2}}
\Big]\Big)^{\frac{1}{p}}.
$$

Let $\delta:=t_1-t_0$ and
$
(Y_i(\cdot),Z_i(\cdot))
=\Gamma[y_i(\cdot),z_i(\cdot)],$ $ i=1,2.
$
Set
$$
\widehat y(\cdot) :=y_1(\cdot)-y_2(\cdot), \q
\widehat z(\cdot) :=z_1(\cdot)-z_2(\cdot),\q
\widehat Y(\cdot) :=Y_1(\cdot)-Y_2(\cdot),\q
\widehat Z(\cdot) :=Z_1(\cdot)-Z_2(\cdot).
$$
Then $(\widehat Y(\cdot),\widehat Z(\cdot))$ satisfies
$$
\left\{\3n\ba{ll}
\ns\ds
\mathrm{d}\widehat Y(s)
=-\big(\dbA_1[\widehat y(\cdot)] (s)
+\dbC_1[\widehat z(\cdot)] (s)\big)\mathrm{d}s
+\widehat Z(s)\mathrm{d}W(s),
\quad s\in[t_0,t_1],\\
\ns\ds \widehat Y(t_1)=0.
\ea\right.
$$
By \rf{bsde-frozen-estimate}, H\"older's inequality
and \rf{bsde-coefficients}, we have
$$
\begin{aligned}
&\dbE\Big[
\sup_{s\in[t_0,t_1]}|\widehat Y(s)|^p
+\Big(\int_{t_0}^{t_1}|\widehat Z(s)|^2\mathrm{d}s\Big)^{\frac{p}{2}}
\Big]\\
&\les K\dbE\Big[
\Big(\int_{t_0}^{t_1}
|\dbA_1[\widehat y(\cdot)] (s)|\mathrm{d}s\Big)^p
+\Big(\int_{t_0}^{t_1}
|\dbC_1[\widehat z(\cdot)] (s)|\mathrm{d}s\Big)^p
\Big]\\
&\les K\delta^{\frac{p}{2}}\dbE\Big[
\Big(\int_{t_0}^{t_1}
|\dbA_1[\widehat y(\cdot)] (s)|^2\mathrm{d}s\Big)^{\frac{p}{2}}
+\Big(\int_{t_0}^{t_1}
|\dbC_1[\widehat z(\cdot)] (s)|^2\mathrm{d}s\Big)^{\frac{p}{2}}
\Big]\\
&\les K\delta^{\frac{p}{2}}\dbE\Big[
\Big(\int_{t_0}^{t_1}|\widehat y(s)|^2\mathrm{d}s\Big)^{\frac{p}{2}}
+\Big(\int_{t_0}^{t_1}|\widehat z(s)|^2\mathrm{d}s\Big)^{\frac{p}{2}}
\Big]\\
&\les K(\delta^p+\delta^{\frac{p}{2}})\dbE\Big[
\sup_{s\in[t_0,t_1]}|\widehat y(s)|^p
+\Big(\int_{t_0}^{t_1}|\widehat z(s)|^2\mathrm{d}s\Big)^{\frac{p}{2}}
\Big].
\end{aligned}
$$
Consequently, choosing $\delta_0>0$ sufficiently small,
independent of $t_0,t_1$ and $\eta_1$, such that
$
K(\delta_0^p+\delta_0^{\frac{p}{2}})\les 2^{-p},
$
we see that $\Gamma$ is a contraction whenever
$t_1-t_0\les\delta_0$.

By the contraction mapping theorem, \rf{operator-BSDE}
admits a unique solution on any subinterval of length
at most $\delta_0$.
By a standard backward continuation argument, we
obtain a unique solution
$
(Y(\cdot),Z(\cdot))\in
L^p_\dbF(\O;C([t,T];\dbR^n))
\times L^p_\dbF(\O;L^2(t,T;\dbR^n)).
$

Combining the contraction estimate with
\rf{bsde-frozen-estimate} and iterating backward
along the above partition, we obtain
\rf{bsde-estimate}.
The difference estimate \rf{bsde-difference-estimate}
then follows by linearity.

\endpf

\section{Stochastic LQ control problems with operator coefficients}\label{sec:operator-lq}

For any $t\in[0,T]$, $\xi\in L^2_{\cF_t}(\O;\dbR^n)$ and
$u(\cdot)\in\sU [t,T]$, consider the controlled SDE
\bel{MFSDE2}
\left\{\3n\ba{ll}
\ns\ds
\mathrm{d}X(s)=\big(\dbA[X(\cdot)](s)
+\dbB[u(\cdot)](s)+b(s)\big)\mathrm{d}s
+\big(\dbC[X(\cdot)](s)
+\dbD[u(\cdot)](s)+\si(s)\big)\mathrm{d}W(s),
\q s\in[t,T],\\
\ns\ds X(t)=\xi.
\ea\right.
\ee
The associated cost functional is given by
\bel{operator-cost}
\begin{aligned}
J(t,\xi;u(\cdot))
:={1\over2}\dbE\Big[
&\int_t^T\Big(
\big\lan\dbQ[X(\cdot)](s),X(s)\big\ran
+2\big\lan\dbS[X(\cdot)](s),u(s)\big\ran
+\big\lan\dbR[u(\cdot)](s),u(s)\big\ran\\
&\qq
+2\big\lan\mathbbm{q}(s),X(s)\big\ran
+2\big\lan\mathbbm{r}(s),u(s)\big\ran
\Big)\mathrm{d}s +\lan\dbG X(T),X(T)\ran
+2\lan\mathbbm{g},X(T)\ran
\Big].
\end{aligned}
\ee

We impose the following assumption on the coefficients and weights.

\ms

\no{\bf(H2)}
{\rm (i)} The control coefficient operators satisfy
$$
\dbB,\dbD\in
\cL\big(
L^2_\dbF(\O;L^2(0,T;\dbR^m));
L^2_\dbF(\O;L^2(0,T;\dbR^n))
\big).
$$

{\rm (ii)} The weighting operators satisfy
$$
\begin{aligned}
&\dbG\in\cS\big(L^2_{\cF_T}(\O;\dbR^n)\big),\q
 \dbQ\in\cS\big(L^2_\dbF(\O;L^2(0,T;\dbR^n))\big),\q
\dbR\in\cS\big(L^2_\dbF(\O;L^2(0,T;\dbR^m))\big),\\
&\dbS\in
\cL\big(
L^2_\dbF(\O;L^2(0,T;\dbR^n));
L^2_\dbF(\O;L^2(0,T;\dbR^m))
\big).
\end{aligned}
$$

{\rm (iii)} The nonhomogeneous terms satisfy
$$
\begin{aligned}
&b(\cdot)\in L^2_\dbF(\O;L^1(0,T;\dbR^n)),\q
\si(\cdot)\in L^2_\dbF(\O;L^2(0,T;\dbR^n)),\\
&\mathbbm{g}\in L^2_{\cF_T}(\O;\dbR^n),\q
\mathbbm{q}(\cdot)\in
L^2_\dbF(\O;L^2(0,T;\dbR^n)),\q
\mathbbm{r}(\cdot)\in
L^2_\dbF(\O;L^2(0,T;\dbR^m)).
\end{aligned}
$$

\ms

Hence, by Proposition~\ref{state-wellposed},
\rf{MFSDE2} admits a unique solution
$
X^{t,\xi,u}(\cdot):=X(\cdot)
\in L^2_\dbF(\O;C([t,T];\dbR^n)),
$
satisfying
\bel{controlled-state-estimate}
\dbE\sup_{s\in[t,T]}|X(s)|^2
\les K\dbE\Big[
|\xi|^2
+\Big(\int_t^T|b(s)|\mathrm{d}s\Big)^2
+\int_t^T\big(|\si(s)|^2+|u(s)|^2\big)\mathrm{d}s
\Big].
\ee
In particular, the solution map
$u(\cdot)\mapsto X^{t,\xi,u}(\cdot)$
is affine and continuous.
Under {\bf(H1)--(H2)}, we formulate the following
stochastic LQ optimal control problem with
operator coefficients.

\ms

\no{\bf Problem (OLQ).}
For any given $t\in[0,T)$ and
$\xi\in L^2_{\cF_t}(\O;\dbR^n)$, find an admissible
control $\bar u(\cdot)\in\sU[t,T]$ subject to the state
equation \rf{MFSDE2} such that
$$
J(t,\xi;\bar u(\cdot))
=\inf_{u(\cdot)\in\sU[t,T]}J(t,\xi;u(\cdot))
:=V(t,\xi),
$$
where $V$ is called the value function of Problem (OLQ).
\ms

\bde{open-loop}\rm
Problem (OLQ) is said to be {\it open-loop solvable}
at $(t,\xi)$ if there exists
$\bar u(\cdot)\in\sU[t,T]$ such that
$$
J(t,\xi;\bar u(\cdot))
\les J(t,\xi;u(\cdot)),
\q \forall u(\cdot)\in\sU[t,T].
$$
Any such $\bar u(\cdot)$ is called an
{\it open-loop optimal control} at $(t,\xi)$.
Problem (OLQ) is said to be {\it open-loop solvable}
if it is open-loop solvable at every admissible
initial pair $(t,\xi)$.
\ede

\ss

To formulate closed-loop solvability, we introduce
the space of admissible feedback operators
$$
\ThSpace[t,T]
:=
\Big\{
\hTh\in
\cL\big(
L^2_\dbF(\O;L^2(t,T;\dbR^n));\sU[t,T]
\big)
\mid \hTh\ \hbox{is time-local}
\Big\}.
$$
A pair
$(\hTh,v(\cdot))\in\ThSpace[t,T]\times\sU[t,T]$
is called a {\it closed-loop strategy} on $[t,T]$,
where $\hTh$ is the feedback operator and
$v(\cdot)$ is the additional control process.

For any $\hTh\in\ThSpace[t,T]$, define the associated
closed-loop coefficient and weighting operators by
\begin{equation}\label{closed-loop-coefficients}
\begin{aligned}
&\widehat{\dbA}^{\hTh}
:=\dbA+\dbB\hTh,\q
\widehat{\dbC}^{\hTh}
:=\dbC+\dbD\hTh,\\
&\widehat{\dbQ}^{\hTh}
:=\dbQ+\dbS^*\hTh+\hTh^*\dbS
+\hTh^*\dbR\hTh,\q
\widehat{\dbS}^{\hTh}
:=\dbS+\dbR\hTh,\q
\widehat{\mathbbm{q}}^{\hTh}(\cdot)
:=\mathbbm{q}(\cdot)+\hTh^*[\mathbbm{r}(\cdot)].
\end{aligned}
\end{equation}
Here and below, juxtaposition denotes the composition
of operators.

For a given closed-loop strategy $(\hTh,v(\cdot))$,
substituting
\bel{outcome}
u(s)=\hTh[X(\cdot)](s)+v(s),
\q s\in[t,T],
\ee
into SDE \rf{MFSDE2} yields the following  closed-loop system
\bel{closd-loop system}
\left\{\3n\ba{ll}
\ns\ds
\mathrm{d}X(s)=\big(
\widehat{\dbA}^{\hTh}[X(\cdot)](s)
+\dbB[v(\cdot)](s)+b(s)
\big)\mathrm{d}s\\
\ns\ds\qq\qq
+\big(
\widehat{\dbC}^{\hTh}[X(\cdot)](s)
+\dbD[v(\cdot)](s)+\si(s)
\big)\mathrm{d}W(s),\q s\in[t,T],\\
\ns\ds X(t)=\xi.
\ea\right.
\ee
Under {\bf(H1)--(H2)}, by the definition of
$\ThSpace[t,T]$ and Proposition~\ref{state-wellposed}
with $p=2$, the closed-loop system
\rf{closd-loop system} admits a unique solution
$
X^{t,\xi,\hTh,v}(\cdot):=X(\cdot)
\in L^2_\dbF(\O;C([t,T];\dbR^n)).
$
For a given closed-loop strategy $(\hTh,v(\cdot))$,
define the corresponding cost functional by
$$
J(t,\xi;\hTh,v(\cdot))
:=J(t,\xi;\hTh[X^{t,\xi,\hTh,v}(\cdot)]+v(\cdot)),
$$
Substituting \rf{outcome} into \rf{operator-cost}
and using the adjoint relations for the process
operators, we have
\bel{closed-loop-cost}
\begin{aligned}
J(t,\xi;\hTh,v(\cdot))
={1\over2}\dbE\Big[
&\int_t^T\Big(
\big\lan\widehat{\dbQ}^{\hTh}[X(\cdot)](s),X(s)\big\ran
+2\big\lan\widehat{\dbS}^{\hTh}[X(\cdot)](s),v(s)\big\ran
+\big\lan\dbR[v(\cdot)](s),v(s)\big\ran\\
&\q
+2\big\lan\widehat{\mathbbm{q}}^{\hTh}(s),X(s)\big\ran
+2\big\lan\mathbbm{r}(s),v(s)\big\ran
\Big)\mathrm{d}s+\lan\dbG X(T),X(T)\ran
+2\lan\mathbbm{g},X(T)\ran
\Big].
\end{aligned}
\ee
By the well-posedness of \rf{closd-loop system}
and the boundedness of $\hTh$, the corresponding
outcome
$
u(\cdot)=\hTh[X^{t,\xi,\hTh,v}(\cdot)]+v(\cdot)
$
belongs to $\sU[t,T]$.
Consequently, under {\bf(H1)--(H2)}, the cost
functional \rf{closed-loop-cost} is well defined.

\ss

Moreover, by the boundedness and time-locality
of $\hTh$, the transformed coefficients and
weighting operators still satisfy {\bf(H1)--(H2)}.
Thus, for any fixed $\hTh\in\ThSpace[t,T]$,
the control problem with state equation
\rf{closd-loop system}, cost functional
\rf{closed-loop-cost}, and control variable
$v(\cdot)$ remains within the framework
of Problem (OLQ).

\bde{closed-loop}\rm
Fix $t\in[0,T)$. Problem (OLQ) is said to be
{\it closed-loop solvable} on $[t,T]$ if there exists
a closed-loop strategy
$(\bar{\hTh},\bar v(\cdot))\in\ThSpace[t,T]\times\sU[t,T]$
such that
$$
J(s,\xi;\bar{\hTh},\bar v(\cdot))
\les J(s,\xi;u(\cdot)),
$$
for all $s\in[t,T)$,
$\xi\in L^2_{\cF_s}(\O;\dbR^n)$ and
$u(\cdot)\in\sU[s,T]$, where
$\bar{\hTh}$ and $\bar v(\cdot)$ are restricted
to $[s,T]$ whenever necessary.
Any such pair $(\bar{\hTh},\bar v(\cdot))$
is called a {\it closed-loop optimal strategy}
on $[t,T]$.
\ede

By definition, a closed-loop optimal strategy
on $[t,T]$ is independent of the initial pair
$(s,\xi)$, and its restriction to any subinterval
$[s,T]$ remains closed-loop optimal.
Consequently, closed-loop solvability on $[t,T]$
implies that on $[s,T]$ for every $s\in[t,T)$.

\ms

Throughout the subsequent analysis, we mainly
focus on the positive-definite setting of
stochastic LQ problems with operator coefficients.
To this end, we introduce the following assumption
on the weighting operators.

\ms

\no{\bf(H3)} There exists a constant $\delta>0$ such that
$$
\dbG\ges0,\q
\dbR\ges\delta I,\q
\dbQ-\dbS^*\dbR^{-1}\dbS\ges0,
$$
where the operator inequalities are understood
in the corresponding Hilbert spaces.

\ms

Under {\bf(H2)--\bf(H3)}, $\dbR^{-1}$ is a bounded
self-adjoint time-local operator satisfying
$
\|\dbR^{-1}\|\les\delta^{-1}.
$
Moreover, the operator inequalities in {\bf(H3)}
are preserved under restrictions to time
subintervals.

\ss

For any initial pair $(t,\xi)$ and
$u(\cdot)\in\sU[t,T]$, consider the homogeneous
state equation obtained from \rf{MFSDE2} by setting
$b(\cdot)=\si(\cdot)=0$:
\bel{homogeneous-state}
\left\{\begin{aligned}
&\mathrm{d}X(s)
=\big(\dbA[X(\cdot)](s)+\dbB[u(\cdot)](s)\big)\mathrm{d}s
+\big(\dbC[X(\cdot)](s)+\dbD[u(\cdot)](s)\big)\mathrm{d}W(s),
\q s\in[t,T],\\
&X(t)=\xi.
\end{aligned}\right.
\ee
We denote its unique solution by
$X_{\rm h}^{t,\xi,u}(\cdot)$.

Let $J^0(t;u(\cdot))$ denote the cost functional
\rf{operator-cost} evaluated along
$X_{\rm h}^{t,0,u}(\cdot)$ with
$
\mathbbm{g}=\mathbbm{q}(\cdot)=\mathbbm{r}(\cdot)=0.
$
By linearity of the state equation, $J^0(t;\cdot)$
is precisely the homogeneous quadratic part of
$J(t,\xi;\cdot)$ with respect to the control variable.
The following proposition establishes the uniform
convexity of the cost functional under {\bf(H3)}.

\ms

\bp{convex}\sl
Let {\bf(H1)--(H3)} hold. Then there exists a constant
$\lambda>0$, independent of $t\in[0,T)$, such that
$$
J^0(t;u(\cdot))
\ges\lambda\dbE\int_t^T|u(s)|^2\mathrm{d}s,
\q \forall u(\cdot)\in\sU [t,T].
$$
Consequently, for any $t\in[0,T)$ and $\xi\in L^2_{\cF_t}(\O;\dbR^n)$,
  $J(t,\xi;\cdot)$ is uniformly convex
on $\sU [t,T]$.
\ep

\ss

\it Proof. \rm
For any $u(\cdot)\in\sU [t,T]$, let $X^0(\cdot)$
be the solution to \rf{MFSDE2} with
$\xi=0$ and $b(\cdot)=\si(\cdot)=0$.
Set
$
w(\cdot):=u(\cdot)+\dbR^{-1}\dbS[X^0(\cdot)].
 $
Completing the square and using {\bf(H3)}, we have
$$
\begin{aligned}
2J^0(t;u(\cdot))
={}&\dbE\Big[
\int_t^T\big(
\big\lan(\dbQ-\dbS^*\dbR^{-1}\dbS)[X^0(\cdot)](s),
X^0(s)\big\ran
+\big\lan\dbR[w(\cdot)](s),w(s)\big\ran
\big)\mathrm{d}s
+\lan\dbG X^0(T),X^0(T)\ran
\Big]\\
\ges{}&\delta\dbE\int_t^T|w(s)|^2\mathrm{d}s.
\end{aligned}
$$

On the other hand, substituting
$
u(\cdot)=w(\cdot)-\dbR^{-1}\dbS[X^0(\cdot)]
$
into \rf{MFSDE2}  with
$\xi=0$ and $b(\cdot)=\si(\cdot)=0$, yields
$$
\left\{\3n\ba{ll}
\ns\ds
\mathrm{d}X^0(s)=\big(
(\dbA-\dbB\dbR^{-1}\dbS)[X^0(\cdot)](s)
+\dbB[w(\cdot)](s)
\big)\mathrm{d}s
+\big(
(\dbC-\dbD\dbR^{-1}\dbS)[X^0(\cdot)](s)
+\dbD[w(\cdot)](s)
\big)\mathrm{d}W(s),\\
\ns\ds X^0(t)=0.
\ea\right.
$$
By Proposition~\ref{state-wellposed},
$$
\dbE\Big[\sup_{s\in[t,T]}|X^0(s)|^2\Big]
\les K\dbE\int_t^T|w(s)|^2\mathrm{d}s,
$$
where $K$ is independent of $t$ and $u(\cdot)$. Consequently,
$$
\dbE\int_t^T|u(s)|^2\mathrm{d}s
 \les 2\dbE\int_t^T\Big(
|w(s)|^2+
|\dbR^{-1}\dbS[X^0(\cdot)](s)|^2
\Big)\mathrm{d}s \les K\dbE\int_t^T|w(s)|^2\mathrm{d}s
\les KJ^0(t;u(\cdot)).
$$
This proves the desired estimate, from which
the uniform convexity of $J(t,\xi;\cdot)$
immediately follows.

\endpf

 \section{Open-loop solvability via FBSDEs with operator coefficients}\label{sec:open-loop-solvability}

In this section, using a Hilbert space approach
(see, e.g., \cite{Mou-Yong 2006,Wei-Yong-Yu 2019}),
we characterize the open-loop solvability of Problem (OLQ)
in terms of an FBSDE with operator coefficients and
a convexity condition on the cost functional.
The corresponding adjoint operators for Problem (MF-LQ)
will be given explicitly in
Section~\ref{sec:mf-application}.

We first derive an adjoint representation of the
Fr\'echet derivative of the cost functional.
Throughout this section, whenever $J(t,\xi;\cdot)$
is Fr\'echet differentiable at $\bar u(\cdot)$,
we denote its derivative by $DJ(t,\xi;\bar u(\cdot))$
and the corresponding Riesz representative in
$\sU[t,T]$ by $\cD_{u(\cdot)}J(t,\xi;\bar u(\cdot))$,
so that
$$
DJ(t,\xi;\bar u(\cdot))[h(\cdot)]
=\dbE\int_t^T
\big\lan
\cD_{u(\cdot)}J(t,\xi;\bar u(\cdot))(s),h(s)
\big\ran \mathrm{d}s,
\q \forall h(\cdot)\in\sU[t,T].
$$

\bp{cost-gradient}\sl
Let {\bf(H1)--(H2)} hold. Fix $t\in[0,T)$ and
$\xi\in L^2_{\cF_t}(\O;\dbR^n)$.
For any $\bar u(\cdot)\in\sU[t,T]$, let
$\bar X(\cdot)$ be the corresponding state process.
Then $J(t,\xi;\cdot)$ is Fr\'echet differentiable at
$\bar u(\cdot)$, with
\bel{open-loop-gradient}
\begin{aligned}
\cD_{u(\cdot)}J(t,\xi;\bar u(\cdot))(s)
={}&\dbB^*[\bar Y(\cdot)](s)
+\dbD^*[\bar Z(\cdot)](s) +\dbS[\bar X(\cdot)](s)
+\dbR[\bar u(\cdot)](s)+\mathbbm{r}(s),
\end{aligned}
\ee
where $(\bar Y(\cdot),\bar Z(\cdot))$ is the unique
solution to the following adjoint BSDE:
\bel{BSDE}
\left\{\2n\ba{ll}
\ns\ds
\mathrm{d}\bar Y(s)=-\big(
\dbA^*[\bar Y(\cdot)](s)
+\dbC^*[\bar Z(\cdot)](s)
+\dbQ[\bar X(\cdot)](s)
+\dbS^*[\bar u(\cdot)](s)
+\mathbbm{q}(s)
\big)\mathrm{d}s\\
\ns\ds\qq\qq
+\bar Z(s)\mathrm{d}W(s),\q s\in[t,T],\\
\ns\ds
\bar Y(T)=\dbG\bar X(T)+\mathbbm{g}.
\ea\right.
\ee
\ep

 \it Proof. \rm\
By {\bf(H1)--(H2)} and
Proposition~\ref{bsde-wellposed}, equation \rf{BSDE}
admits a unique solution
$$
(\bar Y(\cdot),\bar Z(\cdot))
\in L^2_\dbF(\O;C([t,T];\dbR^n))
\times L^2_\dbF(\O;L^2(t,T;\dbR^n)).
$$
For any $u(\cdot)\in\sU[t,T]$, let
$X_{\rm h}(\cdot):=X_{\rm h}^{t,0,u}(\cdot)$
be the solution to \rf{homogeneous-state}
with zero initial state.
By linearity of the state equation,
$(\bar X(\cdot)+\e X_{\rm h}(\cdot),
\bar u(\cdot)+\e u(\cdot))$ is the state-control pair
of \rf{MFSDE2} corresponding to the initial pair
$(t,\xi)$ and control $\bar u(\cdot)+\e u(\cdot)$
for any $\e\in\dbR$.
Expanding the cost functional, we have
\bel{open-loop-cost-expansion}
\begin{aligned}
&J(t,\xi;\bar u(\cdot)+\e u(\cdot))
-J(t,\xi;\bar u(\cdot))\\
&=\e^2J^0(t;u(\cdot))+\e\dbE\Big[\int_t^T\big(
\big\lan\dbQ[\bar X(\cdot)](s)
+\dbS^*[\bar u(\cdot)](s)
+\mathbbm{q}(s),X_{\rm h}(s)\big\ran\\
&\qq\qq
+\big\lan\dbS[\bar X(\cdot)](s)
+\dbR[\bar u(\cdot)](s)
+\mathbbm{r}(s),u(s)\big\ran
\big)\mathrm{d}s+
\lan\dbG\bar X(T)+\mathbbm{g},X_{\rm h}(T)\ran
\Big].
\end{aligned}
\ee
By {\bf(H1)--(H2)} and
Proposition~\ref{state-wellposed},
$$
|J^0(t;u(\cdot))|
\les K\dbE\int_t^T|u(s)|^2\mathrm{d}s.
$$
Moreover, the coefficient of $\e$ in
\rf{open-loop-cost-expansion} defines a bounded
linear functional on $\sU[t,T]$.
It follows that $J(t,\xi;\cdot)$ is Fr\'echet
differentiable at $\bar u(\cdot)$ and
\bel{open-loop-derivative}
\begin{aligned}
&\dbE\int_t^T
\big\lan\cD_{u(\cdot)}J(t,\xi;\bar u(\cdot))(s),u(s)\big\ran \mathrm{d}s=\dbE\Big[\int_t^T\big(
\big\lan\dbQ[\bar X(\cdot)](s)
+\dbS^*[\bar u(\cdot)](s)
+\mathbbm{q}(s),X_{\rm h}(s)\big\ran\\
&\qq\qq\qq\qq
+\big\lan\dbS[\bar X(\cdot)](s)
+\dbR[\bar u(\cdot)](s)
+\mathbbm{r}(s),u(s)\big\ran
\big)\mathrm{d}s +
\lan\dbG\bar X(T)+\mathbbm{g},X_{\rm h}(T)\ran
\Big].
\end{aligned}
\ee

Applying It\^o's formula to
$\lan\bar Y(s),X_{\rm h}(s)\ran$ and taking expectations,
we obtain
$$
\begin{aligned}
&\dbE\lan\bar Y(T),X_{\rm h}(T)\ran
=\dbE\int_t^T\Big[
-\big\lan\dbA^*[\bar Y(\cdot)](s)
+\dbC^*[\bar Z(\cdot)](s)
+\dbQ[\bar X(\cdot)](s)
+\dbS^*[\bar u(\cdot)](s)
+\mathbbm{q}(s),X_{\rm h}(s)\big\ran\\
&\qq\qq\qq\qq\qq\qq
+\big\lan\bar Y(s),
\dbA[X_{\rm h}(\cdot)](s)+\dbB[u(\cdot)](s)\big\ran
+\big\lan\bar Z(s),
\dbC[X_{\rm h}(\cdot)](s)+\dbD[u(\cdot)](s)\big\ran
\Big]\mathrm{d}s\\
&=\dbE\int_t^T\Big[
-\big\lan\dbQ[\bar X(\cdot)](s)
+\dbS^*[\bar u(\cdot)](s)
+\mathbbm{q}(s),X_{\rm h}(s)\big\ran
+\big\lan\dbB^*[\bar Y(\cdot)](s)
+\dbD^*[\bar Z(\cdot)](s),u(s)\big\ran
\Big]\mathrm{d}s,
\end{aligned}
$$
where the last equality follows from the adjoint
relations in the corresponding Hilbert spaces.
Consequently, by the terminal condition in
\rf{BSDE},
\bel{open-loop-duality}
\begin{aligned}
&\dbE\Big[
\lan\dbG\bar X(T)+\mathbbm{g},X_{\rm h}(T)\ran
+\int_t^T
\big\lan\dbQ[\bar X(\cdot)](s)
+\dbS^*[\bar u(\cdot)](s)
+\mathbbm{q}(s),X_{\rm h}(s)\big\ran \mathrm{d}s
\Big]\\
&=\dbE\int_t^T
\big\lan\dbB^*[\bar Y(\cdot)](s)
+\dbD^*[\bar Z(\cdot)](s),u(s)\big\ran \mathrm{d}s.
\end{aligned}
\ee
Substituting \rf{open-loop-duality} into
\rf{open-loop-derivative}, we obtain
$$
\begin{aligned}
&\dbE\int_t^T
\big\lan\cD_{u(\cdot)}J(t,\xi;\bar u(\cdot))(s),u(s)\big\ran \mathrm{d}s\\
&=\dbE\int_t^T
\big\lan\dbB^*[\bar Y(\cdot)](s)
+\dbD^*[\bar Z(\cdot)](s)
+\dbS[\bar X(\cdot)](s)
+\dbR[\bar u(\cdot)](s)
+\mathbbm{r}(s),u(s)\big\ran \mathrm{d}s.
\end{aligned}
$$
Since $u(\cdot)\in\sU[t,T]$ is arbitrary,
\rf{open-loop-gradient} follows.

\endpf

We are now in a position to characterize open-loop optimality
in terms of the adjoint BSDE and the stationarity condition.

\bt{open-loop-FBSDE}\sl
Let {\bf(H1)--(H2)} hold and
$t\in[0,T)$, $\xi\in L^2_{\cF_t}(\O;\dbR^n)$.
Let $(\bar X(\cdot),\bar u(\cdot))$ be an admissible
state-control pair of Problem (OLQ).
Then the following statements are equivalent:

\ss

{\rm (i)} $(\bar X(\cdot),\bar u(\cdot))$ is an
open-loop optimal pair of Problem (OLQ) at $(t,\xi)$.

{\rm (ii)} The convexity condition
\bel{open-loop-convexity}
J^0(t;u(\cdot))\ges0,\q
\forall u(\cdot)\in\sU[t,T],
\ee
holds, and there exists a pair
$
(\bar Y(\cdot),\bar Z(\cdot))
\in L^2_\dbF(\O;C([t,T];\dbR^n))
\times L^2_\dbF(\O;L^2(t,T;\dbR^n))
$
such that
$(\bar X(\cdot),\bar Y(\cdot),\bar Z(\cdot),
$ $\bar u(\cdot))$ solves the following FBSDE,
\bel{FBSDE}
\left\{\2n\ba{ll}
\ns\ds
\mathrm{d}\bar X(s)=\big(
\dbA[\bar X(\cdot)](s)
+\dbB[\bar u(\cdot)](s)+b(s)
\big)\mathrm{d}s
+\big(
\dbC[\bar X(\cdot)](s)
+\dbD[\bar u(\cdot)](s)+\si(s)
\big)\mathrm{d}W(s),\\
\ns\ds
\mathrm{d}\bar Y(s)=-\big(
\dbA^*[\bar Y(\cdot)](s)
+\dbC^*[\bar Z(\cdot)](s)
+\dbQ[\bar X(\cdot)](s)
+\dbS^*[\bar u(\cdot)](s)
+\mathbbm{q}(s)
\big)\mathrm{d}s\\
\ns\ds\qq\qq
+\bar Z(s)\mathrm{d}W(s),\q s\in[t,T],\\
\ns\ds
\bar X(t)=\xi,\q
\bar Y(T)=\dbG\bar X(T)+\mathbbm{g},
\ea\right.
\ee
together with the stationarity condition
\bel{stationary}
\dbB^*[\bar Y(\cdot)](s)
+\dbD^*[\bar Z(\cdot)](s)
+\dbS[\bar X(\cdot)](s)
+\dbR[\bar u(\cdot)](s)
+\mathbbm{r}(s)=0, \q \mbox{a.e. }s\in[t,T],\ \mbox{a.s.}
\ee
\et

\it Proof. \rm
By \rf{open-loop-cost-expansion} and \eqref{open-loop-derivative}, for any
$u(\cdot)\in\sU[t,T]$ and $\e\in\dbR$,
\bel{open-loop-expansion}
\begin{aligned}
&J(t,\xi;\bar u(\cdot)+\e u(\cdot))
-J(t,\xi;\bar u(\cdot)) =\e\dbE\int_t^T
\big\lan\cD_{u(\cdot)}J(t,\xi;\bar u(\cdot))(s),u(s)\big\ran \mathrm{d}s
+\e^2J^0(t;u(\cdot)).
\end{aligned}
\ee

{\rm (i)} $\Longrightarrow$ {\rm (ii)}.
Suppose that $\bar u(\cdot)$ is an open-loop optimal
control at $(t,\xi)$.
Then, by \rf{open-loop-expansion},
$$
\e\dbE\int_t^T
\big\lan\cD_{u(\cdot)}J(t,\xi;\bar u(\cdot))(s),u(s)\big\ran \mathrm{d}s
+\e^2J^0(t;u(\cdot))\ges0,
$$
for all $u(\cdot)\in\sU[t,T]$ and $\e\in\dbR$.
Consequently,
$$
\cD_{u(\cdot)}J(t,\xi;\bar u(\cdot))=0,\q
J^0(t;u(\cdot))\ges0,\q
\forall u(\cdot)\in\sU[t,T].
$$
By Proposition~\ref{cost-gradient},
the first equality is equivalent to \rf{stationary}.
Thus, {\rm (ii)} holds.

\ss

{\rm (ii)} $\Longrightarrow$ {\rm (i)}.
By \rf{stationary} and Proposition~\ref{cost-gradient},
$
\cD_{u(\cdot)}J(t,\xi;\bar u(\cdot))=0.
$
It then follows from \rf{open-loop-expansion} and
\rf{open-loop-convexity} that
$$
J(t,\xi;\bar u(\cdot)+u(\cdot))
-J(t,\xi;\bar u(\cdot))
=J^0(t;u(\cdot))\ges0,
\q \forall u(\cdot)\in\sU[t,T].
$$
Hence, $\bar u(\cdot)$ is an open-loop optimal control
at $(t,\xi)$.

\endpf

\ms

Under the stronger assumption {\bf(H3)}, the uniform
convexity established in Proposition~\ref{convex}
further ensures the existence and uniqueness of an
open-loop optimal control.

\bp{open-loop-existence}\sl
Let {\bf(H1)--(H3)} hold. Then Problem (OLQ) admits
a unique open-loop optimal control for every
$t\in[0,T)$ and $\xi\in L^2_{\cF_t}(\O;\dbR^n)$.
Equivalently, the system consisting of \rf{FBSDE}
and \rf{stationary} admits a unique adapted solution
$(\bar X(\cdot),\bar Y(\cdot),\bar Z(\cdot),
\bar u(\cdot))\in   \big[L^2_\dbF(\O;C([t,T];\dbR^n))\big]^2\times  L^2_\dbF(\O;L^2(t,T;\dbR^n))\times\sU[t,T].
$
\ep

\it Proof. \rm
By Proposition~\ref{convex}, $J(t,\xi;\cdot)$ is
a continuous, uniformly convex quadratic functional
on the Hilbert space $\sU[t,T]$.
In particular, it is coercive and admits a unique
minimizer $\bar u(\cdot)$.
The existence and uniqueness of the corresponding
state and adjoint processes follow from
Propositions~\ref{state-wellposed} and
\ref{bsde-wellposed}.
The conclusion then follows from
Theorem~\ref{open-loop-FBSDE}.

\endpf

\section{Generalized operator-valued backward equations}
\label{sec:operator-backward}

In this section, we introduce generalized operator-valued
backward equations and the notion of generalized
transposition solutions.
The transposition formulation distinguishes the value
operator, the mixed diffusion response, and the pure
diffusion response, without requiring an operator-valued
semimartingale representation.
The well-posedness of the linear equations is established,
together with representation formulas, duality relations,
and stability estimates.
The resulting linear theory provides the basis for
deriving closed-loop representations of open-loop
optimal controls in Section~\ref{sec:open-loop-feedback}
and characterizing closed-loop solvability in
Section~\ref{sec:closed-loop-solvability}.

\subsection{The transposition identity and solution concept}

For any $s\in[0,T)$ and
$
\xi\in L^2_{\cF_s}(\O;\dbR^n),\
a(\cdot),c(\cdot)\in L^2_\dbF(\O;L^2(s,T;\dbR^n)),
$
consider the following forward test equation:
\bel{ob-test}
\left\{\begin{aligned}
&\mathrm{d}\mathcal X(r)
=\big(\dbA[\mathcal X(\cdot)](r)+a(r)\big)\mathrm{d}r
+\big(\dbC[\mathcal X(\cdot)](r)+c(r)\big)\mathrm{d}W(r),
\q r\in[s,T],\\
&\mathcal X(s)=\xi.
\end{aligned}\right.
\ee
By Proposition~\ref{state-wellposed},
equation \rf{ob-test} admits a unique continuous
adapted solution
$\mathcal X^{s;\xi,a,c}(\cdot)
\in L^2_\dbF(\O;C([s,T];\dbR^n))$.
We write
$\mathcal X^{s;\xi}(\cdot)
:=\mathcal X^{s;\xi,0,0}(\cdot)$
and set $\mathcal X^{T;\xi}(T):=\xi$.
Define the evolution operators
$$
U(r,s)\xi:=\mathcal X^{s;\xi}(r),\q
s\in[0,T],\ r\in[s,T],
\quad\hbox{with } U(s,s)=I.
$$
By \rf{state-estimate} and the integral form
of \rf{ob-test}, we have, for any $\tau\in[s,T]$,
\bel{ob-flow-est}
\begin{aligned}
&\dbE\Big[\sup_{r\in[s,\tau]}
|\mathcal X^{s;\xi,a,c}(r)|^2\Big]
\les K\dbE\Big[
|\xi|^2+(\tau-s)\int_s^\tau|a(r)|^2\mathrm{d}r
+\int_s^\tau|c(r)|^2\mathrm{d}r
\Big],\\
&\dbE|U(\tau,s)\xi-\xi|^2
\les K\big((\tau-s)^2+(\tau-s)\big)\dbE|\xi|^2,
\end{aligned}
\ee
where $K>0$ is independent of
$s,\tau,\xi,a(\cdot)$ and $c(\cdot)$.
Moreover, by the uniqueness of solutions and the
restriction properties of the coefficient operators,
\bel{ob-flow}
U(\tau,r)U(r,s)=U(\tau,s),\q
s\in[0,T],\ r\in[s,T],\ \tau\in[r,T].
\ee

For later use, we introduce the following linear
solution operators:
\bel{bnd-test-solution-maps}
\mathcal T_s[\xi,a(\cdot)]
:=\mathcal X^{s;\xi,a,0}(\cdot),\q
\mathcal V_s[c(\cdot)]
:=\mathcal X^{s;0,0,c}(\cdot).
\ee
By \rf{ob-flow-est}, for each $s\in[0,T)$,
$$
\left\{\begin{aligned}
&\mathcal T_s:
L^2_{\cF_s}(\O;\dbR^n)
\times L^2_\dbF(\O;L^2(s,T;\dbR^n))
\longrightarrow L^2_\dbF(\O;L^2(s,T;\dbR^n)),\\
&\mathcal V_s:
L^2_\dbF(\O;L^2(s,T;\dbR^n))
\longrightarrow L^2_\dbF(\O;L^2(s,T;\dbR^n))
\end{aligned}\right.
$$
are bounded operators satisfying
$ \ds
\sup_{s\in[0,T)}
\big(\|\mathcal T_s\|+\|\mathcal V_s\|\big)<\infty.
$
By linearity of \rf{ob-test}, we have
\bel{ob-test-solution-decomposition}
\mathcal X^{s;\xi,a,c}(\cdot)
=\mathcal T_s[\xi,a(\cdot)]
+\mathcal V_s[c(\cdot)],
\ee
and, in particular,
$
U(r,s)\xi=\mathcal T_s[\xi,0](r),$ $ r\in[s,T].
$

 \bs

Let
$
\dbG\in\cS\big(L^2_{\cF_T}(\O;\dbR^n)\big)
$
and
$
\BF\in\sP[0,T].
$
We formulate {\it the generalized operator-valued
backward equation} associated with the coefficient
operators $(\dbA,\dbC)$ and data $(\dbG,\BF)$
directly in terms of its generalized transposition
solution.

\ss

\bde{ob-generalized-solution}\sl
A triple of operator families
$
\dbP:=\{\dbP(s)\}_{s\in[0,T]},$ $
\dbL:=\{\dbL_s\}_{s\in[0,T)},$ $
\dbK:=\{\dbK_s\}_{s\in[0,T)},
$
with
$$
\begin{aligned}
&\dbP(s)\in
\cS\big(L^2_{\cF_s}(\O;\dbR^n)\big),
\q s\in[0,T],\\
&\dbL_s\in
\cL\big(
L^2_{\cF_s}(\O;\dbR^n)
\times L^2_\dbF(\O;L^2(s,T;\dbR^n));
L^2_\dbF(\O;L^2(s,T;\dbR^n))
\big),\\
&\dbK_s\in
\cS\big(L^2_\dbF(\O;L^2(s,T;\dbR^n))\big),
\q s\in[0,T),
\end{aligned}
$$
is called a {\it generalized transposition solution}
to the generalized operator-valued backward equation
{\bf(GOBE)} if the following conditions hold:

\ss

{\rm (i)} The family $\{\dbP(s)\}_{s\in[0,T]}$
induces a process operator $\dbP\in\sP[0,T]$
through
$$
\dbP[X(\cdot)](s)=\dbP(s)X(s),\q
\hbox{a.e. }s\in[0,T],
$$
for every
$X(\cdot)\in L^2_\dbF(\O;L^2(0,T;\dbR^n))$,
where the equality is understood in
$L^2_{\cF_s}(\O;\dbR^n)$.
Moreover,
$$
\sup_{s\in[0,T]}\|\dbP(s)\|
+\sup_{s\in[0,T)}
\big(\|\dbL_s\|+\|\dbK_s\|\big)
<\i.
$$

{\rm (ii)} For every $s\in[0,T)$ and any two sets
of test data $(\xi_i,a_i(\cdot),c_i(\cdot))$,
$i=1,2$, as in \rf{ob-test}, the corresponding
solutions
$\mathcal X_i(\cdot):=\mathcal X^{s;\xi_i,a_i,c_i}(\cdot)$,
$i=1,2$, satisfy
\bel{ob-transposition}
\left\{\begin{aligned}
&\dbE\Big[\lan\dbG \mathcal X_1(T),\mathcal X_2(T)\ran
+\int_s^T\big\lan\BF[\mathcal X_1(\cdot)](r),
\mathcal X_2(r)\big\ran \mathrm{d}r\Big]\\
&=\dbE\Big[\lan\dbP(s)\xi_1,\xi_2\ran
+\int_s^T\Big(
\big\lan\dbP[a_1(\cdot)](r),\mathcal X_2(r)\big\ran
+\big\lan\dbP[\mathcal X_1(\cdot)](r),a_2(r)\big\ran
\Big)\mathrm{d}r\\
&\qquad+\int_s^T\Big(
\big\lan\dbL_s[\xi_1,a_1(\cdot)](r),c_2(r)\big\ran
+\big\lan c_1(r),\dbL_s[\xi_2,a_2(\cdot)](r)\big\ran
+\big\lan\dbK_s[c_1(\cdot)](r),c_2(r)\big\ran
\Big)\mathrm{d}r\Big],\\[2mm]
&\dbP(T)=\dbG.
\end{aligned}\right.
\ee
\ede

The system \rf{ob-transposition} is referred to as
{\bf(GOBE)} associated with $(\dbA,\dbC;\dbG,\BF)$.
It serves as the defining equation in our framework,
rather than a weak formulation of a prescribed
operator-valued backward stochastic differential
equation.
In particular, neither a semimartingale representation
of $\dbP$ nor an operator-valued martingale integrand
is required.
Moreover, unlike the induced process operator $\dbP$,
the operators $\dbL_s$ and $\dbK_s$ are not required
to be time-local.

 \ss

We next characterize when the diffusion response
operators $\dbL_s$ and $\dbK_s$ in
\rf{ob-transposition} admit a representation
in terms of two bounded time-local process operators.
This additional structure allows comparison with
the pointwise transposition formulation discussed
in Remark~\ref{classical-framework}.

\bp{bnd-linear-factorization}\sl
Let $(\dbP,\dbL,\dbK)$ be a generalized transposition
solution in the sense of
Definition~\ref{ob-generalized-solution}.
Let $\Gamma$ be a bounded time-local operator on
$L^2_\dbF(\O;L^2(0,T;\dbR^n))$ and
$\Xi\in\sP[0,T]$.
For $s\in[0,T)$, write
$\Gamma_s=\Gamma|_{[s,T]}$ and $\Xi_s=\Xi|_{[s,T]}$.
The following statements are equivalent.

\ss

{\rm (i)} For every $s\in[0,T)$, the operators $\dbL_s$ and $\dbK_s$ admit
the representations
\bel{bnd-linear-factorization-identities}
\dbL_s=\Gamma_s\mathcal T_s,\q
\dbK_s=\Xi_s  +\Gamma_s\mathcal V_s
+(\Gamma_s\mathcal V_s)^*,
\ee
where $\mathcal T_s$ and $\mathcal V_s$ are defined
by \rf{bnd-test-solution-maps}, and the adjoint is
taken in $L^2_\dbF(\O;L^2(s,T;\dbR^n))$.

\ss

{\rm (ii)} For each $s\in [0,T)$ and  any two sets of test data
$(\xi_i,a_i(\cdot),c_i(\cdot))$, $i=1,2$, in
\rf{ob-test}, we have
\bel{bnd-full-diffusion-identity}
\begin{aligned}
&\dbE\int_s^T\Big(
\lan\dbL_s[\xi_1,a_1],c_2\ran
+\lan c_1,\dbL_s[\xi_2,a_2]\ran
+\lan\dbK_s[c_1],c_2\ran\Big)\mathrm{d}r\\
&\qquad=\dbE\int_s^T\Big(
\lan\Gamma_s[\mathcal X_1],c_2\ran
+\lan c_1,\Gamma_s[\mathcal X_2]\ran
+\lan\Xi _s[c_1],c_2\ran\Big)\mathrm{d}r,
\end{aligned}
\ee
where $\mathcal X_i(\cdot)
=\mathcal X^{s;\xi_i,a_i,c_i}(\cdot)$,
$i=1,2$.
\ep

\it Proof. \rm
By \rf{ob-test-solution-decomposition}, we have
$$
\mathcal X_i(\cdot)
=\mathcal T_s[\xi_i,a_i(\cdot)]
+\mathcal V_s[c_i(\cdot)],\q i=1,2.
$$
Substituting \rf{bnd-linear-factorization-identities}
into the left-hand side of
\rf{bnd-full-diffusion-identity} and using the
adjoint relation for $\Gamma_s\mathcal V_s$,
we immediately obtain {\rm (ii)}.

Conversely, taking $c_1=0$ and $(\xi_2,a_2)=(0,0)$
in \rf{bnd-full-diffusion-identity}, and varying $c_2$,
we obtain
$
\dbL_s[\xi_1,a_1]
=\Gamma_s\mathcal T_s[\xi_1,a_1].
$
Next, taking $(\xi_i,a_i)=(0,0)$, $i=1,2$, and
varying $c_1,c_2$, we obtain
$
\dbK_s=\Xi_s +\Gamma_s\mathcal V_s
+(\Gamma_s\mathcal V_s)^*.
$
Hence {\rm (i)} follows.

\endpf

\ss

The operators $\Gamma$ and $\Xi$ in
Proposition~\ref{bnd-linear-factorization} characterize
the mixed state--diffusion response and the direct
quadratic contribution of the diffusion inputs,
respectively.
In particular, $\dbK_s$ incorporates both the direct
contribution $\Xi$ and the indirect contribution
$\Gamma_s\mathcal V_s+(\Gamma_s\mathcal V_s)^*$
arising from the state response to the diffusion inputs.
Such a representation  is an additional structural
property of the generalized transposition solution,
rather than a requirement in
Definition~\ref{ob-generalized-solution}.

\br{classical-framework}\sl
In the finite-dimensional  specialization of the framework of
\cite{Lv-Zhang 2024}, the coefficient and solution
operators act pointwise in the probability variable.
In contrast, our framework allows for nonlocal
operators: $\dbP(s)$ acts on
$L^2_{\cF_s}(\O;\dbR^n)$, while $\dbL_s$ and
$\dbK_s$ act on stochastic process spaces and need
not be time-local.
Since no semimartingale representation of $\dbP$
is assumed, the classical It\^o product formula
cannot be applied directly to
$\lan\dbP(r)\mathcal X_1(r),\mathcal X_2(r)\ran$
in general; see Example~\ref{ex:nonlocal-operator}.

\ss

We next compare the two transposition identities in the finite-dimensional case.
Suppose that
$$
\dbA=A,\q \dbC=C,\q \BF=F,\q \dbG=G,
$$
where $A,C,F$ are bounded progressively measurable
matrix processes and $G$ is a bounded
$\cF_T$-measurable random matrix, with $F$ and $G$
symmetric.
Here and below, matrix-valued processes and random
matrices are identified with their associated
pointwise multiplication operators.

Consider the backward stochastic Lyapunov equation
\bel{bnd-classical-lyapunov}
\left\{\begin{aligned}
\mathrm{d}P(r)={}&-\big[
PA+A^\top P+C^\top PC
+C^\top\Lambda+\Lambda C+F
\big](r)\mathrm{d}r +\Lambda(r)\mathrm{d}W(r),\\
P(T)={}&G.
\end{aligned}\right.
\ee
Suppose that it admits a symmetric solution
$(P,\Lambda)$, with $P$ continuous and
$\dbF$-adapted and $\Lambda$ predictable, satisfying
\bel{bnd-classical-regularity}
\mathop{\rm ess\,sup}_{\omega\in\O}
\sup_{0\le r\le T}|P(r,\omega)|<\infty,\q
\mathop{\rm ess\,sup}_{(r,\omega)\in(0,T)\times\O}
|\Lambda(r,\omega)|<\infty.
\ee
Define the bounded time-local operators
\begin{equation*}
\Gamma:=PC+\Lambda,\q \Xi:=P.
\end{equation*}
Under \rf{bnd-classical-regularity}, all the terms
in the transposition identity of
\cite{Lv-Zhang 2024} are continuous with respect
to the $L^2$ test data, by virtue of
\rf{ob-flow-est}.
Hence, by density, the identity extends from
the $L^4$ test data to those in \rf{ob-test}
and takes the form
\bel{Lv-Zhang-transposition}
\begin{aligned}
&\q\dbE\Big[
\lan G\mathcal X_1(T),\mathcal X_2(T)\ran
+\int_s^T\lan F\mathcal X_1,\mathcal X_2\ran \mathrm{d}r
\Big]\\
&=\dbE\Big[
\lan P(s)\xi_1,\xi_2\ran
+\int_s^T\!\big(
\lan Pa_1,\mathcal X_2\ran
+\lan P\mathcal X_1,a_2\ran
\big)\mathrm{d}r
+\int_s^T\!\big(
\lan\Gamma_s[\mathcal X_1],c_2\ran
+\lan c_1,\Gamma_s[\mathcal X_2]\ran
+\lan\Xi_s[c_1],c_2\ran
\big)\mathrm{d}r
\Big],
\end{aligned}\!\!\!
\ee
where $\mathcal X_i(\cdot)
=\mathcal X^{s;\xi_i,a_i,c_i}(\cdot)$,
$i=1,2$, and the running time arguments are
suppressed.

If $(\dbP,\dbL,\dbK)$ is a generalized transposition
solution associated with
$(\dbA,\dbC;\dbG,\BF)$, then comparing
\rf{Lv-Zhang-transposition} with \rf{ob-transposition},
first for zero drift and diffusion inputs and then
for arbitrary test data, and applying
Proposition~\ref{bnd-linear-factorization}, we obtain
\bel{bnd-classical-response-identification}
\dbP(s)=P(s),\q
\dbL_s=\Gamma_s\mathcal T_s,\q
\dbK_s=\Xi_s+\Gamma_s\mathcal V_s
+(\Gamma_s\mathcal V_s)^*.
\ee
Conversely, by \rf{bnd-classical-regularity},
\rf{ob-flow-est}, and the argument in the proof of
Proposition~\ref{bnd-linear-factorization},
the operators defined by
\rf{bnd-classical-response-identification},
together with $\dbP(T)=G$, belong to the solution
spaces in Definition~\ref{ob-generalized-solution}
and satisfy \rf{ob-transposition}.

Thus, under \rf{bnd-classical-regularity}, the
transposition solution $(P,\Lambda)$ in
\cite{Lv-Zhang 2024} is represented within our
framework by the triple $(\dbP,\dbL,\dbK)$.
In particular, the martingale contribution of
$\Lambda$ is retained through the mixed diffusion
response $\Gamma=PC+\Lambda$.

The essential boundedness of $\Lambda$ is an additional
regularity condition, stronger than that required in
\cite{Lv-Zhang 2024}, ensuring that $\Gamma$ defines
a bounded operator on
$L^2_\dbF(\O;L^2(0,T;\dbR^n))$.
The above identification concerns only the
transposition formulations and does not imply
the recovery of the corresponding solvability theory.

\er

\subsection{Well-posedness of linear backward equations}
\label{sec:operator-wellposed}

We consider {\bf(GOBE)} associated with
$(\dbA,\dbC;\dbG,\BF)$.
When the terminal operator $\dbG$ and the running
operator $\BF$ are prescribed, \rf{ob-transposition}
is linear in the unknowns $(\dbP,\dbL,\dbK)$.
The following proposition establishes its
well-posedness and basic properties.

\bp{ob-generalized-existence}\sl
\label{ob-lyapunov}
Let {\bf(H1)} hold.
For any $\dbG\in\cS(L^2_{\cF_T}(\O;\dbR^n))$
and $\BF\in\sP[0,T]$, {\bf(GOBE)} associated with
$(\dbA,\dbC;\dbG,\BF)$ admits a unique generalized
transposition solution $(\dbP,\dbL,\dbK)$ satisfying
\bel{ob-P-bound}
\begin{aligned}
&\|\dbP\|\les\sup_{s\in[0,T]}\|\dbP(s)\|
\les K\big(\|\dbG\|+T\|\BF\|\big),\\
&\sup_{s\in[0,T)}
\big(\|\dbL_s\|+\|\dbK_s\|\big)
\les K\big(\|\dbG\|+T\|\BF\|\big).
\end{aligned}
\ee
Moreover, the following assertions hold.

 {\rm(i)} {\bf Representation and evolution of $\dbP$.}
For any $s\in[0,T]$ and
$\xi,\eta\in L^2_{\cF_s}(\O;\dbR^n)$,
\bel{ob-linear-representation}
\dbE\lan\dbP(s)\xi,\eta\ran
=\dbE\Big[
\lan\dbG \mathcal X^{s,\xi}(T),\mathcal X^{s,\eta}(T)\ran
+\int_s^T\big\lan\BF[\mathcal X^{s,\xi}(\cdot)](r),\mathcal X^{s,\eta}(r)\big\ran \mathrm{d}r
\Big].
\ee
Furthermore, the following backward evolution
identity holds:
\bel{ob-evolution}
\dbE\lan\dbP(s)\xi,\eta\ran
=\dbE\Big[
\lan\dbP(r)U(r,s)\xi,U(r,s)\eta\ran
+\int_s^r\big\lan\BF[\mathcal X^{s,\xi}(\cdot)](\tau),
\mathcal X^{s,\eta}(\tau)\big\ran \mathrm{d}\tau
\Big],\q r\in[s,T].
\ee
For any $s\in[0,T)$,
$\xi_i\in L^2_{\cF_s}(\O;\dbR^n)$ and
$a_i(\cdot)\in L^2_\dbF(\O;L^2(s,T;\dbR^n))$,
$i=1,2$, we have the drift-input identity
\bel{ob-drift-identity}
\begin{aligned}
&\dbE\Big[
\lan\dbG \mathcal X^{s;\xi_1,a_1,0}(T),
\mathcal X^{s;\xi_2,a_2,0}(T)\ran
+\int_s^T
\big\lan\BF[\mathcal X^{s;\xi_1,a_1,0}(\cdot)](r),
\mathcal X^{s;\xi_2,a_2,0}(r)\big\ran \mathrm{d}r
\Big]\\
&=\dbE\Big[
\lan\dbP(s)\xi_1,\xi_2\ran
+\int_s^T\Big(
\big\lan\dbP[a_1(\cdot)](r),
\mathcal X^{s;\xi_2,a_2,0}(r)\big\ran
+\big\lan\dbP[\mathcal X^{s;\xi_1,a_1,0}(\cdot)](r),
a_2(r)\big\ran
\Big)\mathrm{d}r
\Big].
\end{aligned}
\ee

 {\rm(ii)} {\bf Representations of $\dbL$ and $\dbK$.}
For any $s\in[0,T)$,
$\xi\in L^2_{\cF_s}(\O;\dbR^n)$,
$a_0(\cdot),c(\cdot),c_i(\cdot)
\in L^2_\dbF(\O;L^2(s,T;\dbR^n))$, $i=1,2$,
we have
\bel{ob-L-K-formulas}
\begin{aligned}
&\dbE\int_s^T\!\!
\big\lan\dbL_s[\xi,a_0(\cdot)](r),c(r)\big\ran \mathrm{d}r=\dbE\Big[
\lan\dbG\mathcal X^{s;\xi,a_0,0}(T),
\mathcal X^{s;0,0,c}(T)\ran \\
&\qq\qq\qq\qq\qq\qq\q
+\int_s^T\!\!
\big(
\big\lan\BF[\mathcal X^{s;\xi,a_0,0}(\cdot)](r),
\mathcal X^{s;0,0,c}(r)\big\ran
-\big\lan\dbP[a_0(\cdot)](r),
\mathcal X^{s;0,0,c}(r)\big\ran
\big)\mathrm{d}r
\Big],\\[2mm]
&\dbE\int_s^T\!\!
\big\lan\dbK_s[c_1(\cdot)](r),c_2(r)\big\ran \mathrm{d}r =\dbE\Big[
\lan\dbG\mathcal X^{s;0,0,c_1}(T),
\mathcal X^{s;0,0,c_2}(T)\ran
+\int_s^T\!\!
\big\lan\BF[\mathcal X^{s;0,0,c_1}(\cdot)](r),
\mathcal X^{s;0,0,c_2}(r)\big\ran \mathrm{d}r
\Big].
\end{aligned}\!\!\!\!\!
\ee

 {\rm(iii)} {\bf Nonnegativity.}
If $\dbG\ges0$ and $\BF\ges0$, then
$$
\dbP(s)\ges0,\q s\in[0,T],\qquad
\dbK_s\ges0,\q s\in[0,T).
$$

 {\rm(iv)} {\bf Stability with respect to the data.}
For $j=1,2$, let $(\dbP_j,\dbL_j,\dbK_j)$
be the generalized transposition solution
associated with $(\dbA,\dbC;\dbG_j,\BF_j)$.
Then
\bel{ob-transposition-stability}
 \sup_{s\in[0,T]}\|\dbP_1(s)-\dbP_2(s)\|
+\sup_{s\in[0,T)}
\big(\|\dbL_{1,s}-\dbL_{2,s}\|
+\|\dbK_{1,s}-\dbK_{2,s}\|\big)\les K\big(
\|\dbG_1-\dbG_2\|+T\|\BF_1-\BF_2\|
\big).
\ee
The constant $K$ in \rf{ob-P-bound} and
\rf{ob-transposition-stability} depends only on
$T,\|\dbA\|$ and $\|\dbC\|$.
\ep

\it Proof. \rm
(i)   Construction and representation of $\dbP$.

\ss

 {\it Step 1. Construction of the operator family
$\{\dbP(s)\}_{s\in[0,T]}$.}
For any $s\in[0,T]$, define
$$
\begin{aligned}
\cB_s(\xi,\eta)
:=\dbE\Big[
\lan\dbG \mathcal X^{s,\xi}(T),\mathcal X^{s,\eta}(T)\ran
+\int_s^T\big\lan\BF[\mathcal X^{s,\xi}(\cdot)](r),
\mathcal X^{s,\eta}(r)\big\ran \mathrm{d}r
\Big],
\q \xi,\eta\in L^2_{\cF_s}(\O;\dbR^n).
\end{aligned}
$$
By the linearity of the state equation and the
self-adjointness of $\dbG$ and $\BF$, $\cB_s$ is a
symmetric bilinear form on
$L^2_{\cF_s}(\O;\dbR^n)\times
L^2_{\cF_s}(\O;\dbR^n)$.
Moreover, by \rf{ob-flow-est},
$$
|\cB_s(\xi,\eta)|
\les K(\|\dbG\|+(T-s)\|\BF\|)
\big(\dbE|\xi|^2\big)^{\frac{1}{2}}
\big(\dbE|\eta|^2\big)^{\frac{1}{2}}.
$$
Hence, by the Riesz representation theorem, there exists
a unique $\dbP(s)\in\cS(L^2_{\cF_s}(\O;\dbR^n))$ such that
$$
\dbE\lan\dbP(s)\xi,\eta\ran=\cB_s(\xi,\eta),
\q \xi,\eta\in L^2_{\cF_s}(\O;\dbR^n),
$$
which gives \rf{ob-linear-representation}   and
$$
\|\dbP(s)\|\les K(\|\dbG\|+(T-s)\|\BF\|).
$$
Clearly, $\dbP(T)=\dbG$, and $\dbP(s)\ges0$ whenever
$\dbG\ges0$ and $\BF\ges0$.

\ms

 {\it Step 2. Backward evolution identity \eqref{ob-evolution}.}
For any $r\in[s,T]$, by the flow property
\rf{ob-flow}, we have
$$
\mathcal X^{s,\xi}(\tau)
=U(\tau,s)\xi
=U(\tau,r)U(r,s)\xi
=\mathcal X^{r,U(r,s)\xi}(\tau),\q \tau\in[r,T],
$$
and similarly for $\mathcal X^{s,\eta}(\cdot)$.
Hence, by the time-locality of $\BF$ and
\rf{ob-linear-representation} applied at $r$,
$$
\begin{aligned}
&\dbE\Big[
\lan\dbG \mathcal X^{s,\xi}(T),\mathcal X^{s,\eta}(T)\ran
+\int_r^T
\big\lan\BF[\mathcal X^{s,\xi}(\cdot)](\tau),
\mathcal X^{s,\eta}(\tau)\big\ran \mathrm{d}\tau
\Big]\\
&=\dbE\Big[
\lan\dbG \mathcal X^{r,U(r,s)\xi}(T),
\mathcal X^{r,U(r,s)\eta}(T)\ran
+\int_r^T
\big\lan\BF[\mathcal X^{r,U(r,s)\xi}(\cdot)](\tau),
\mathcal X^{r,U(r,s)\eta}(\tau)\big\ran \mathrm{d}\tau
\Big]\\
&=\dbE\lan\dbP(r)U(r,s)\xi,U(r,s)\eta\ran.
\end{aligned}
$$
Consequently, splitting the integral in
\rf{ob-linear-representation} at $r$, we obtain
$$
\begin{aligned}
\dbE\lan\dbP(s)\xi,\eta\ran
=\dbE\Big[
\lan\dbP(r)U(r,s)\xi,U(r,s)\eta\ran
+\int_s^r
\big\lan\BF[\mathcal X^{s,\xi}(\cdot)](\tau),
\mathcal X^{s,\eta}(\tau)\big\ran \mathrm{d}\tau
\Big].
\end{aligned}
$$

{\it Step 3. Construction of the process operator $\dbP$.}
For any $X(\cdot)\in L^2_\dbF(\O;L^2(0,T;\dbR^n))$, define
$$
\dbP[X(\cdot)](s):=\dbP(s)X(s),
\q \hbox{a.e. }s\in[0,T].
$$
We shall show that this defines a bounded self-adjoint
time-local operator
$
\dbP:L^2_\dbF(\O;L^2(0,T;\dbR^n))
\longrightarrow L^2_\dbF(\O;L^2(0,T;\dbR^n)),
$
and hence $\dbP\in\sP[0,T]$.

\ss

To verify the well-definedness of $\dbP$, we first establish
the strong operator measurability of the family
$\{\dbP(s)\}_{s\in[0,T]}$ by extending
each $\dbP(s)$ to an operator on the common Hilbert
space $L^2_{\cF_T}(\O;\dbR^n)$.
For this, let
$$
\Pi_s\xi:=\dbE[\xi\mid\cF_s],\q
\xi\in L^2_{\cF_T}(\O;\dbR^n),
$$
be the orthogonal projection from
$L^2_{\cF_T}(\O;\dbR^n)$ onto
$L^2_{\cF_s}(\O;\dbR^n)$.
Since
$
L^2_{\cF_s}(\O;\dbR^n)
\subseteq L^2_{\cF_T}(\O;\dbR^n),$ $ s\in[0,T],
$
we may regard
$$
\dbP(s)\Pi_s\in\cS\big(L^2_{\cF_T}(\O;\dbR^n)\big),
\q
\|\dbP(s)\Pi_s\|=\|\dbP(s)\|.
$$
For any $s\in[0,T]$ and $r\in[s,T]$, and for
$\xi,\eta\in L^2_{\cF_s}(\O;\dbR^n)$,
\rf{ob-evolution} gives
$$
\begin{aligned}
&\dbE\lan(\dbP(r)-\dbP(s))\xi,\eta\ran
=\dbE\Big[
\lan\dbP(r)(\xi-U(r,s)\xi),\eta\ran
+\lan\dbP(r)U(r,s)\xi,\eta-U(r,s)\eta\ran\\
&\qq\qq\qq\qq\qq\qq
-\int_s^r\big\lan\BF[\mathcal X^{s,\xi}(\cdot)] (\tau),
\mathcal X^{s,\eta}(\tau)\big\ran \mathrm{d}\tau
\Big].
\end{aligned}
$$
Hence, by \rf{ob-flow-est} and the uniform boundedness
of $\{\dbP(s)\}_{s\in[0,T]}$,
$$
|\dbE\lan(\dbP(r)-\dbP(s))\xi,\eta\ran|
\les K\big((r-s)+\sqrt{r-s}\big)
\big(\dbE|\xi|^2\big)^{\frac{1}{2}}
\big(\dbE|\eta|^2\big)^{\frac{1}{2}},
$$
where $K$ may also depend on $\|\dbG\|$ and $\|\BF\|$.

\ss

Consequently, for any $\xi,\eta\in L^2_{\cF_T}(\O;\dbR^n)$,
by the properties of orthogonal projections, the uniform
boundedness of $\dbP(s)$ and the preceding estimate
applied to $\Pi_s\xi,\Pi_s\eta\in L^2_{\cF_s}(\O;\dbR^n)$,
we obtain
$$
\begin{aligned}
&\q |\dbE\lan(\dbP(r)\Pi_r-\dbP(s)\Pi_s)\xi,\eta\ran|
=|\dbE\lan\dbP(r)\Pi_r\xi,\Pi_r\eta\ran
-\dbE\lan\dbP(s)\Pi_s\xi,\Pi_s\eta\ran|\\
&\les|\dbE\lan\dbP(r)(\Pi_r\xi-\Pi_s\xi),\Pi_r\eta\ran|
+|\dbE\lan\dbP(r)\Pi_s\xi,\Pi_r\eta-\Pi_s\eta\ran|
+|\dbE\lan(\dbP(r)-\dbP(s))\Pi_s\xi,\Pi_s\eta\ran|\\
&\les K\Big[
\big(\dbE|\Pi_r\xi-\Pi_s\xi|^2\big)^{\frac{1}{2}}
\big(\dbE|\eta|^2\big)^{\frac{1}{2}}
+\big(\dbE|\xi|^2\big)^{\frac{1}{2}}
\big(\dbE|\Pi_r\eta-\Pi_s\eta|^2\big)^{\frac{1}{2}}\\
&\qq\qq
+\big((r-s)+\sqrt{r-s}\big)
\big(\dbE|\xi|^2\big)^{\frac{1}{2}}
\big(\dbE|\eta|^2\big)^{\frac{1}{2}}
\Big].
\end{aligned}
$$
Since $s\mapsto\Pi_s\xi$ is continuous in
$L^2_{\cF_T}(\O;\dbR^n)$ under the Brownian filtration,
it follows that the family
$\{\dbP(s)\Pi_s\}_{s\in[0,T]}$ is continuous
in the weak operator sense.
By the separability of $L^2_{\cF_T}(\O;\dbR^n)$
and Pettis' measurability theorem, the mapping
$
s\mapsto\dbP(s)\Pi_s\xi
$
is strongly measurable for every
$\xi\in L^2_{\cF_T}(\O;\dbR^n)$.

\ss

We next show that $\dbP[X(\cdot)]$ admits a $\dbF$-progressively measurable and square-integrable
representative for every
$X(\cdot)\in L^2_\dbF(\O;L^2(0,T;\dbR^n))$.
The mapping $s\mapsto X(s)$ is strongly measurable
in $L^2_{\cF_T}(\O;\dbR^n)$, and
$
\Pi_s X(s)=X(s),$ a.e. $s\in[0,T].
$
By the strong operator measurability and uniform
boundedness of $\{\dbP(s)\Pi_s\}_{s\in[0,T]}$,
the mapping
$$
s\mapsto\dbP(s)\Pi_s X(s)=\dbP(s)X(s)
$$
is strongly measurable in $L^2_{\cF_T}(\O;\dbR^n)$.
Moreover,
$
\dbP(s)X(s)\in L^2_{\cF_s}(\O;\dbR^n),$
a.e. $s\in[0,T],
$
and
$$
\begin{aligned}
\dbE\int_0^T|\dbP(s)X(s)|^2\mathrm{d}s
\les\int_0^T\|\dbP(s)\|^2\dbE|X(s)|^2\mathrm{d}s
\les\sup_{s\in[0,T]}\|\dbP(s)\|^2
\dbE\int_0^T|X(s)|^2\mathrm{d}s.
\end{aligned}
$$
To establish the existence of a progressively
measurable representative, set
$
Y(s):=\dbP(s)X(s),$ a.e. $s\in[0,T],
$
and extend $Y(\cdot)$ by zero outside $[0,T]$.
For any $\e>0$, define
$$
Y_\e(s):=\frac{1}{\e}\int_{(s-\e)\vee0}^{s}Y(r)\mathrm{d}r,
\q s\in[0,T],
$$
where the integral is understood in
$L^2_{\cF_T}(\O;\dbR^n)$.
Since
$
Y(r)\in L^2_{\cF_r}(\O;\dbR^n)
\subseteq L^2_{\cF_s}(\O;\dbR^n),$
a.e. $r\les s,
$
and $L^2_{\cF_s}(\O;\dbR^n)$ is a closed subspace of
$L^2_{\cF_T}(\O;\dbR^n)$, we have
$
Y_\e(s)\in L^2_{\cF_s}(\O;\dbR^n),$
$ s\in[0,T].
$
Moreover, by taking a jointly measurable representative
of $Y(\cdot)$ and integrating pathwise in time,
we see that $Y_\e(\cdot)$ admits a continuous adapted
version and hence a $\dbF$-progressively measurable version.

By the continuity of translations in
$L^2(\dbR;L^2_{\cF_T}(\O;\dbR^n))$, we have
$$
\lim_{\e\downarrow0}\dbE\int_0^T
|Y_\e(s)-Y(s)|^2\mathrm{d}s=0.
$$
Since
$
Y_\e(\cdot)\in L^2_\dbF(\O;L^2(0,T;\dbR^n)), $
$ \e>0,
$
and $L^2_\dbF(\O;L^2(0,T;\dbR^n))$ is a closed
subspace of $L^2(0,T;L^2_{\cF_T}(\O;\dbR^n))$,
we conclude that $Y(\cdot)$ admits a progressively
measurable representative belonging to
$L^2_\dbF(\O;L^2(0,T;\dbR^n))$.

\ss

Consequently, the process operator $\dbP$ is well defined.
By linearity and the preceding estimate, we have
$$
\dbP\in\cL\big(L^2_\dbF(\O;L^2(0,T;\dbR^n))\big),
\q
\|\dbP\|\les\sup_{s\in[0,T]}\|\dbP(s)\|.
$$
Furthermore, by the self-adjointness of $\dbP(s)$,
$$
\begin{aligned}
&\dbE\int_0^T\big\lan\dbP[X(\cdot)](s),Y(s)\big\ran \mathrm{d}s
=\dbE\int_0^T\big\lan\dbP(s)X(s),Y(s)\big\ran \mathrm{d}s\\
&=\dbE\int_0^T\big\lan X(s),\dbP(s)Y(s)\big\ran \mathrm{d}s
=\dbE\int_0^T\big\lan X(s),\dbP[Y(\cdot)] (s)\big\ran \mathrm{d}s,
\end{aligned}
$$
for any $X(\cdot),Y(\cdot)\in
L^2_\dbF(\O;L^2(0,T;\dbR^n))$.
For any deterministic subinterval $J\subseteq[0,T]$,
$$
\dbP[\mathbf{1}_J(\cdot)X(\cdot)] (s)
=\dbP(s)(\mathbf{1}_J(s)X(s))
=\mathbf{1}_J(s)\dbP(s)X(s)
=\mathbf{1}_J(s)\dbP[X(\cdot)] (s).
$$
Therefore, $\dbP$ is bounded, self-adjoint and time-local,
and hence $\dbP\in\sP[0,T]$.
Combining the above estimates yields
$$
\|\dbP\|\les\sup_{s\in[0,T]}\|\dbP(s)\|
\les K(\|\dbG\|+T\|\BF\|).
$$

 {\it Step 4. Duality and the drift-input identity  \rf{ob-drift-identity}.}
For any test trajectory $\mathcal X^{s;\xi_1,a_1,c_1}(\cdot)$,
consider the following vector-valued BSDE with
operator coefficients:
\bel{ob-vector-adjoint}
\left\{\begin{aligned}
&\mathrm{d}Y_1(r)=-\big(
\dbA^*[Y_1(\cdot)](r)
+\dbC^*[Z_1(\cdot)](r)
+\BF[\mathcal X^{s;\xi_1,a_1,c_1}(\cdot)](r)
\big)\mathrm{d}r
+Z_1(r)\mathrm{d}W(r),\q r\in[s,T],\\
&Y_1(T)=\dbG \mathcal X^{s;\xi_1,a_1,c_1}(T).
\end{aligned}\right.
\ee
By Proposition~\ref{bsde-wellposed} with $p=2$, equation
\rf{ob-vector-adjoint} admits a unique  solution
$
(Y_1(\cdot),Z_1(\cdot))
\in L^2_\dbF(\O;C([s,T];\dbR^n))
\times L^2_\dbF(\O;L^2(s,T;\dbR^n)).
$
Applying It\^o's formula to
$\lan Y_1(r),\mathcal X^{s;\xi_2,a_2,c_2}(r)\ran$
and using the adjoint relations after integration
and expectation, we obtain
\bel{ob-vector-duality}
\begin{aligned}
&\dbE\Big[
\lan\dbG \mathcal X^{s;\xi_1,a_1,c_1}(T),
\mathcal X^{s;\xi_2,a_2,c_2}(T)\ran
+\int_s^T
\big\lan\BF[\mathcal X^{s;\xi_1,a_1,c_1}(\cdot)](r),
\mathcal X^{s;\xi_2,a_2,c_2}(r)\big\ran \mathrm{d}r
\Big]\\
&=\dbE\Big[
\lan Y_1(s),\xi_2\ran
+\int_s^T\big(
\big\lan Y_1(r),a_2(r)\big\ran
+\big\lan Z_1(r),c_2(r)\big\ran
\big)\mathrm{d}r
\Big].
\end{aligned}
\ee

\ss

 {\it (a) The homogeneous case.}
Suppose that $a_1(\cdot)=c_1(\cdot)=0$.
For any $r\in[s,T]$ and
$\eta\in L^2_{\cF_r}(\O;\dbR^n)$,
by \rf{ob-vector-duality} applied on $[r,T]$,
the flow property \rf{ob-flow},
the time-locality of $\BF$ and
\rf{ob-linear-representation}, we have
$$
\begin{aligned}
&\dbE\lan Y_1(r),\eta\ran
=\dbE\Big[
\lan\dbG \mathcal X^{s,\xi_1}(T),\mathcal X^{r,\eta}(T)\ran
+\int_r^T
\big\lan\BF[\mathcal X^{s,\xi_1}(\cdot)](\tau),
\mathcal X^{r,\eta}(\tau)\big\ran \mathrm{d}\tau
\Big]\\
&=\dbE\Big[
\lan\dbG \mathcal X^{r,\mathcal X^{s,\xi_1}(r)}(T),
\mathcal X^{r,\eta}(T)\ran
+\int_r^T
\big\lan\BF[\mathcal X^{r,\mathcal X^{s,\xi_1}(r)}(\cdot)](\tau),
\mathcal X^{r,\eta}(\tau)\big\ran \mathrm{d}\tau
\Big]\\
&=\dbE\lan\dbP(r)\mathcal X^{s,\xi_1}(r),\eta\ran.
\end{aligned}
$$
Since $\eta\in L^2_{\cF_r}(\O;\dbR^n)$ is arbitrary,
we obtain
\bel{ob-hom-adjoint}
Y_1(r)=\dbP(r)\mathcal X^{s,\xi_1}(r)
\q\hbox{in } L^2_{\cF_r}(\O;\dbR^n),\q r\in[s,T].
\ee

 {\it (b) The case with drift inputs.}
We now suppose that $c_1(\cdot)=c_2(\cdot)=0$,
while $a_1(\cdot)$ and $a_2(\cdot)$ are arbitrary.
For any $r\in[s,T]$ and
$\eta\in L^2_{\cF_r}(\O;\dbR^n)$,
applying \rf{ob-vector-duality} on $[r,T]$,
using the self-adjointness of $\dbG$ and $\BF$,
and applying \rf{ob-vector-duality} again with
the two test trajectories interchanged, together with
\rf{ob-hom-adjoint}, we obtain
$$
\begin{aligned}
&\dbE\lan Y_1(r),\eta\ran =\dbE\Big[
\lan\dbG \mathcal X^{s;\xi_1,a_1,0}(T),\mathcal X^{r,\eta}(T)\ran
+\int_r^T
\big\lan\BF[\mathcal X^{s;\xi_1,a_1,0}(\cdot)] (\tau),
\mathcal X^{r,\eta}(\tau)\big\ran \mathrm{d}\tau
\Big]\\
&=\dbE\Big[
\lan\dbG \mathcal X^{r,\eta}(T),\mathcal X^{s;\xi_1,a_1,0}(T)\ran
+\int_r^T
\big\lan\BF[\mathcal X^{r,\eta}(\cdot)] (\tau),
\mathcal X^{s;\xi_1,a_1,0}(\tau)\big\ran \mathrm{d}\tau
\Big]\\
&=\dbE\Big[
\lan\dbP(r)\eta,\mathcal X^{s;\xi_1,a_1,0}(r)\ran
+\int_r^T
\big\lan\dbP[\mathcal X^{r,\eta}(\cdot)] (\tau),
a_1(\tau)\big\ran \mathrm{d}\tau
\Big]\\
&=\dbE\Big[
\lan\dbP(r)\mathcal X^{s;\xi_1,a_1,0}(r),\eta\ran
+\int_r^T
\big\lan\dbP[a_1(\cdot)] (\tau),
\mathcal X^{r,\eta}(\tau)\big\ran \mathrm{d}\tau
\Big].
\end{aligned}
$$

Let $(\widetilde Y(\cdot),\widetilde Z(\cdot))$
be the unique adapted solution to the auxiliary BSDE
$$
\left\{\begin{aligned}
&\mathrm{d}\widetilde Y(r)=-\big(
\dbA^*[\widetilde Y(\cdot)](r)
+\dbC^*[\widetilde Z(\cdot)](r)
+\dbP[a_1(\cdot)](r)
\big)\mathrm{d}r
+\widetilde Z(r)\mathrm{d}W(r),\q r\in[s,T],\\
&\widetilde Y(T)=0.
\end{aligned}\right.
$$
By the same vector-valued duality relation applied
to $(\widetilde Y(\cdot),\widetilde Z(\cdot))$
and $\mathcal X^{r,\eta}(\cdot)$,
$$
\dbE\lan\widetilde Y(r),\eta\ran
=\dbE\int_r^T
\big\lan\dbP[a_1(\cdot)] (\tau),
\mathcal X^{r,\eta}(\tau)\big\ran \mathrm{d}\tau.
$$
Consequently,
$$
\dbE\lan
Y_1(r)-\dbP(r)\mathcal X^{s;\xi_1,a_1,0}(r)
-\widetilde Y(r),\eta
\ran=0,
$$
which implies
$$
Y_1(r)=\dbP(r)\mathcal X^{s;\xi_1,a_1,0}(r)
+\widetilde Y(r), \q\hbox{in } L^2_{\cF_r}(\O;\dbR^n),\q r\in[s,T].
$$

Applying the same duality relation to
$(\widetilde Y(\cdot),\widetilde Z(\cdot))$
and $\mathcal X^{s;\xi_2,a_2,0}(\cdot)$, we have
$$
\dbE\Big[
\lan\widetilde Y(s),\xi_2\ran
+\int_s^T\big\lan\widetilde Y(r),a_2(r)\big\ran \mathrm{d}r
\Big]
=\dbE\int_s^T
\big\lan\dbP[a_1(\cdot)](r),
\mathcal X^{s;\xi_2,a_2,0}(r)\big\ran \mathrm{d}r.
$$
Substituting the above relations into
\rf{ob-vector-duality}, we obtain
$$
\begin{aligned}
&\dbE\Big[
\lan\dbG \mathcal X^{s;\xi_1,a_1,0}(T),
\mathcal X^{s;\xi_2,a_2,0}(T)\ran
+\int_s^T
\big\lan\BF[\mathcal X^{s;\xi_1,a_1,0}(\cdot)] (r),
\mathcal X^{s;\xi_2,a_2,0}(r)\big\ran \mathrm{d}r
\Big]\\
&=\dbE\Big[
\lan Y_1(s),\xi_2\ran
+\int_s^T\big\lan Y_1(r),a_2(r)\big\ran \mathrm{d}r
\Big]\\
&=\dbE\Big[
\lan\dbP(s)\xi_1,\xi_2\ran
+\int_s^T
\big\lan\dbP[\mathcal X^{s;\xi_1,a_1,0}(\cdot)] (r),
a_2(r)\big\ran \mathrm{d}r+
\lan\widetilde Y(s),\xi_2\ran
+\int_s^T\big\lan\widetilde Y(r),a_2(r)\big\ran \mathrm{d}r
\Big]\\
&=\dbE\Big[
\lan\dbP(s)\xi_1,\xi_2\ran
+\int_s^T\Big(
\big\lan\dbP[a_1(\cdot)] (r),
\mathcal X^{s;\xi_2,a_2,0}(r)\big\ran
+\big\lan\dbP[\mathcal X^{s;\xi_1,a_1,0}(\cdot)] (r),
a_2(r)\big\ran
\Big)\mathrm{d}r
\Big].
\end{aligned}
$$
Then, \rf{ob-drift-identity} is proved.

\ms
 (ii) Construction and representation of $\dbL_s$ and $\dbK_s$.

\ss

 {\it Step 1. Construction of $\dbL_s$ and $\dbK_s$.}
For any $s\in[0,T)$, $\xi\in L^2_{\cF_s}(\O;\dbR^n)$, and
$a_0(\cdot),c(\cdot),c_i(\cdot)
\in L^2_\dbF(\O;L^2(s,T;\dbR^n))$, $i=1,2$, define
$$
\begin{aligned}
&\cB_s^{(1)}\big((\xi,a_0(\cdot)),c(\cdot)\big)
:=\dbE\Big[
\lan\dbG \mathcal X^{s;\xi,a_0,0}(T),\mathcal X^{s;0,0,c}(T)\ran\\
&\hskip 3cm
+\int_s^T
\big\lan\BF[\mathcal X^{s;\xi,a_0,0}(\cdot)] (r),
\mathcal X^{s;0,0,c}(r)\big\ran \mathrm{d}r
-\int_s^T
\big\lan\dbP[a_0(\cdot)] (r),\mathcal X^{s;0,0,c}(r)\big\ran \mathrm{d}r
\Big],\\[2mm]
&\cB_s^{(2)}(c_1(\cdot),c_2(\cdot))
:=\dbE\Big[
\lan\dbG \mathcal X^{s;0,0,c_1}(T),\mathcal X^{s;0,0,c_2}(T)\ran
+\int_s^T
\big\lan\BF[\mathcal X^{s;0,0,c_1}(\cdot)] (r),
\mathcal X^{s;0,0,c_2}(r)\big\ran \mathrm{d}r
\Big].
\end{aligned}
$$
By the linearity of the state equation,
$\cB_s^{(1)}$ and $\cB_s^{(2)}$ are bilinear forms on
$$
\big(L^2_{\cF_s}(\O;\dbR^n)\times
L^2_\dbF(\O;L^2(s,T;\dbR^n))\big)
\times L^2_\dbF(\O;L^2(s,T;\dbR^n))
\mbox{ and }
L^2_\dbF(\O;L^2(s,T;\dbR^n))
\times L^2_\dbF(\O;L^2(s,T;\dbR^n)),
$$
respectively. Moreover, $\cB_s^{(2)}$ is symmetric
by the self-adjointness of $\dbG$ and $\BF$.

By \rf{ob-flow-est} and the preceding bound for $\dbP$,
$$
\begin{aligned}
&|\cB_s^{(1)}((\xi,a_0(\cdot)),c(\cdot))|
\les K(\|\dbG\|+T\|\BF\|)
\Big(\big(\dbE|\xi|^2\big)^{\frac{1}{2}}
+\Big(\dbE\int_s^T|a_0(r)|^2\mathrm{d}r\Big)^{\frac{1}{2}}\Big)
\Big(\dbE\int_s^T|c(r)|^2\mathrm{d}r\Big)^{\frac{1}{2}},\\
&|\cB_s^{(2)}(c_1(\cdot),c_2(\cdot))|
\les K(\|\dbG\|+T\|\BF\|)
\Big(\dbE\int_s^T|c_1(r)|^2\mathrm{d}r\Big)^{\frac{1}{2}}
\Big(\dbE\int_s^T|c_2(r)|^2\mathrm{d}r\Big)^{\frac{1}{2}}.
\end{aligned}
$$
Hence, by the Riesz representation theorem, there exist
unique operators
$$
\begin{aligned}
&\dbL_s\in
\cL\big(L^2_{\cF_s}(\O;\dbR^n)\times
L^2_\dbF(\O;L^2(s,T;\dbR^n));\,
L^2_\dbF(\O;L^2(s,T;\dbR^n))\big),\\
&\dbK_s\in
\cS\big(L^2_\dbF(\O;L^2(s,T;\dbR^n))\big),
\end{aligned}
$$
such that
$$
\begin{aligned}
&\cB_s^{(1)}((\xi,a_0(\cdot)),c(\cdot))
=\dbE\int_s^T
\big\lan\dbL_s[\xi,a_0(\cdot)] (r),c(r)\big\ran \mathrm{d}r,\\
&\cB_s^{(2)}(c_1(\cdot),c_2(\cdot))
=\dbE\int_s^T
\big\lan\dbK_s[c_1(\cdot)] (r),c_2(r)\big\ran \mathrm{d}r.
\end{aligned}
$$
These identities give \rf{ob-L-K-formulas}.
Moreover,
$$
\sup_{s\in[0,T)}
\big(\|\dbL_s\|+\|\dbK_s\|\big)
\les K(\|\dbG\|+T\|\BF\|).
$$
If $\dbG\ges0$ and $\BF\ges0$, then
$\cB_s^{(2)}(c(\cdot),c(\cdot))\ges0$ for any
$c(\cdot)\in L^2_\dbF(\O;L^2(s,T;\dbR^n))$,
which implies $\dbK_s\ges0$.

\ss

 {\it Step 2. Verification of \rf{ob-transposition}.}
By the linearity of \rf{ob-test},
$$
\mathcal X^{s;\xi_i,a_i,c_i}(\cdot)
=\mathcal X^{s;\xi_i,a_i,0}(\cdot)
+\mathcal X^{s;0,0,c_i}(\cdot),\q i=1,2.
$$
Substituting this decomposition into the left-hand side
of \rf{ob-transposition} yields four bilinear
pairings, corresponding to
$$
\begin{aligned}
&\big(\mathcal X^{s;\xi_1,a_1,0}(\cdot),
\mathcal X^{s;\xi_2,a_2,0}(\cdot)\big),\q
\big(\mathcal X^{s;\xi_1,a_1,0}(\cdot),
\mathcal X^{s;0,0,c_2}(\cdot)\big),\\
&\big(\mathcal X^{s;0,0,c_1}(\cdot),
\mathcal X^{s;\xi_2,a_2,0}(\cdot)\big),\q
\big(\mathcal X^{s;0,0,c_1}(\cdot),
\mathcal X^{s;0,0,c_2}(\cdot)\big).
\end{aligned}
$$
Applying the drift-input identity
\rf{ob-drift-identity} to the first pairing
and the representation formulas
\rf{ob-L-K-formulas} for $\dbL_s$ and $\dbK_s$
to the remaining three, and using the self-adjointness
of $\dbP$, $\dbG$ and $\BF$, we obtain
\rf{ob-transposition}.
Consequently, $(\dbP,\dbL,\dbK)$ is a generalized
transposition solution to {\bf(GOBE)}, satisfying
\rf{ob-P-bound}--\rf{ob-L-K-formulas}.
\ms

 {\it Step 3. Uniqueness.}
Taking $a_i(\cdot)=c_i(\cdot)=0$, $i=1,2$,
in \rf{ob-transposition} yields
\rf{ob-linear-representation}, which, together
with $\dbP(T)=\dbG$, uniquely determines $\dbP(s)$
for all $s\in[0,T]$.
Next, taking $c_1(\cdot)=0$, $\xi_2=0$ and
$a_2(\cdot)=0$ yields the first identity in
\rf{ob-L-K-formulas}, which uniquely
determines $\dbL_s$.
Finally, taking $\xi_i=0$ and $a_i(\cdot)=0$,
$i=1,2$, yields the second identity in
\rf{ob-L-K-formulas}, which uniquely
determines $\dbK_s$.
This proves uniqueness.

\ms

Finally, the nonnegativity of $\dbP(s)$ and $\dbK_s$
under $\dbG\ges0$ and $\BF\ges0$ follows directly from
\rf{ob-linear-representation} and \rf{ob-L-K-formulas},
respectively.
By linearity and uniqueness, the difference of the
generalized transposition solutions to {\bf(GOBE)}
associated with $(\dbA,\dbC;\dbG_1,\BF_1)$ and
$(\dbA,\dbC;\dbG_2,\BF_2)$ is precisely the solution
to {\bf(GOBE)} associated with
$(\dbA,\dbC;\dbG_1-\dbG_2,\BF_1-\BF_2)$.
Thus, \rf{ob-transposition-stability} follows directly
from \rf{ob-P-bound}.
This proves (iii) and (iv).

\endpf

\bc{ob-homogeneous-adjoint}\sl
Let {\bf(H1)} hold and let $(\dbP,\dbL,\dbK)$ be
the generalized transposition solution to
{\bf(GOBE)} associated with $(\dbA,\dbC;\dbG,\BF)$.
For any $s\in[0,T)$ and
$\xi\in L^2_{\cF_s}(\O;\dbR^n)$,
let $(Y(\cdot),Z(\cdot))$ be the unique solution to
the following BSDE associated with the homogeneous
test trajectory $\mathcal X^{s,\xi}(\cdot)$:
\begin{equation*}
\left\{\begin{aligned}
&\mathrm{d}Y(r)=-\big(
\dbA^*[Y(\cdot)](r)
+\dbC^*[Z(\cdot)](r)
+\BF[\mathcal X^{s,\xi}(\cdot)](r)
\big)\mathrm{d}r+Z(r)\mathrm{d}W(r),\\
&Y(T)=\dbG\mathcal X^{s,\xi}(T).
\end{aligned}\right.
\end{equation*}
Then
\bel{ob-homogeneous-adjoint-pair}
\begin{aligned}
&Y(r)=\dbP(r)\mathcal X^{s,\xi}(r),
\q r\in[s,T],
\quad\hbox{in }L^2_{\cF_r}(\O;\dbR^n),\\
&Z(\cdot)=\dbL_s[\xi,0],
\quad\hbox{in }L^2_\dbF(\O;L^2(s,T;\dbR^n)).
\end{aligned}
\ee
\ec

\it Proof. \rm\
The first equality in \rf{ob-homogeneous-adjoint-pair}
follows from \rf{ob-hom-adjoint}.
For any $c(\cdot)\in L^2_\dbF(\O;L^2(s,T;\dbR^n))$,
taking $a_0(\cdot)=0$ in \rf{ob-L-K-formulas}
and applying the duality relation \rf{ob-vector-duality},
we have
$$
\begin{aligned}
&\dbE\int_s^T
\big\lan\dbL_s[\xi,0](r),c(r)\big\ran \mathrm{d}r =\dbE\Big[
\lan\dbG \mathcal X^{s,\xi}(T),
\mathcal X^{s;0,0,c}(T)\ran
+\int_s^T
\big\lan\BF[\mathcal X^{s,\xi}(\cdot)](r),
\mathcal X^{s;0,0,c}(r)\big\ran \mathrm{d}r
\Big]\\
&=\dbE\int_s^T\big\lan Z(r),c(r)\big\ran \mathrm{d}r.
\end{aligned}
$$
The arbitrariness of $c(\cdot)$ yields the second
equality in \rf{ob-homogeneous-adjoint-pair}.

\endpf

\ms
\begin{remark}\label{rem:ob-localization}\sl
{\bf(GOBE)}, together with its solution concept and
the preceding linear theory, extends to any deterministic
subinterval $[a,b]\subseteq[0,T]$ with $a<b$, with terminal
operator $\Gamma\in\cS(L^2_{\cF_b}(\O;\dbR^n))$,
running operator $\BF\in\sP[a,b]$, and all coefficients
restricted to $[a,b]$.
In particular, the estimates \rf{ob-P-bound} and
\rf{ob-transposition-stability} remain valid with
$T$ on the right-hand sides replaced by $b-a$
and with constants independent of $a$ and $b$.

Moreover, by the backward evolution identity
\rf{ob-evolution}, the restriction of the first
component $\dbP$ of the solution on $[0,T]$
to $[a,b]$ coincides with the first component
of the local {\bf(GOBE)} associated with
$(\dbA,\dbC;\dbP(b),\BF|_{[a,b]})$,
where the coefficient operators are restricted
to $[a,b]$.
\end{remark}

%

For fixed coefficient operators $\dbA,\dbC$ satisfying
{\bf(H1)}, a deterministic interval $[a,b]\subseteq[0,T]$
with $a<b$, and a terminal operator
$\Gamma\in\cS(L^2_{\cF_b}(\O;\dbR^n))$, define
the solution map
\bel{ob-linear-solution-map}
\mathcal P_\Gamma:\sP[a,b]\longrightarrow\sP[a,b],
\qquad \BF\longmapsto\dbP,
\ee
where $\dbP$ is the first component of the unique
generalized transposition solution to {\bf(GOBE)}
associated with $(\dbA,\dbC;\Gamma,\BF)$ on $[a,b]$,
with the coefficient operators restricted to $[a,b]$.

The following   estimate for the solution
map $\mathcal P_\Gamma$ will play a key role in
establishing the convergence of policy iteration in
Section~\ref{sec:riccati-policy-iteration}.

\ss

\bl{ob-linear-volterra}\sl\
For any $\BF_1,\BF_2\in\sP[a,b]$, we have
\bel{ob-volterra-est}
\|\big(\mathcal P_\Gamma(\BF_1)-\mathcal P_\Gamma(\BF_2)
\big)|_{[s,b]}\|
\les K\int_s^b\|(\BF_1-\BF_2)|_{[r,b]}\|\mathrm{d}r,
\q s\in[a,b),
\ee
where $K$ depends only on $T,\|\dbA\|$ and $\|\dbC\|$,
and is independent of $a,b$ and $\Gamma$.
\el

\it Proof. \rm\
For simplicity, write $\dbP_i:=\mathcal P_\Gamma(\BF_i)$,
$i=1,2$. By \rf{ob-linear-representation}, for
$\xi,\eta\in L^2_{\cF_s}(\O;\dbR^n)$,
$$
\begin{aligned}
\dbE\lan(\dbP_1(s)-\dbP_2(s))\xi,\eta\ran
=\dbE\int_s^b\big\lan(\BF_1-\BF_2)[\mathcal X^{s,\xi}(\cdot)](r),
\mathcal X^{s,\eta}(r)\big\ran \mathrm{d}r.
\end{aligned}
$$
For any partition $s=t_0<t_1<\cdots<t_k=b$,
by the time-locality of $\BF_1-\BF_2$ and
\rf{ob-flow-est}, we obtain
$$
\begin{aligned}
&\big|\dbE\lan(\dbP_1(s)-\dbP_2(s))\xi,\eta\ran\big|
\les\sum_{j=0}^{k-1}\|(\BF_1-\BF_2)|_{[t_j,t_{j+1}]}\|
\Big(\dbE\int_{t_j}^{t_{j+1}}|\mathcal X^{s,\xi}(r)|^2\mathrm{d}r\Big)^{\frac12}
\Big(\dbE\int_{t_j}^{t_{j+1}}|\mathcal X^{s,\eta}(r)|^2\mathrm{d}r\Big)^{\frac12}\\
&\les K\big(\dbE|\xi|^2\big)^{\frac12}
\big(\dbE|\eta|^2\big)^{\frac12}
\sum_{j=0}^{k-1}(t_{j+1}-t_j)
\|(\BF_1-\BF_2)|_{[t_j,b]}\|.
\end{aligned}
$$
Since $r\mapsto\|(\BF_1-\BF_2)|_{[r,b]}\|$ is bounded and
nonincreasing, letting the mesh tend to zero gives
$$
\|\dbP_1(s)-\dbP_2(s)\|
\les K\int_s^b\|(\BF_1-\BF_2)|_{[r,b]}\|\mathrm{d}r.
$$
Consequently,
$$
\|\big(\mathcal P_\Gamma(\BF_1)-\mathcal P_\Gamma(\BF_2)
\big)|_{[s,b]}\|
\les\sup_{r\in[s,b]}\|\dbP_1(r)-\dbP_2(r)\|
\les K\int_s^b\|(\BF_1-\BF_2)|_{[r,b]}\|\mathrm{d}r.
$$
\endpf

\section{Closed-loop representations of open-loop optimal controls}
\label{sec:open-loop-feedback}

As seen from the open-loop optimality system
\rf{FBSDE}--\rf{stationary}, the determination
of the optimal control involves an adjoint equation
with a terminal condition depending on $\bar X(T)$.
Such a characterization does not directly provide
a feedback law in terms of the current state.
This motivates us to seek a closed-loop representation
of the open-loop optimal control in the form
$
\bar u(\cdot)=\hTh[\bar X(\cdot)]+\bar v(\cdot),
$
see   \cite{Yong 2013,Sun-Xiong-Yong 2021,
Sun-Wang 2021,Mei-Wei-Yong 2024}. In the present operator framework, such a representation
is derived from the generalized transposition identity
and vector-valued duality, without invoking an
operator-valued It\^o formula.
Such a representation does not necessarily imply
closed-loop solvability, since the additional control
$\bar v(\cdot)$ may depend on the initial state.
The existence of a single optimal feedback strategy
valid for all admissible initial states is investigated
in the next section.

We first introduce the homogeneous version
associated with Problem (OLQ).
Let $J_{\rm h}(t,\xi;u(\cdot))$ denote the cost functional
\rf{operator-cost} evaluated along the solution
$X_{\rm h}^{t,\xi,u}(\cdot)$ to the homogeneous state
equation \rf{homogeneous-state}, with
$
\mathbbm{g}=\mathbbm{q}(\cdot)=\mathbbm{r}(\cdot)=0.
$
In particular,
$$
J^0(t;u(\cdot))=J_{\rm h}(t,0;u(\cdot)).
$$
The associated homogeneous LQ problem is formulated
as follows.

\ms

\no{\bf Problem (OLQ)$_{\rm h}$.}
For any given $t\in[0,T)$ and $\xi\in L^2_{\cF_t}(\O;\dbR^n)$,
find a control $\bar u(\cdot)\in\sU[t,T]$ such that
\bel{homogeneous-value}
J_{\rm h}(t,\xi;\bar u(\cdot))
=\inf_{u(\cdot)\in\sU[t,T]}
J_{\rm h}(t,\xi;u(\cdot)):=V_{\rm h}(t,\xi),
\ee
subject to the homogeneous state equation
\rf{homogeneous-state}.
The function $V_{\rm h}(\cdot,\cdot)$ is called
{\it the value function} of Problem (OLQ)$_{\rm h}$.

\subsection{Quadratic representation of the cost functional}

When regarded as a test trajectory in the transposition
identity, the solution $X_{\rm h}^{s,\xi,u}(\cdot)$
to \rf{homogeneous-state} is denoted by
$$
\mathcal X_{\rm h}^{s,\xi,u}(\cdot)
:=X_{\rm h}^{s,\xi,u}(\cdot)
=\mathcal X^{s;\xi,\dbB[u(\cdot)],\dbD[u(\cdot)]}(\cdot),
$$
where the last process is defined by \rf{ob-test}.

Under {\bf(H1)--(H2)}, fix $t\in[0,T)$ and
$\hTh\in\ThSpace[t,T]$.
For any $\xi\in L^2_{\cF_t}(\O;\dbR^n)$ and
$v(\cdot)\in\sU[t,T]$, let
$\mathcal X_{\rm h}^{t,\xi,\hTh,v}(\cdot)$
be the solution to the following homogeneous
closed-loop system:
\bel{ol-feedback-homogeneous-test}
\left\{\begin{aligned}
&\mathrm{d}\mathcal X(s)=\big(\widehat{\dbA}^{\hTh}[\mathcal X(\cdot)](s)
+\dbB[v(\cdot)](s)\big)\mathrm{d}s
+\big(\widehat{\dbC}^{\hTh}[\mathcal X(\cdot)](s)
+\dbD[v(\cdot)](s)\big)\mathrm{d}W(s),\\
&\mathcal X(t)=\xi.
\end{aligned}\right.
\ee
where $\widehat{\dbA}^{\hTh}$ and
$\widehat{\dbC}^{\hTh}$ are defined in
\rf{closed-loop-coefficients}.
The corresponding control is
$u(\cdot)=\hTh[\mathcal X_{\rm h}^{t,\xi,\hTh,v}(\cdot)]
+v(\cdot)$.
By linearity,
$$
\mathcal X_{\rm h}^{t,\xi,\hTh,v}(\cdot)
=\mathcal X_{\rm h}^{t,\xi,\hTh,0}(\cdot)
+\mathcal X^{\hTh}[v(\cdot)],\q
\mathcal X^{\hTh}[v(\cdot)]
:=\mathcal X_{\rm h}^{t,0,\hTh,v}(\cdot).
$$
By Proposition~\ref{state-wellposed},
$\mathcal X^{\hTh}$ is a bounded linear operator from
$\sU[t,T]$ to $L^2_\dbF(\O;L^2(t,T;\dbR^n))$.

\ss

We write $\text{\bf(GOBE)}_{\hTh}$ for the linear {\bf(GOBE)}  on $[t,T]$ with data
$(\widehat{\dbA}^{\hTh},\widehat{\dbC}^{\hTh};
\dbG,$ $\widehat{\dbQ}^{\hTh})$. By Proposition~\ref{ob-generalized-existence}
and Remark~\ref{rem:ob-localization}, it has a unique generalized transposition solution $(\dbP^{\hTh},\dbL^{\hTh},\dbK^{\hTh})$.

To obtain a quadratic representation of the cost
functional with respect to the additional control
$v(\cdot)$, we introduce the following operators
motivated by the transposition identity
\rf{ob-transposition}:
\bel{ol-feedback-residual-operators}
\begin{aligned}
&\mathcal N^{\hTh}\xi
:=\big(\dbB^*\dbP^{\hTh}+\widehat{\dbS}^{\hTh}\big)
[\mathcal X_{\rm h}^{t,\xi,\hTh,0}(\cdot)]
+\dbD^*\dbL_t^{\hTh}[\xi,0],\\
&\mathcal A^{\hTh}[v(\cdot)]
:=\big(\dbB^*\dbP^{\hTh}+\widehat{\dbS}^{\hTh}\big)
\mathcal X^{\hTh}[v(\cdot)]
+\dbD^*\dbL_t^{\hTh}\big[0,\dbB[v(\cdot)]\big],\\
&\mathcal R^{\hTh}
:=\dbR+\mathcal A^{\hTh}+\big(\mathcal A^{\hTh}\big)^*
+\dbD^*\dbK_t^{\hTh}\dbD.
\end{aligned}
\ee
By Propositions~\ref{state-wellposed}
and~\ref{ob-generalized-existence}, we have
$$
\mathcal N^{\hTh}\in
\cL(L^2_{\cF_t}(\O;\dbR^n);\sU[t,T]),\q
\mathcal A^{\hTh}\in\cL(\sU[t,T]),\q
\mathcal R^{\hTh}\in\cS(\sU[t,T]).
$$
Note that neither $\mathcal A^{\hTh}$ nor
$\mathcal R^{\hTh}$ is necessarily time-local.
For notational simplicity, the dependence of these
operators on the initial time $t$ is suppressed.

To identify the affine term in the cost functional
with respect to the additional control, we introduce
the reference state process
$\widetilde X^{\hTh}(\cdot):=X^{t,0,\hTh,0}(\cdot)$
and its associated adjoint processes
$(\widetilde Y^{\hTh}(\cdot),
\widetilde Z^{\hTh}(\cdot))$ as follows,
\bel{ol-feedback-reference-system}
\left\{\begin{aligned}
&\mathrm{d}\widetilde X^{\hTh}(s)=\big(
\widehat{\dbA}^{\hTh}[\widetilde X^{\hTh}(\cdot)](s)
+b(s)\big)\mathrm{d}s
+\big(\widehat{\dbC}^{\hTh}[\widetilde X^{\hTh}(\cdot)](s)
+\si(s)\big)\mathrm{d}W(s),\\
&\mathrm{d}\widetilde Y^{\hTh}(s)=-\big(
(\widehat{\dbA}^{\hTh})^*[\widetilde Y^{\hTh}(\cdot)](s)
+(\widehat{\dbC}^{\hTh})^*[\widetilde Z^{\hTh}(\cdot)](s)
+\widehat{\dbQ}^{\hTh}[\widetilde X^{\hTh}(\cdot)](s)
+\widehat{\mathbbm{q}}^{\hTh}(s)\big)\mathrm{d}s
+\widetilde Z^{\hTh}(s)\mathrm{d}W(s),\\
&\widetilde X^{\hTh}(t)=0,\q
\widetilde Y^{\hTh}(T)
=\dbG\widetilde X^{\hTh}(T)+\mathbbm{g}.
\end{aligned}\right.
\ee
By Propositions~\ref{state-wellposed}
and~\ref{bsde-wellposed}, system
\rf{ol-feedback-reference-system} admits a unique
solution in
$
\big[L^2_\dbF(\O;C([t,T];\dbR^n))\big]^2
\times L^2_\dbF(\O;L^2(t,T;\dbR^n)).
$
We further introduce the process
\bel{ol-feedback-affine-term}
\ell^{\hTh}(\cdot)
:=\dbB^*[\widetilde Y^{\hTh}(\cdot)]
+\dbD^*[\widetilde Z^{\hTh}(\cdot)]
+\widehat{\dbS}^{\hTh}[\widetilde X^{\hTh}(\cdot)]
+\mathbbm{r}(\cdot)\in\sU[t,T].
\ee
Note that, for fixed $t$ and $\hTh$, both $(\widetilde X^{\hTh}(\cdot),\widetilde Y^{\hTh}(\cdot),\widetilde Z^{\hTh}(\cdot))$  and
$\ell^{\hTh}(\cdot)$ are independent of $\xi$.

\bp{ol-feedback-general}\sl\
Let {\bf(H1)--(H3)} hold. For any $t\in[0,T)$,
$\xi\in L^2_{\cF_t}(\O;\dbR^n)$ and
$\hTh\in\ThSpace[t,T]$, the operator
$\mathcal R^{\hTh}$ defined in
\rf{ol-feedback-residual-operators}
is uniformly positive.
The unique open-loop optimal control of Problem (OLQ)
at $(t,\xi)$ admits the representation
\bel{ol-feedback-general-representation}
\bar u(\cdot)=\hTh[\bar X(\cdot)]+\bar v^{\hTh}(\cdot),\q
\bar v^{\hTh}(\cdot)=-(\mathcal R^{\hTh})^{-1}
\big(\mathcal N^{\hTh}\xi+\ell^{\hTh}(\cdot)\big),
\ee
where $\bar X(\cdot)$ is the solution to
\rf{closd-loop system} associated with the initial pair
$(t,\xi)$ and the strategy $(\hTh,\bar v^{\hTh}(\cdot))$.
The dependence of $\bar v^{\hTh}(\cdot)$ on the
initial pair $(t,\xi)$ is suppressed in the notation.
Moreover, the value function is given by
\bel{ol-feedback-general-value}
\begin{aligned}
V(t,\xi)
=&J(t,0;\hTh,0)
+\dbE\lan\widetilde Y^{\hTh}(t),\xi\ran
+\frac12\dbE\lan\dbP^{\hTh}(t)\xi,\xi\ran\\
&-\frac12\dbE\int_t^T
\big\lan
(\mathcal R^{\hTh})^{-1}
\big[\mathcal N^{\hTh}\xi+\ell^{\hTh}(\cdot)\big](s),
(\mathcal N^{\hTh}\xi)(s)+\ell^{\hTh}(s)
\big\ran \mathrm{d}s.
\end{aligned}
\ee
\ep

\it Proof. \rm
We first derive a quadratic representation of the
homogeneous cost functional.
Applying the transposition identity
\rf{ob-transposition} to $\text{\bf(GOBE)}_{\hTh}$
associated with
$(\widehat{\dbA}^{\hTh},\widehat{\dbC}^{\hTh};
\dbG,\widehat{\dbQ}^{\hTh})$ on $[t,T]$, and taking
$
\xi_i=\xi,$ $
a_i(\cdot)=\dbB[v(\cdot)],$ $
c_i(\cdot)=\dbD[v(\cdot)],$ $i=1,2,
$
we obtain, by the homogeneous version of
\rf{closed-loop-cost},
$$
\begin{aligned}
&\q 2J_{\rm h}\big(t,\xi;\hTh[\mathcal X_{\rm h}^{t,\xi,\hTh,v}(\cdot)]+v(\cdot)\big)
-\dbE\lan\dbP^{\hTh}(t)\xi,\xi\ran\\
&=\dbE\int_t^T\Big[
2\big\lan
\big(\dbB^*\dbP^{\hTh}+\widehat{\dbS}^{\hTh}\big)
[\mathcal X_{\rm h}^{t,\xi,\hTh,v}(\cdot)](s),v(s)\big\ran
+\big\lan\dbR[v(\cdot)](s),v(s)\big\ran\\
&\qq\qq
+2\big\lan\dbD^*\dbL_t^{\hTh}
\big[\xi,\dbB[v(\cdot)]\big](s),v(s)\big\ran
+\big\lan\dbD^*\dbK_t^{\hTh}\dbD[v(\cdot)](s),v(s)\big\ran
\Big]\mathrm{d}s.
\end{aligned}
$$
Using
$\mathcal X_{\rm h}^{t,\xi,\hTh,v}(\cdot)
=\mathcal X_{\rm h}^{t,\xi,\hTh,0}(\cdot)
+\mathcal X^{\hTh}[v(\cdot)]$
and \rf{ol-feedback-residual-operators}, we deduce
\bel{ol-feedback-homogeneous-cost}
2J_{\rm h}\big(t,\xi;\hTh[\mathcal X_{\rm h}^{t,\xi,\hTh,v}(\cdot)]+v(\cdot)\big)
=\dbE\lan\dbP^{\hTh}(t)\xi,\xi\ran
+\dbE\int_t^T\Big[
2\big\lan(\mathcal N^{\hTh}\xi)(s),v(s)\big\ran
+\big\lan\mathcal R^{\hTh}[v(\cdot)](s),v(s)\big\ran
\Big]\mathrm{d}s.
\ee
In particular, taking $\xi=0$ yields
$$
\dbE\int_t^T
\big\lan\mathcal R^{\hTh}[v(\cdot)](s),v(s)\big\ran \mathrm{d}s
=2J^0\big(t;\mathcal T^{\hTh}[v(\cdot)]\big),
$$
where
$
\mathcal T^{\hTh}[v(\cdot)]
:=v(\cdot)+\hTh\big[\mathcal X^{\hTh}[v(\cdot)]\big].
$

\ss

The operator $\mathcal T^{\hTh}:\sU[t,T]\to\sU[t,T]$
is bounded and linear. Indeed, for any
  $u(\cdot)\in\sU[t,T]$, set
$v(\cdot):=u(\cdot)-\hTh[X_{\rm h}^{t,0,u}(\cdot)]$.
By uniqueness of \rf{ol-feedback-homogeneous-test},
$$
X_{\rm h}^{t,0,u}(\cdot)=\mathcal X^{\hTh}[v(\cdot)],\q
u(\cdot)=\mathcal T^{\hTh}[v(\cdot)].
$$
Conversely, for any $v(\cdot)\in\sU[t,T]$, setting
$u(\cdot)=\mathcal T^{\hTh}[v(\cdot)]$ and using
the uniqueness of the solution to \rf{homogeneous-state},
we obtain
$$
X_{\rm h}^{t,0,u}(\cdot)=\mathcal X^{\hTh}[v(\cdot)],\q
v(\cdot)=u(\cdot)-\hTh[X_{\rm h}^{t,0,u}(\cdot)].
$$
Thus, $\mathcal T^{\hTh}$ is a bounded bijection with
inverse given by
$$
(\mathcal T^{\hTh})^{-1}[u(\cdot)]
=u(\cdot)-\hTh[X_{\rm h}^{t,0,u}(\cdot)].
$$
Moreover, by \rf{controlled-state-estimate} with zero
initial state and zero nonhomogeneous terms,
$$
\begin{aligned}
\Big(\dbE\int_t^T|v(s)|^2\mathrm{d}s\Big)^{\frac12}
&\les
\Big(\dbE\int_t^T|u(s)|^2\mathrm{d}s\Big)^{\frac12}
+\|\hTh\|
\Big(\dbE\int_t^T|X_{\rm h}^{t,0,u}(s)|^2\mathrm{d}s\Big)^{\frac12}\\
&\les(1+K\|\hTh\|)
\Big(\dbE\int_t^T
|\mathcal T^{\hTh}[v(\cdot)](s)|^2\mathrm{d}s\Big)^{\frac12}.
\end{aligned}
$$
Hence, by Proposition~\ref{convex},
$$
\begin{aligned}
\dbE\int_t^T
\big\lan\mathcal R^{\hTh}[v(\cdot)](s),v(s)\big\ran \mathrm{d}s
&=2J^0(t;\mathcal T^{\hTh}[v(\cdot)])
\ges2\lambda\dbE\int_t^T
|\mathcal T^{\hTh}[v(\cdot)](s)|^2\mathrm{d}s\\
&\ges\frac{2\lambda}{(1+K\|\hTh\|)^2}
\dbE\int_t^T|v(s)|^2\mathrm{d}s.
\end{aligned}
$$
Thus, $\mathcal R^{\hTh}$ is uniformly positive and
admits a bounded self-adjoint inverse on $\sU[t,T]$.

\ms

We next derive a quadratic representation of the
nonhomogeneous cost functional.
For any $v(\cdot)\in\sU[t,T]$, let
$X^{t,\xi,\hTh,v}(\cdot)$ be the solution to
\rf{closd-loop system} associated with the initial pair
$(t,\xi)$ and the strategy $(\hTh,v(\cdot))$.
By linearity,
$$
X^{t,\xi,\hTh,v}(\cdot)
=\widetilde X^{\hTh}(\cdot)
+\mathcal X_{\rm h}^{t,\xi,\hTh,v}(\cdot).
$$
Expanding the quadratic functional \rf{closed-loop-cost}
about $\widetilde X^{\hTh}(\cdot)$ and the zero
additional control, and using the self-adjointness
of $\dbG$ and $\widehat{\dbQ}^{\hTh}$, we obtain
$$
\begin{aligned}
&\q J(t,\xi;\hTh,v(\cdot))-J(t,0;\hTh,0)
-J_{\rm h}\big(t,\xi;\hTh[\mathcal X_{\rm h}^{t,\xi,\hTh,v}(\cdot)]+v(\cdot)\big)\\
&=\dbE\lan
\dbG\widetilde X^{\hTh}(T)+\mathbbm{g},\mathcal X_{\rm h}^{t,\xi,\hTh,v}(T)\ran\\
&\qq+\dbE\int_t^T\Big[
\big\lan
\widehat{\dbQ}^{\hTh}[\widetilde X^{\hTh}(\cdot)](s)
+\widehat{\mathbbm{q}}^{\hTh}(s),\mathcal X_{\rm h}^{t,\xi,\hTh,v}(s)\big\ran
+\big\lan
\widehat{\dbS}^{\hTh}[\widetilde X^{\hTh}(\cdot)](s)
+\mathbbm{r}(s),v(s)\big\ran
\Big]\mathrm{d}s.
\end{aligned}
$$
Applying It\^o's formula to
$\lan\widetilde Y^{\hTh}(s),\mathcal X_{\rm h}^{t,\xi,\hTh,v}(s)\ran$
with \rf{ol-feedback-reference-system} and
\rf{ol-feedback-homogeneous-test}, and using the
adjoint relations in the corresponding process spaces
as in \rf{ob-vector-duality}, we obtain
$$
\begin{aligned}
&\q\dbE\lan
\dbG\widetilde X^{\hTh}(T)+\mathbbm{g},\mathcal X_{\rm h}^{t,\xi,\hTh,v}(T)\ran
+\dbE\int_t^T
\big\lan
\widehat{\dbQ}^{\hTh}[\widetilde X^{\hTh}(\cdot)](s)
+\widehat{\mathbbm{q}}^{\hTh}(s),\mathcal X_{\rm h}^{t,\xi,\hTh,v}(s)\big\ran \mathrm{d}s\\
&=\dbE\lan\widetilde Y^{\hTh}(t),\xi\ran
+\dbE\int_t^T
\big\lan
\dbB^*[\widetilde Y^{\hTh}(\cdot)](s)
+\dbD^*[\widetilde Z^{\hTh}(\cdot)](s),v(s)\big\ran \mathrm{d}s.
\end{aligned}
$$
Consequently, by \rf{ol-feedback-affine-term} and
\rf{ol-feedback-homogeneous-cost},
\bel{ol-feedback-residual-cost}
\begin{aligned}
J(t,\xi;\hTh,v(\cdot))
=&J(t,0;\hTh,0)
+\dbE\lan\widetilde Y^{\hTh}(t),\xi\ran
+\frac12\dbE\lan\dbP^{\hTh}(t)\xi,\xi\ran\\
&+\dbE\int_t^T
\big\lan
(\mathcal N^{\hTh}\xi)(s)+\ell^{\hTh}(s),v(s)
\big\ran \mathrm{d}s
+\frac12\dbE\int_t^T
\big\lan\mathcal R^{\hTh}[v(\cdot)](s),v(s)\big\ran \mathrm{d}s.
\end{aligned}
\ee
For fixed $(t,\xi)$ and $\hTh$, the corresponding
control can be written as
$$
u(\cdot)
 =\hTh[X^{t,\xi,\hTh,v}(\cdot)]+v(\cdot) =\hTh\big[\widetilde X^{\hTh}(\cdot)
+\mathcal X_{\rm h}^{t,\xi,\hTh,0}(\cdot)\big]
+\mathcal T^{\hTh}[v(\cdot)].
$$
Since $\mathcal T^{\hTh}$ is a bounded bijection on
$\sU[t,T]$, the map $v(\cdot)\mapsto u(\cdot)$
is an affine bijection of $\sU[t,T]$ onto itself.
Thus, minimizing $J(t,\xi;u(\cdot))$ is equivalent to
minimizing \rf{ol-feedback-residual-cost} with respect to
$v(\cdot)$.
By the uniform positivity of $\mathcal R^{\hTh}$,
the latter admits a unique minimizer $\bar v^{\hTh}(\cdot)$
characterized by the stationarity condition
\bel{ol-feedback-residual-stationary}
\mathcal R^{\hTh}[\bar v^{\hTh}(\cdot)]
+\mathcal N^{\hTh}\xi+\ell^{\hTh}(\cdot)=0.
\ee
Solving \rf{ol-feedback-residual-stationary} yields
\rf{ol-feedback-general-representation}, and substitution
into \rf{ol-feedback-residual-cost} gives
\rf{ol-feedback-general-value}.
The associated adjoint processes are obtained by
solving \rf{BSDE} with the resulting optimal
state-control pair.

\endpf

\begin{remark}\sl
Unlike the usual Riccati-based feedback representation,
\rf{ol-feedback-general-representation} holds for
any prescribed feedback operator
$\hTh\in\ThSpace[t,T]$ and requires only the
solvability of a linear {\bf(GOBE)}.
However, the additional control
$\bar v^{\hTh}(\cdot)$ generally depends on
the initial state $\xi$.

By \rf{ol-feedback-general-representation},
$\bar v^{\hTh}(\cdot)$ is independent of $\xi$
if and only if $\mathcal N^{\hTh}=0$.
This observation motivates the characterization
of closed-loop solvability developed in
Section~\ref{sec:closed-loop-solvability},
where the corresponding condition is required
for every initial time in $[t,T)$.
\end{remark}


\subsection{Closed-loop representations via Riccati-type
backward equations}
\label{subsec:bounded-prescribed-riccati}

We now introduce a Riccati-type backward equation
to construct a more explicit closed-loop representation
of the open-loop optimal control, in which both the
feedback operator and the additional control are
independent of the initial state $\xi$.

To allow for the possibility that the operator
weighting the diffusion term differs from the
value operator $\dbP$, we fix a bounded positive
linear mapping
\bel{ob-diffusion-weight-map}
\fD:\sP[0,T]\longrightarrow\sP[0,T],\qquad
M\ges0\ \Longrightarrow\ \fD(M)\ges0.
\ee
We assume that $\fD$ is compatible with restrictions
to time subintervals, namely, for any deterministic
subinterval $I=[a,b]\subseteq[0,T]$,
\bel{ob-diffusion-map-restriction}
\fD(M)|_I=\fD_I(M|_I),\qquad M\in\sP[0,T],
\ee
where $\fD_I(N):=\fD(\widetilde N)|_I$ for
$N\in\sP[a,b]$, with $\widetilde N$ denoting the
zero extension of $N$ to $[0,T]$.
As before, we use the same notation $\fD$ for
its restrictions. Writing $L_{\fD}:=\|\fD\|$, we have
\bel{ob-diffusion-map-bound}
\|\fD(M)-\fD(N)\|\les L_{\fD}\|M-N\|,
\qquad M,N\in\sP[a,b],
\ee
uniformly over all such subintervals.


With the mapping $\fD$ fixed, for any $M\in\sP[0,T]$,
define the effective weighting operators
\bel{Riccati-weights}
\widetilde{\dbS}(M)
:=\dbB^*M+\dbD^*\fD(M)\dbC+\dbS,\q
\widetilde{\dbR}(M)
:=\dbR+\dbD^*\fD(M)\dbD.
\ee
Whenever $\widetilde{\dbR}(M)$ is uniformly positive,
define the Riccati-type generator
\bel{Riccati-generator}
\BF(M)
:=\dbQ-
\widetilde{\dbS}(M)^*
\widetilde{\dbR}(M)^{-1}
\widetilde{\dbS}(M).
\ee
We refer to {\bf(GOBE)} with $\BF=\BF(\dbP)$ given by
\rf{Riccati-generator} as the {\it Riccati-type generalized
operator-valued backward equation}, denoted by
$\text{\bf(GOBE)}_{\rm Ric}$.
Although the nonlinear generator depends only on
$\dbP$, the generalized transposition solution
still consists of the triple $(\dbP,\dbL,\dbK)$.

We introduce the following uniform positivity condition.

\ms

\no{\bf(UP)} There exists a constant $\delta_1>0$ such that
\begin{equation*}
\widetilde{\dbR}(\dbP)\ges\delta_1 I.
\end{equation*}
A triple $(\dbP,\dbL,\dbK)$ is called a generalized
transposition solution to $\text{\bf(GOBE)}_{\rm Ric}$
on $[t,T]$ if it satisfies {\bf(UP)} and is a generalized
transposition solution to {\bf(GOBE)} associated with
$(\dbA,\dbC;\dbG,\BF(\dbP))$ on $[t,T]$.
\ms

A generalized transposition solution $(\dbP,\dbL,\dbK)$
to $\text{\bf(GOBE)}_{\rm Ric}$ on $[t,T]$ is said to
satisfy the {\it diffusion compatibility condition}
{\bf(RC)} if, for every $s\in[t,T)$ and
$(\xi,u(\cdot))\in L^2_{\cF_s}(\O;\dbR^n)\times\sU[s,T]$,
\bel{diffusion-compatibility}
\begin{aligned}
&\dbE\int_s^T\Big[
2\big\lan\dbL_s
\big[\xi,\dbB[u(\cdot)]\big](r),
\dbD[u(\cdot)](r)\big\ran
+\big\lan\dbK_s
\big[\dbD[u(\cdot)]\big](r),
\dbD[u(\cdot)](r)\big\ran
\Big]\mathrm{d}r\\
&=\dbE\int_s^T\Big[
2\big\lan(\fD(\dbP)\dbC)[\mathcal X(\cdot)](r),
\dbD[u(\cdot)](r)\big\ran
+\big\lan\fD(\dbP)[\dbD[u(\cdot)]](r),
\dbD[u(\cdot)](r)\big\ran
\Big]\mathrm{d}r,
\end{aligned}
\ee
where $\mathcal X(\cdot)$ is the solution to
\rf{homogeneous-state} corresponding to the initial
pair $(s,\xi)$ and control $u(\cdot)$.

The following result provides an explicit closed-loop
representation of the open-loop optimal control,
with both the feedback operator and the additional
control independent of the initial pair within the
interval of solvability of the Riccati-type equation.

\bp{ol-feedback-riccati}\sl
Let {\bf(H1)--(H3)} hold and $t\in[0,T)$.
Suppose that $\text{\bf(GOBE)}_{\rm Ric}$ admits
a generalized transposition solution
$(\dbP,\dbL,\dbK)$ on $[t,T]$ satisfying {\bf(RC)}.
Then the following assertions hold.

\ss

{\rm (i)} There exists a pair
$(\bar{\hTh},\bar v(\cdot))\in
\ThSpace[t,T]\times\sU[t,T]$,
independent of the initial state $\xi$, such that,
for every $\xi\in L^2_{\cF_t}(\O;\dbR^n)$,
the unique open-loop optimal control of Problem (OLQ)
at $(t,\xi)$ admits the closed-loop representation
$\bar u(\cdot)=\bar{\hTh}[\bar X(\cdot)]+\bar v(\cdot)$ with
\bel{ol-feedback-explicit-representation}
\bar{\hTh}=-\widetilde{\dbR}(\dbP)^{-1}
\widetilde{\dbS}(\dbP),\q
\bar v(\cdot)=-\widetilde{\dbR}(\dbP)^{-1}
\big[
\dbB^*[\widetilde Y^{\bar{\hTh}}(\cdot)]
+\dbD^*[\widetilde Z^{\bar{\hTh}}(\cdot)]
+\widehat{\dbS}^{\bar{\hTh}}
[\widetilde X^{\bar{\hTh}}(\cdot)]
+\mathbbm{r}(\cdot)
\big],
\ee
where $(\widetilde X^{\bar{\hTh}}(\cdot),
\widetilde Y^{\bar{\hTh}}(\cdot),
\widetilde Z^{\bar{\hTh}}(\cdot))$
is the solution to \rf{ol-feedback-reference-system}
with $\hTh=\bar{\hTh}$, and $\bar X(\cdot)$
is the solution to \rf{closd-loop system} associated
with the initial pair $(t,\xi)$ and the strategy
$(\bar{\hTh},\bar v(\cdot))$.

\ss

{\rm (ii)} For every $\xi\in L^2_{\cF_t}(\O;\dbR^n)$,
the value function is given by
\bel{ol-feedback-explicit-value}
V(t,\xi)
=J(t,0;\bar{\hTh},0)
+\dbE\lan\widetilde Y^{\bar{\hTh}}(t),\xi\ran
+\frac12\dbE\lan\dbP(t)\xi,\xi\ran
-\frac12\dbE\int_t^T
\lan
\widetilde{\dbR}(\dbP)^{-1}
[\ell^{\bar{\hTh}}(\cdot)](s),
\ell^{\bar{\hTh}}(s)
\ran \mathrm{d}s.
\ee

\ss

\ss

{\rm (iii)} The pair $(\bar{\hTh},\bar v(\cdot))$
is compatible with restrictions to subsequent
time intervals.

\ep

\it Proof. \rm\
By {\bf(UP)},
$\widetilde{\dbR}(\dbP)^{-1}$ is bounded and
time-local. Hence, by the composition property
of bounded time-local operators, we have
$\bar{\hTh}\in\ThSpace[t,T]$.
Consequently, the reference system
\rf{ol-feedback-reference-system} associated with
$\bar{\hTh}$ is well posed, and the additional control
$\bar v(\cdot)$ defined by
\rf{ol-feedback-explicit-representation}
belongs to $\sU[t,T]$.

 For any $(\xi,u(\cdot))\in
L^2_{\cF_t}(\O;\dbR^n)\times\sU[t,T]$,
let $\mathcal X_{\rm h}^{t,\xi,u}(\cdot)$ be the
corresponding solution to \rf{homogeneous-state}.
Taking
$
\xi_1=\xi_2=\xi,$ $
a_1(\cdot)=a_2(\cdot)=\dbB[u(\cdot)],$ $
c_1(\cdot)=c_2(\cdot)=\dbD[u(\cdot)]
$
in the transposition identity \rf{ob-transposition}
associated with $\text{\bf(GOBE)}_{\rm Ric}$,
and using {\bf(RC)}, we obtain
$$
\begin{aligned}
&\q 2J_{\rm h}(t,\xi;u(\cdot))
-\dbE\lan\dbP(t)\xi,\xi\ran\\
&=\dbE\int_t^T\Big[
\lan\big(\dbQ-\BF(\dbP)\big)
[\mathcal X_{\rm h}^{t,\xi,u}(\cdot)](s),
\mathcal X_{\rm h}^{t,\xi,u}(s)\ran
+2\lan\widetilde{\dbS}(\dbP)
[\mathcal X_{\rm h}^{t,\xi,u}(\cdot)](s),u(s)\ran
+\lan\widetilde{\dbR}(\dbP)[u(\cdot)](s),u(s)\ran
\Big]\mathrm{d}s\\
&=\dbE\int_t^T
\lan
\widetilde{\dbR}(\dbP)
\big[u(\cdot)-\bar{\hTh}[\mathcal X_{\rm h}^{t,\xi,u}(\cdot)]\big](s),
u(s)-\bar{\hTh}[\mathcal X_{\rm h}^{t,\xi,u}(\cdot)](s)
\ran \mathrm{d}s,
\end{aligned}
$$
where the last equality follows from
\rf{Riccati-generator} and
\rf{ol-feedback-explicit-representation}.

For any $v(\cdot)\in\sU[t,T]$, set
 $
u(\cdot)=\bar{\hTh}
[\mathcal X_{\rm h}^{t,\xi,\bar{\hTh},v}(\cdot)]
+v(\cdot).
 $
By the uniqueness of the solution to
\rf{homogeneous-state}, we have
$
\mathcal X_{\rm h}^{t,\xi,u}(\cdot)
=\mathcal X_{\rm h}^{t,\xi,\bar{\hTh},v}(\cdot).
$
Consequently,
\bel{ol-feedback-riccati-cost}
2J_{\rm h}\big(t,\xi;
\bar{\hTh}[\mathcal X_{\rm h}^{t,\xi,\bar{\hTh},v}(\cdot)]
+v(\cdot)\big)
=\dbE\lan\dbP(t)\xi,\xi\ran
+\dbE\int_t^T
\lan\widetilde{\dbR}(\dbP)[v(\cdot)](s),v(s)\ran \mathrm{d}s.
\ee
Comparing \rf{ol-feedback-homogeneous-cost} and
\rf{ol-feedback-riccati-cost} with $v(\cdot)=0$,
we obtain
$$
\dbE\lan\dbP^{\bar{\hTh}}(t)\xi,\xi\ran
=\dbE\lan\dbP(t)\xi,\xi\ran,\q
\forall\xi\in L^2_{\cF_t}(\O;\dbR^n).
$$
Since {\bf(RC)} holds for every initial pair $(s,\xi)$
with $s\in[t,T)$, the same argument applies on
each subinterval $[s,T]$.
By the polarization identity and the common
terminal condition, we conclude that
$$
\dbP^{\bar{\hTh}}(s)=\dbP(s),\q s\in[t,T].
$$

 Next, taking $\xi=0$ in
\rf{ol-feedback-homogeneous-cost} and
\rf{ol-feedback-riccati-cost}, we obtain
$$
\dbE\int_t^T
\lan\mathcal R^{\bar{\hTh}}[v(\cdot)](s),v(s)\ran \mathrm{d}s
=\dbE\int_t^T
\lan\widetilde{\dbR}(\dbP)[v(\cdot)](s),v(s)\ran \mathrm{d}s,\q
\forall v(\cdot)\in\sU[t,T].
$$
By the self-adjointness of both operators and the
polarization identity, we have
$\mathcal R^{\bar{\hTh}}=\widetilde{\dbR}(\dbP)$.
Substituting the above two operator identities into
\rf{ol-feedback-homogeneous-cost} and
\rf{ol-feedback-riccati-cost} yields
$$
\dbE\int_t^T
\lan(\mathcal N^{\bar{\hTh}}\xi)(s),v(s)\ran \mathrm{d}s=0,\q
\forall(\xi,v(\cdot))\in
L^2_{\cF_t}(\O;\dbR^n)\times\sU[t,T].
$$
Consequently,
\bel{ol-feedback-riccati-reduction}
\begin{aligned}
&\mathcal N^{\bar{\hTh}}\xi
=\big(\dbB^*\dbP^{\bar{\hTh}}
+\widehat{\dbS}^{\bar{\hTh}}\big)
[\mathcal X_{\rm h}^{t,\xi,\bar{\hTh},0}(\cdot)]
+\dbD^*\dbL_t^{\bar{\hTh}}[\xi,0]=0,
\q \forall\xi\in L^2_{\cF_t}(\O;\dbR^n),\\
&\mathcal R^{\bar{\hTh}}
=\widetilde{\dbR}(\dbP)
=\dbR+\dbD^*\fD(\dbP)\dbD.
\end{aligned}
\ee
By Proposition~\ref{ol-feedback-general} and
\rf{ol-feedback-riccati-reduction}, the unique
open-loop optimal control admits the representation
$$
\bar u(\cdot)=\bar{\hTh}[\bar X(\cdot)]+\bar v(\cdot),\q
\bar v(\cdot)
=-\widetilde{\dbR}(\dbP)^{-1}
[\ell^{\bar{\hTh}}(\cdot)].
$$
Since both $\bar{\hTh}$ and
$\ell^{\bar{\hTh}}(\cdot)$ are independent of $\xi$,
so is $\bar v(\cdot)$. This, together with
\rf{ol-feedback-affine-term}, proves assertion {\rm (i)}.
Finally, substituting
$\dbP^{\bar{\hTh}}(t)=\dbP(t)$ and
\rf{ol-feedback-riccati-reduction} into
\rf{ol-feedback-general-value} yields
\rf{ol-feedback-explicit-value}.
This proves assertion {\rm (ii)}.

\ss
{\rm (iii)} By \rf{ob-diffusion-map-restriction},
\rf{Riccati-weights} and the restriction properties
of bounded time-local operators, the feedback
operator $\bar{\hTh}$ given by
\rf{ol-feedback-explicit-representation}
is compatible with restrictions to subsequent
time intervals.
Moreover, by \rf{ob-transposition},
\rf{Riccati-generator} and
\rf{diffusion-compatibility}, the restriction of
$(\dbP,\dbL,\dbK)$ to $[a,T]$, for any $a\in[t,T)$,
is again a generalized transposition solution to
$\text{\bf(GOBE)}_{\rm Ric}$ satisfying {\bf(RC)}.

For $a\in[t,T)$ and
$\eta\in L^2_{\cF_a}(\O;\dbR^n)$, denote by
$(\bar X^{a,\eta}(\cdot),\bar Y^{a,\eta}(\cdot),
\bar Z^{a,\eta}(\cdot),\bar u^{a,\eta}(\cdot))$
the unique solution to the optimality system
\rf{FBSDE}--\rf{stationary} associated with the
initial pair $(a,\eta)$, and by $\bar v^a(\cdot)$
the additional control given by
\rf{ol-feedback-explicit-representation}
on $[a,T]$.

Fix $s\in[t,T)$ and set $\zeta=\bar X^{t,0}(s)$.
By the time-locality of the operators,
the restriction of
$(\bar X^{t,0}(\cdot),\bar Y^{t,0}(\cdot),$ $
\bar Z^{t,0}(\cdot),\bar u^{t,0}(\cdot))$
to $[s,T]$ satisfies
\rf{FBSDE}--\rf{stationary} with the initial
pair $(s,\zeta)$.
Consequently, by the uniqueness established in
Proposition~\ref{open-loop-existence}, it coincides
with
$(\bar X^{s,\zeta}(\cdot),\bar Y^{s,\zeta}(\cdot),
\bar Z^{s,\zeta}(\cdot),\bar u^{s,\zeta}(\cdot))$.
Applying {\rm (i)} first at $(t,0)$ and then at $(s,\zeta)$,
and using the restriction property of $\bar{\hTh}$, we obtain
$$
\bar v^t(\cdot)|_{[s,T]}
 =\bar u^{t,0}(\cdot)|_{[s,T]}
 -\big(\bar{\hTh}|_{[s,T]}\big)
    \big[\bar X^{t,0}(\cdot)|_{[s,T]}\big]=\bar u^{s,\zeta}(\cdot)
 -\big(\bar{\hTh}|_{[s,T]}\big)
    [\bar X^{s,\zeta}(\cdot)]
 =\bar v^s(\cdot).
$$
\endpf

\ss
%
%

The preceding result also leads to a decoupling
relation between the optimal state and adjoint
processes in the present operator framework.

\bp{ol-feedback-adjoint}\sl
Let {\bf(H1)--(H3)} hold and $t\in[0,T)$.
Suppose that $\text{\bf(GOBE)}_{\rm Ric}$ admits
a generalized transposition solution
$(\dbP,\dbL,\dbK)$ on $[t,T]$ satisfying {\bf(RC)}.
Let $(\bar{\hTh},\bar v(\cdot))$ be given by
\rf{ol-feedback-explicit-representation}, and let
$(\dbP^{\bar{\hTh}},\dbL^{\bar{\hTh}},\dbK^{\bar{\hTh}})$
be the unique generalized transposition solution to
the linear {\bf(GOBE)} associated with
$(\widehat{\dbA}^{\bar{\hTh}},
\widehat{\dbC}^{\bar{\hTh}},
\dbG,\widehat{\dbQ}^{\bar{\hTh}})$.
Then the following assertions hold.

\ss

{\rm (i)} The first components of the two generalized
transposition solutions coincide, i.e.,
\bel{ol-feedback-P-identity}
\dbP^{\bar{\hTh}}(s)=\dbP(s),\q s\in[t,T].
\ee

\ss
{\rm (ii)} Let
$(\bar X^0(\cdot),\bar Y^0(\cdot),\bar Z^0(\cdot),\bar u^0(\cdot))$
be the unique solution to the optimality system
\rf{FBSDE}--\rf{stationary} at $(t,0)$.
For any $\xi\in L^2_{\cF_t}(\O;\dbR^n)$, the unique
solution
$(\bar X(\cdot),\bar Y(\cdot),\bar Z(\cdot),\bar u(\cdot))$
to the same optimality system at $(t,\xi)$ satisfies
$$
\bar Y(s)=\dbP(s)\bar X(s)+\eta_*(s),
\q s\in[t,T],\q
\bar Z(\cdot)=\dbL_t^{\bar{\hTh}}[\xi,0]+\bar Z^0(\cdot),
$$
where
$
\eta_*(s):=\bar Y^0(s)-\dbP(s)\bar X^0(s),$ $ s\in[t,T].
$
The process $\eta_*(\cdot)$ is independent of the initial
pair, whereas $\bar Z^0(\cdot)$ is independent of the
initial state but may depend on the initial time.
More precisely, denoting the corresponding processes
with initial time $a$ by $\eta_*^a(\cdot)$,
$\bar X^{a,0}(\cdot)$ and $\bar Z^{a,0}(\cdot)$,
we have, for every $s\in[t,T)$,
$$
\eta_*^t(\cdot)|_{[s,T]}=\eta_*^s(\cdot),\q
\bar Z^{t,0}(\cdot)|_{[s,T]}
=\dbL_s^{\bar{\hTh}}[\bar X^{t,0}(s),0]
+\bar Z^{s,0}(\cdot).
$$

\ep

\it Proof. \rm\
{\rm (i)} The identity \rf{ol-feedback-P-identity}
has already been established in the proof of
Proposition~\ref{ol-feedback-riccati}.

\ss

{\rm (ii)} By Proposition~\ref{ol-feedback-riccati},
both optimal controls admit the representations
$$
\bar u(\cdot)=\bar{\hTh}[\bar X(\cdot)]
+\bar v(\cdot),\q
\bar u^0(\cdot)=\bar{\hTh}[\bar X^0(\cdot)]
+\bar v(\cdot).
$$
Set
$
\Delta X(\cdot):=\bar X(\cdot)-\bar X^0(\cdot),$ $
\Delta Y(\cdot):=\bar Y(\cdot)-\bar Y^0(\cdot),$ $
\Delta Z(\cdot):=\bar Z(\cdot)-\bar Z^0(\cdot).
$
Then
$
\bar u(\cdot)-\bar u^0(\cdot)
=\bar{\hTh}[\Delta X(\cdot)].
$
Subtracting the stationarity conditions
\rf{stationary} for the two optimal state-control
pairs yields
$$
\dbB^*[\Delta Y(\cdot)]+\dbD^*[\Delta Z(\cdot)]
+\widehat{\dbS}^{\bar{\hTh}}[\Delta X(\cdot)]=0.
$$
Consequently, subtracting the corresponding
FBSDEs \rf{FBSDE}, we obtain
$$
\left\{\begin{aligned}
&\mathrm{d}\Delta X(s)
=\widehat{\dbA}^{\bar{\hTh}}[\Delta X(\cdot)](s)\mathrm{d}s
+\widehat{\dbC}^{\bar{\hTh}}[\Delta X(\cdot)](s)\mathrm{d}W(s),\\
&\mathrm{d}\Delta Y(s)=-\big(
(\widehat{\dbA}^{\bar{\hTh}})^*[\Delta Y(\cdot)](s)
+(\widehat{\dbC}^{\bar{\hTh}})^*[\Delta Z(\cdot)](s)
+\widehat{\dbQ}^{\bar{\hTh}}[\Delta X(\cdot)](s)
\big)\mathrm{d}s+\Delta Z(s)\mathrm{d}W(s),\\
&\Delta X(t)=\xi,\q
\Delta Y(T)=\dbG\Delta X(T).
\end{aligned}\right.
$$
Applying \rf{ob-homogeneous-adjoint-pair} to the
linear {\bf(GOBE)} associated with
$(\widehat{\dbA}^{\bar{\hTh}},
\widehat{\dbC}^{\bar{\hTh}},
\dbG,\widehat{\dbQ}^{\bar{\hTh}})$, we obtain
$$
\Delta Y(s)=\dbP^{\bar{\hTh}}(s)\Delta X(s),
\q s\in[t,T],\q
\Delta Z(\cdot)=\dbL_t^{\bar{\hTh}}[\xi,0].
$$
By \rf{ol-feedback-P-identity}, it follows that
$$
\bar Y(s)
=\dbP(s)\big(\bar X(s)-\bar X^0(s)\big)+\bar Y^0(s)
=\dbP(s)\bar X(s)+\eta_*(s),\q s\in[t,T],
$$
and
$
\bar Z(\cdot)=\dbL_t^{\bar{\hTh}}[\xi,0]+\bar Z^0(\cdot).
$
Since $(\bar X^0(\cdot),\bar Y^0(\cdot),\bar Z^0(\cdot))$
is determined by the optimality system at $(t,0)$,
both $\eta_*(\cdot)$ and $\bar Z^0(\cdot)$ are
independent of the initial state $\xi$.

It remains to establish the dependence of these
processes on the initial time.
Fix $s\in[t,T)$ and set $\zeta=\bar X^{t,0}(s)$.
By the time-locality of the operators and the
uniqueness of the solution to
\rf{FBSDE}--\rf{stationary}, the restriction of
$
(\bar X^{t,0}(\cdot),\bar Y^{t,0}(\cdot),
\bar Z^{t,0}(\cdot),\bar u^{t,0}(\cdot))
$
to $[s,T]$ coincides with the solution to the
optimality system at $(s,\zeta)$.
Applying the above representations on $[s,T]$,
with the restriction of $(\dbP,\dbL,\dbK)$
and the feedback strategy given by
Proposition~\ref{ol-feedback-riccati}, we obtain
$$
\bar Y^{t,0}(r)
=\dbP(r)\bar X^{t,0}(r)+\eta_*^s(r),
\q r\in[s,T],\q \bar Z^{t,0}(\cdot)|_{[s,T]}
=\dbL_s^{\bar{\hTh}}[\zeta,0]
+\bar Z^{s,0}(\cdot).
$$
Comparing the above representation of $\bar Y^{t,0}$
with the definition of $\eta_*^t(\cdot)$, we obtain
$$
\eta_*^t(r)=\eta_*^s(r),\q r\in[s,T].
$$
Thus, $\eta_*(\cdot)$ is independent of the initial
pair in the stated sense, whereas $\bar Z^0(\cdot)$
is independent of the initial state but may depend
on the initial time.

\endpf

In this section, we have obtained a closed-loop
representation of the open-loop optimal control
in terms of a generalized transposition solution to
$\text{\bf(GOBE)}_{\rm Ric}$ satisfying {\bf(RC)},
with both the feedback operator and the additional
control independent of the initial pair.
Decoupling relations for the associated optimality
FBSDE have also been established.

\section{Closed-loop solvability via generalized operator-valued backward equations}
\label{sec:closed-loop-solvability}
In this section, we investigate the closed-loop solvability
of Problem (OLQ) in terms of generalized transposition
solutions.
We first establish a necessary and sufficient condition
for closed-loop solvability in terms of the solutions
to the linear equations $\text{\bf(GOBE)}_{\hTh}$
and the associated feedback stationarity condition,
without imposing additional diffusion compatibility
conditions.
We then establish the relationship between closed-loop
solvability and the solvability of the Riccati-type equation
$\text{\bf(GOBE)}_{\rm Ric}$.
Finally, under suitable structural conditions, we establish
the global well-posedness of $\text{\bf(GOBE)}_{\rm Ric}$
via policy iteration.

We begin by establishing the equivalence between
the closed-loop solvability of Problem (OLQ) and
that of its homogeneous counterpart (OLQ)$_{\rm h}$
introduced in Section~\ref{sec:open-loop-feedback},
with the state equation \rf{homogeneous-state},
cost functional $J_{\rm h}$, and value function
$V_{\rm h}$ given by \rf{homogeneous-value}.

\bp{homogeneous-reduction}\sl
Let {\bf(H1)--(H3)} hold and fix $t\in[0,T)$.
Let $(\bar X^0(\cdot),\bar Y^0(\cdot),
\bar Z^0(\cdot),\bar u^0(\cdot))$
be the unique solution to the optimality system
\rf{FBSDE}--\rf{stationary} at $(t,0)$.
Then the following assertions hold.

\ss

{\rm (i)} For any $s\in[t,T)$ and
$(\xi,u(\cdot))\in
L^2_{\cF_s}(\O;\dbR^n)\times\sU[s,T]$,
\bel{nonhomogeneous-decomposition}
J(s,\xi;u(\cdot))
=J(s,\bar X^0(s);\bar u^0(\cdot))
+\dbE\lan\bar Y^0(s),\xi-\bar X^0(s)\ran
+J_{\rm h}(s,\xi-\bar X^0(s);
u(\cdot)-\bar u^0(\cdot)).
\ee
In particular, taking $s=t$, we have
$$
J(t,\xi;u(\cdot))
=J(t,0;\bar u^0(\cdot))
+\dbE\lan\bar Y^0(t),\xi\ran
+J_{\rm h}(t,\xi;u(\cdot)-\bar u^0(\cdot)).
$$

\ss

{\rm (ii)} For any $\hTh\in\ThSpace[t,T]$,
$(\hTh,0)$ is a closed-loop optimal strategy for
Problem (OLQ)$_{\rm h}$ on $[t,T]$ if and only if
\bel{nonhomogeneous-feedback}
\big(\hTh,\bar u^0(\cdot)-\hTh[\bar X^0(\cdot)]\big)
\ee
is a closed-loop optimal strategy for Problem (OLQ)
on $[t,T]$.

Moreover, every closed-loop optimal strategy for
Problem (OLQ) on $[t,T]$ is of the form
\rf{nonhomogeneous-feedback}, with $(\hTh,0)$ being
a closed-loop optimal strategy for Problem
(OLQ)$_{\rm h}$.
Consequently, Problems (OLQ) and (OLQ)$_{\rm h}$
are equivalent in terms of closed-loop solvability.
\ep

\it Proof. \rm\
{\rm (i)} For any $s\in[t,T)$ and
$(\xi,u(\cdot))\in
L^2_{\cF_s}(\O;\dbR^n)\times\sU[s,T]$,
let $X^{s,\xi,u}(\cdot)$ be the corresponding
solution to \rf{MFSDE2}.
By the time-locality of the coefficient operators
and the commutation of adjoints with restrictions,
$(\bar X^0(\cdot),\bar Y^0(\cdot),
\bar Z^0(\cdot),\bar u^0(\cdot))$, restricted to
$[s,T]$, satisfies \rf{FBSDE}--\rf{stationary}
with initial state $\bar X^0(s)$.
Set
$$
\Delta X(\cdot):=X^{s,\xi,u}(\cdot)-\bar X^0(\cdot),\q
\Delta u(\cdot):=u(\cdot)-\bar u^0(\cdot).
$$
By linearity, $\Delta X(\cdot)$ satisfies
\rf{homogeneous-state} on $[s,T]$ with initial state
$\xi-\bar X^0(s)$ and control $\Delta u(\cdot)$.

Expanding the cost functional and using the
self-adjointness of $\dbG$, $\dbQ$ and $\dbR$,
we obtain
$$
\begin{aligned}
&J(s,\xi;u(\cdot))
-J(s,\bar X^0(s);\bar u^0(\cdot))
-J_{\rm h}(s,\xi-\bar X^0(s);\Delta u(\cdot))\\
&=\dbE\Big[
\lan\dbG\bar X^0(T)+\mathbbm{g},\Delta X(T)\ran
+\int_s^T\Big(
\big\lan\dbQ[\bar X^0(\cdot)](r)
+\dbS^*[\bar u^0(\cdot)](r)
+\mathbbm{q}(r),\Delta X(r)\big\ran\\
&\qq\qq
+\big\lan\dbS[\bar X^0(\cdot)](r)
+\dbR[\bar u^0(\cdot)](r)
+\mathbbm{r}(r),\Delta u(r)\big\ran
\Big)\mathrm{d}r
\Big].
\end{aligned}
$$
Applying It\^o's formula to
$\lan\bar Y^0(r),\Delta X(r)\ran$ on $[s,T]$
and using the adjoint relations in the corresponding
process spaces, as in the derivation of
\rf{open-loop-duality}, we obtain
$$
\begin{aligned}
&\q J(s,\xi;u(\cdot))
-J(s,\bar X^0(s);\bar u^0(\cdot))
-J_{\rm h}(s,\xi-\bar X^0(s);\Delta u(\cdot))\\
&=\dbE\Big[
\lan\bar Y^0(s),\xi-\bar X^0(s)\ran
+\int_s^T\big\lan
\dbB^*[\bar Y^0(\cdot)](r)
+\dbD^*[\bar Z^0(\cdot)](r)
+\dbS[\bar X^0(\cdot)](r)
+\dbR[\bar u^0(\cdot)](r)
+\mathbbm{r}(r),\Delta u(r)\big\ran \mathrm{d}r
\Big]\\
&=\dbE\lan\bar Y^0(s),\xi-\bar X^0(s)\ran,
\end{aligned}
$$
where the last equality follows from the stationarity
condition \rf{stationary}.
This proves \rf{nonhomogeneous-decomposition}.
The identity for $s=t$ follows immediately from
$\bar X^0(t)=0$.

\ms

{\rm (ii)} Fix $\hTh\in\ThSpace[t,T]$ and set
$
\bar v(\cdot)
:=\bar u^0(\cdot)-\hTh[\bar X^0(\cdot)].
$
For any $s\in[t,T)$ and
$\xi\in L^2_{\cF_s}(\O;\dbR^n)$,
let $X^{s,\xi,\hTh,\bar v}(\cdot)$ be the solution to
\rf{closd-loop system} associated with the initial pair
$(s,\xi)$ and the strategy $(\hTh,\bar v(\cdot))$, and set
$$
u^{s,\xi,\hTh,\bar v}(\cdot)
=\hTh[X^{s,\xi,\hTh,\bar v}(\cdot)]+\bar v(\cdot).
$$
By the linearity and time-locality of $\hTh$, we have
$
u^{s,\xi,\hTh,\bar v}(\cdot)-\bar u^0(\cdot)
=\hTh\big[X^{s,\xi,\hTh,\bar v}(\cdot)
-\bar X^0(\cdot)\big].
$
Subtracting the corresponding state equations
and using uniqueness, we obtain
$$
X^{s,\xi,\hTh,\bar v}(\cdot)-\bar X^0(\cdot)
=\mathcal X_{\rm h}^{s,\xi-\bar X^0(s),\hTh,0}(\cdot).
$$
Consequently, by \rf{nonhomogeneous-decomposition},
for any $u(\cdot)\in\sU[s,T]$, we have
$$
  J(s,\xi;\hTh,\bar v(\cdot))
-J(s,\xi;u(\cdot))=J_{\rm h}\big(s,\xi-\bar X^0(s);
\hTh[\mathcal X_{\rm h}^{s,\xi-\bar X^0(s),\hTh,0}(\cdot)]\big)
-J_{\rm h}\big(s,\xi-\bar X^0(s);
u(\cdot)-\bar u^0(\cdot)\big).
$$
Since the translations
$
\xi\mapsto\xi-\bar X^0(s),$ $
u(\cdot)\mapsto u(\cdot)-\bar u^0(\cdot)
$
are bijections on $L^2_{\cF_s}(\O;\dbR^n)$ and
$\sU[s,T]$, respectively, it follows that
$(\hTh,\bar v(\cdot))$ is a closed-loop optimal
strategy for Problem (OLQ) on $[t,T]$ if and only if
$(\hTh,0)$ is a closed-loop optimal strategy for
Problem (OLQ)$_{\rm h}$ on $[t,T]$.

For Problem (OLQ)$_{\rm h}$, both the unique
open-loop optimal control at $(t,0)$ and the
corresponding state process are identically zero.
Hence, any closed-loop optimal strategy for
Problem (OLQ)$_{\rm h}$ must have zero
additional control.

Finally, let $(\hTh,v(\cdot))$ be any closed-loop
optimal strategy for Problem (OLQ) on $[t,T]$.
By the uniqueness of the open-loop optimal control
at $(t,0)$ and of the corresponding state process,
the outcome of $(\hTh,v(\cdot))$ at $(t,0)$ is
$\bar u^0(\cdot)$, with the corresponding state
process $\bar X^0(\cdot)$. Hence,
$$
v(\cdot)=\bar u^0(\cdot)-\hTh[\bar X^0(\cdot)].
$$
By the preceding equivalence, $(\hTh,0)$ is a
closed-loop optimal strategy for Problem
(OLQ)$_{\rm h}$ on $[t,T]$.
This completes the proof.

\endpf

\subsection{Characterization of closed-loop solvability
via linear $\mathbf{(GOBE)}_{\protect\hTh}$}
\label{subsec:closed-loop-characterization}

Fix $\hTh\in\ThSpace[t,T]$ and recall the associated
closed-loop operators defined in
\rf{closed-loop-coefficients}.
For any $s\in[t,T)$ and test data
$\xi\in L^2_{\cF_s}(\O;\dbR^n)$,
$a(\cdot),c(\cdot)\in
L^2_\dbF(\O;L^2(s,T;\dbR^n))$,
consider the forward test equation
\bel{closed-loop-test}
\left\{\begin{aligned}
&\mathrm{d}\mathcal X(r)=\big(\widehat{\dbA}^{\hTh}[\mathcal X(\cdot)](r)+a(r)\big)\mathrm{d}r
+\big(\widehat{\dbC}^{\hTh}[\mathcal X(\cdot)](r)+c(r)\big)\mathrm{d}W(r),
\q r\in[s,T],\\
&\mathcal X(s)=\xi.
\end{aligned}\right.
\ee
Denote its solution by
$\widehat{\mathcal X}^{s;\xi,a,c}(\cdot)$ and write
$
\widehat{\mathcal X}^{s,\xi}(\cdot)
:=\widehat{\mathcal X}^{s;\xi,0,0}(\cdot)
=\mathcal X_{\rm h}^{s,\xi,\hTh,0}(\cdot),
$
suppressing the dependence on $\hTh$ in the notation.

Recall that $\text{\bf(GOBE)}_{\hTh}$ denotes the
linear {\bf(GOBE)} associated with
$(\widehat{\dbA}^{\hTh},\widehat{\dbC}^{\hTh},
\dbG,\widehat{\dbQ}^{\hTh})$.
For convenience, we restate the corresponding
transposition identity explicitly:
\bel{closed-loop-transposition}
\left\{
\begin{aligned}
&\dbE\Big[
\lan\dbG\widehat{\mathcal X}^{s;\xi_1,a_1,c_1}(T),
\widehat{\mathcal X}^{s;\xi_2,a_2,c_2}(T)\ran
+\int_s^T
\big\lan\widehat{\dbQ}^{\hTh}
[\widehat{\mathcal X}^{s;\xi_1,a_1,c_1}(\cdot)](r),
\widehat{\mathcal X}^{s;\xi_2,a_2,c_2}(r)\big\ran \mathrm{d}r
\Big]\\
&=\dbE\Big[
\lan\dbP^{\hTh}(s)\xi_1,\xi_2\ran
+\int_s^T\Big(
\big\lan\dbP^{\hTh}[a_1(\cdot)](r),
\widehat{\mathcal X}^{s;\xi_2,a_2,c_2}(r)\big\ran
+\big\lan\dbP^{\hTh}[
\widehat{\mathcal X}^{s;\xi_1,a_1,c_1}(\cdot)](r),
a_2(r)\big\ran
\Big)\mathrm{d}r\\
&\qq
+\int_s^T\Big(
\big\lan\dbL_s^{\hTh}[\xi_1,a_1(\cdot)](r),
c_2(r)\big\ran
+\big\lan c_1(r),
\dbL_s^{\hTh}[\xi_2,a_2(\cdot)](r)\big\ran
+\big\lan\dbK_s^{\hTh}[c_1(\cdot)](r),
c_2(r)\big\ran
\Big)\mathrm{d}r
\Big],\\
&\dbP^{\hTh}(T)=\dbG.
\end{aligned}
\right.
\ee
The above identity is required to hold for every
$s\in[t,T)$ and all test data
$\xi_i\in L^2_{\cF_s}(\O;\dbR^n)$,
$a_i(\cdot),c_i(\cdot)\in
L^2_\dbF(\O;L^2(s,T;\dbR^n))$, $i=1,2$.

Let $(\dbP^{\hTh},\dbL^{\hTh},\dbK^{\hTh})$
be the unique generalized transposition solution to
$\text{\bf(GOBE)}_{\hTh}$, as introduced in
Section~\ref{sec:open-loop-feedback}.
Under {\bf(H3)}, we have
$$
\widehat{\dbQ}^{\hTh}
=\dbQ-\dbS^*\dbR^{-1}\dbS
+\big(\hTh+\dbR^{-1}\dbS\big)^*\dbR
\big(\hTh+\dbR^{-1}\dbS\big)\ges0.
$$
Since $\dbG\ges0$, Proposition~\ref{ob-generalized-existence}
yields
$$
\dbP^{\hTh}(s)\ges0,\q s\in[t,T],\qquad
\dbK_s^{\hTh}\ges0,\q s\in[t,T).
$$

The following result provides a characterization
of closed-loop solvability in terms of the linear
generalized transposition solutions.
For a related characterization in the pointwise
operator setting, we refer to \cite{Lv-Wang 2023}.

\bt{closed-loop-characterization}\sl
\label{closed-loop-sufficiency}
\label{closed-loop-necessity}
Let {\bf(H1)--(H3)} hold and fix $t\in[0,T)$.
For any $\hTh\in\ThSpace[t,T]$, let
$(\dbP^{\hTh},\dbL^{\hTh},\dbK^{\hTh})$
be the unique generalized transposition solution to
$\text{\bf(GOBE)}_{\hTh}$.
Then the following statements are equivalent:
\begin{enumerate}[(i)]

\item The feedback stationarity condition
\bel{generalized-feedback-stationary}
\big(\dbB^*\dbP^{\hTh}+\widehat{\dbS}^{\hTh}\big)
[\widehat{\mathcal X}^{s,\xi}(\cdot)]
+\dbD^*\dbL_s^{\hTh}[\xi,0]=0,
\qquad \text{in }\sU[s,T],
\ee
holds for every $s\in[t,T)$ and
$\xi\in L^2_{\cF_s}(\O;\dbR^n)$.

\item $(\hTh,0)$ is a closed-loop optimal strategy
for Problem (OLQ)$_{\rm h}$ on $[t,T]$.

\item There exists $\bar v(\cdot)\in\sU[t,T]$ such that
$(\hTh,\bar v(\cdot))$ is a closed-loop optimal strategy
for Problem (OLQ) on $[t,T]$.

\end{enumerate}
Consequently, Problems (OLQ)$_{\rm h}$ and (OLQ) are
closed-loop solvable on $[t,T]$ if and only if there exists
$\hTh\in\ThSpace[t,T]$ satisfying
\rf{generalized-feedback-stationary}.
In this case, all closed-loop optimal strategies
for Problem (OLQ) are given by
$
\big(\hTh,\bar u^0(\cdot)-\hTh[\bar X^0(\cdot)]\big),
$
where $\hTh\in\ThSpace[t,T]$ satisfies
\rf{generalized-feedback-stationary}, and
$(\bar X^0(\cdot),\bar u^0(\cdot))$ is the unique
open-loop optimal pair of Problem (OLQ) at $(t,0)$.
\et

\it Proof. \rm
{\rm (i)}$\Leftrightarrow${\rm (ii)}.
Fix any $s\in[t,T)$ and
$\xi\in L^2_{\cF_s}(\O;\dbR^n)$.
For any $v(\cdot)\in\sU[s,T]$, let
$\mathcal X_{\rm h}^{s,\xi,\hTh,v}(\cdot)$ be the solution to
\rf{ol-feedback-homogeneous-test} on $[s,T]$
with initial state $\xi$ and additional control $v(\cdot)$.
The corresponding control is given by
$
u(\cdot)=\hTh[\mathcal X_{\rm h}^{s,\xi,\hTh,v}(\cdot)]
+v(\cdot).
$
Let $\mathcal N^{\hTh}$ and $\mathcal R^{\hTh}$
be the operators defined by
\rf{ol-feedback-residual-operators} on $[s,T]$,
with the dependence on $s$ suppressed in the notation.

By \rf{ol-feedback-homogeneous-cost} and the identity
$\mathcal X_{\rm h}^{s,\xi,\hTh,0}(\cdot)
=\widehat{\mathcal X}^{s,\xi}(\cdot)$, we have
$$
\begin{aligned}
&\q J_{\rm h}\big(s,\xi;
\hTh[\mathcal X_{\rm h}^{s,\xi,\hTh,v}(\cdot)]+v(\cdot)\big)
-J_{\rm h}\big(s,\xi;\hTh[\widehat{\mathcal X}^{s,\xi}(\cdot)]\big) =\dbE\int_s^T\Big[
\lan(\mathcal N^{\hTh}\xi)(r),v(r)\ran
+\frac12\lan\mathcal R^{\hTh}[v(\cdot)](r),v(r)\ran
\Big]\mathrm{d}r.
\end{aligned}
$$
By Proposition~\ref{ol-feedback-general},
$\mathcal R^{\hTh}$ is uniformly positive, and the map
$$
v(\cdot)\mapsto
u(\cdot)=\hTh[\mathcal X_{\rm h}^{s,\xi,\hTh,v}(\cdot)]
+v(\cdot)
$$
is an affine bijection of $\sU[s,T]$ onto itself.
Therefore, $\hTh[\widehat{\mathcal X}^{s,\xi}(\cdot)]$
is an open-loop optimal control for Problem
(OLQ)$_{\rm h}$ at $(s,\xi)$ if and only if
$v(\cdot)=0$ minimizes the above quadratic functional,
or equivalently,
$
\mathcal N^{\hTh}\xi=0.
$
By \rf{ol-feedback-residual-operators}, this is
equivalent to
$$
\big(\dbB^*\dbP^{\hTh}+\widehat{\dbS}^{\hTh}\big)
[\widehat{\mathcal X}^{s,\xi}(\cdot)]
+\dbD^*\dbL_s^{\hTh}[\xi,0]=0,
\qquad \text{in }\sU[s,T].
$$
Since $s$ and $\xi$ are arbitrary, we obtain
the equivalence between {\rm (i)} and {\rm (ii)}.

\ms

{\rm (ii)}$\Leftrightarrow${\rm (iii)}.
By Proposition~\ref{homogeneous-reduction},
$(\hTh,0)$ is a closed-loop optimal strategy for
Problem (OLQ)$_{\rm h}$ on $[t,T]$ if and only if
$
\big(\hTh,\bar u^0(\cdot)-\hTh[\bar X^0(\cdot)]\big)
$
is a closed-loop optimal strategy for Problem (OLQ)
on $[t,T]$.
Moreover, every closed-loop optimal strategy for
Problem (OLQ) with feedback operator $\hTh$ is of
this form. Hence, {\rm (ii)} and {\rm (iii)} are
equivalent.

\ss

As shown in the proof of
Proposition~\ref{homogeneous-reduction}, any
closed-loop optimal strategy for Problem (OLQ)$_{\rm h}$
must have zero additional control.
The remaining assertions follow immediately from
the above equivalences and
Proposition~\ref{homogeneous-reduction}.

\endpf

We next derive representations of the value functions
in terms of the generalized transposition solution
to the linear equation associated with an optimal
feedback operator.

\bt{closed-loop-representation}\sl
Let {\bf(H1)--(H3)} hold and fix $t\in[0,T)$.
Suppose that Problem (OLQ) is closed-loop solvable
on $[t,T]$.
Let $(\bar X^0(\cdot),\bar Y^0(\cdot),
\bar Z^0(\cdot),\bar u^0(\cdot))$
be the unique solution to the optimality system
\rf{FBSDE}--\rf{stationary} at $(t,0)$.
Then the following assertions hold.

\ss

{\rm (i)} A pair
$(\bar{\hTh},\bar v(\cdot))
\in\ThSpace[t,T]\times\sU[t,T]$
is a closed-loop optimal strategy for Problem (OLQ)
on $[t,T]$ if and only if $\bar{\hTh}$ satisfies
the feedback stationarity condition
\rf{generalized-feedback-stationary} and
$
\bar v(\cdot)
=\bar u^0(\cdot)-\bar{\hTh}[\bar X^0(\cdot)].
$

\ss

{\rm (ii)} For any such optimal feedback operator
$\bar{\hTh}$, let
$(\dbP^{\bar{\hTh}},\dbL^{\bar{\hTh}},
\dbK^{\bar{\hTh}})$
be the unique generalized transposition solution
to $\text{\bf(GOBE)}_{\bar{\hTh}}$.
Then, for every $s\in[t,T)$ and
$\xi\in L^2_{\cF_s}(\O;\dbR^n)$, the value functions
of Problems (OLQ)$_{\rm h}$ and (OLQ) are given,
respectively, by
\bel{generalized-homogeneous-value}
V_{\rm h}(s,\xi)
=\frac12\dbE\lan
\dbP^{\bar{\hTh}}(s)\xi,\xi\ran,
\ee
and
\bel{generalized-value}
V(s,\xi)
= \frac12\dbE\lan
\dbP^{\bar{\hTh}}(s)(\xi-\bar X^0(s)),
\xi-\bar X^0(s)\ran +\dbE\lan\bar Y^0(s),\xi-\bar X^0(s)\ran
+J(s,\bar X^0(s);\bar u^0(\cdot)).
\ee
In particular, the value operator
$\dbP^{\bar{\hTh}}(s)$ is uniquely determined
by $V_{\rm h}(s,\cdot)$.
\et

\it Proof. \rm\
{\rm (i)} By Theorem~\ref{closed-loop-characterization},
the feedback operator $\bar{\hTh}$ of any closed-loop
optimal strategy satisfies
\rf{generalized-feedback-stationary}.
Moreover, the uniqueness of the open-loop optimal
control at $(t,0)$ implies
$
\bar u^0(\cdot)
=\bar{\hTh}[\bar X^0(\cdot)]+\bar v(\cdot).
$
The converse follows from
Theorem~\ref{closed-loop-characterization}
and Proposition~\ref{homogeneous-reduction}.

\ms

{\rm (ii)} By Theorem~\ref{closed-loop-characterization},
$(\bar{\hTh},0)$ is a closed-loop optimal strategy
for Problem (OLQ)$_{\rm h}$ on $[t,T]$.
Hence, by \rf{ob-linear-representation},
$$
V_{\rm h}(s,\xi)
=J_{\rm h}\big(s,\xi;
\bar{\hTh}[\widehat{\mathcal X}^{s,\xi}(\cdot)]\big)
=\frac12\dbE\lan
\dbP^{\bar{\hTh}}(s)\xi,\xi\ran.
$$
Since the translation
$u(\cdot)\mapsto u(\cdot)-\bar u^0(\cdot)$
is a bijection on $\sU[s,T]$, taking the infimum
over $u(\cdot)\in\sU[s,T]$ in
\rf{nonhomogeneous-decomposition} yields
$$
V(s,\xi)
=J(s,\bar X^0(s);\bar u^0(\cdot))
+\dbE\lan\bar Y^0(s),\xi-\bar X^0(s)\ran
+V_{\rm h}(s,\xi-\bar X^0(s)),
$$
which, together with \rf{generalized-homogeneous-value},
gives \rf{generalized-value}.

Finally, by \rf{generalized-homogeneous-value}
and the self-adjointness of $\dbP^{\bar{\hTh}}(s)$,
the polarization identity yields
$$
\dbE\lan\dbP^{\bar{\hTh}}(s)\xi,\eta\ran
=\frac12\big[
V_{\rm h}(s,\xi+\eta)-V_{\rm h}(s,\xi-\eta)
\big],
$$
for all $\xi,\eta\in L^2_{\cF_s}(\O;\dbR^n)$.
Thus, $\dbP^{\bar{\hTh}}(s)$ is uniquely
determined by $V_{\rm h}(s,\cdot)$.

\endpf

\ms

 \no{\it The value operator as a Hilbert-space Hessian.}
Let $\bar{\hTh}$ be an optimal feedback operator
as in Theorem~\ref{closed-loop-representation}.
For each $s\in[t,T)$, it follows from
\rf{generalized-homogeneous-value} and
\rf{generalized-value} that both $V_{\rm h}(s,\cdot)$
and $V(s,\cdot)$ are twice Fr\'echet differentiable
on $L^2_{\cF_s}(\O;\dbR^n)$.
Identifying the first derivative with its Riesz
representative and the second derivative with its
representing self-adjoint operator, we have, for
every $\xi\in L^2_{\cF_s}(\O;\dbR^n)$,
$$
\begin{aligned}
&D_\xi V_{\rm h}(s,\xi)
=\dbP^{\bar{\hTh}}(s)\xi,\q D_\xi V(s,\xi)
=\dbP^{\bar{\hTh}}(s)(\xi-\bar X^0(s))
+\bar Y^0(s),\\
&D^2_{\xi\xi}V_{\rm h}(s,\xi)
=D^2_{\xi\xi}V(s,\xi)
=\dbP^{\bar{\hTh}}(s).
\end{aligned}
$$
Thus, the first component of the generalized
transposition solution to
$\text{\bf(GOBE)}_{\bar{\hTh}}$
is precisely the common Hessian of the two
value functionals.

\ms

Note that the feedback stationarity condition
\rf{generalized-feedback-stationary} is imposed only
along the homogeneous closed-loop trajectories
$\widehat{\mathcal X}^{s,\xi}(\cdot)$ for all
$s\in[t,T)$ and $\xi\in L^2_{\cF_s}(\O;\dbR^n)$.
The above results require neither a pointwise
matrix representation of $\dbP^{\bar{\hTh}}(s)$
nor additional structural conditions on the
diffusion response operators
$\dbL_s^{\bar{\hTh}}$ and $\dbK_s^{\bar{\hTh}}$.
In particular, no diffusion compatibility condition
is imposed.

\subsection{Closed-loop solvability via
$\mathbf{(GOBE)}_{\rm Ric}$}
\label{subsec:closed-loop-riccati}

We now investigate the relationship between closed-loop
solvability and the solvability of $\text{\bf(GOBE)}_{\rm Ric}$.
We first establish the sufficiency, showing that the
solvability of $\text{\bf(GOBE)}_{\rm Ric}$, together
with {\bf(RC)}, implies closed-loop solvability.

\bt{closed-loop-explicit}\sl
Let {\bf(H1)--(H3)} hold and fix $t\in[0,T)$.
Suppose that $\text{\bf(GOBE)}_{\rm Ric}$ admits a
generalized transposition solution $(\dbP,\dbL,\dbK)$
on $[t,T]$ satisfying {\bf(RC)}.
Then the following assertions hold.

\ss

{\rm (i)} Problem (OLQ)$_{\rm h}$ is closed-loop solvable
on $[t,T]$, with $(\bar{\hTh},0)$ being a closed-loop
optimal strategy, where
$\ds
\bar{\hTh}
=-\widetilde{\dbR}(\dbP)^{-1}
\widetilde{\dbS}(\dbP).
$
Moreover, its value function is given by
$$
V_{\rm h}(s,\xi)
=\frac12\dbE\lan\dbP(s)\xi,\xi\ran,
\q s\in[t,T),\q
\xi\in L^2_{\cF_s}(\O;\dbR^n).
$$

\ss

{\rm (ii)} Problem (OLQ) is closed-loop solvable
on $[t,T]$, with a closed-loop optimal strategy
given by
\bel{optimal-feedback}
(\bar{\hTh},\bar v(\cdot)),\q
\bar v(\cdot)
=\bar u^0(\cdot)-\bar{\hTh}[\bar X^0(\cdot)],
\ee
where $(\bar X^0(\cdot),\bar Y^0(\cdot),
\bar Z^0(\cdot),\bar u^0(\cdot))$
is the unique solution to the optimality system
\rf{FBSDE}--\rf{stationary} at $(t,0)$.
Equivalently, $\bar v(\cdot)$ is given by
\rf{ol-feedback-explicit-representation}.
Moreover, for every $s\in[t,T)$ and
$\xi\in L^2_{\cF_s}(\O;\dbR^n)$,
the value function is given by
$$
V(s,\xi)
=J(s,\bar X^0(s);\bar u^0(\cdot))
+\dbE\lan\bar Y^0(s),\xi-\bar X^0(s)\ran
+\frac12\dbE\lan
\dbP(s)(\xi-\bar X^0(s)),
\xi-\bar X^0(s)\ran.
$$

\ss

{\rm (iii)} For every $s\in[t,T)$ and
$(\xi,u(\cdot))\in
L^2_{\cF_s}(\O;\dbR^n)\times\sU[s,T]$,
the following completion-of-squares identity holds:
\bel{nonhomogeneous-square}
J(s,\xi;u(\cdot))
=V(s,\xi)+\frac12\dbE\int_s^T
\Big\lan
\widetilde{\dbR}(\dbP)
\big[u(\cdot)-\bar{\hTh}[X^{s,\xi,u}(\cdot)]
-\bar v(\cdot)\big](r),
u(r)-\bar{\hTh}[X^{s,\xi,u}(\cdot)](r)
-\bar v(r)
\Big\ran \mathrm{d}r,
\ee
where $X^{s,\xi,u}(\cdot)$ is the solution to
\rf{MFSDE2} associated with the initial pair
$(s,\xi)$ and control $u(\cdot)$.
\et

\it Proof. \rm
{\rm (i)} Define
$
\ds
\bar{\hTh}:
=-\widetilde{\dbR}(\dbP)^{-1}
\widetilde{\dbS}(\dbP).
$
By {\bf(UP)} and the inverse and composition
properties of bounded time-local operators, we have
$\bar{\hTh}\in\ThSpace[t,T]$.

For any $s\in[t,T)$ and
$(\xi,u(\cdot))\in
L^2_{\cF_s}(\O;\dbR^n)\times\sU[s,T]$,
let $\mathcal X_{\rm h}^{s,\xi,u}(\cdot)$ be the
corresponding solution to \rf{homogeneous-state}.
Set
$$
v(\cdot):=u(\cdot)
-\bar{\hTh}[\mathcal X_{\rm h}^{s,\xi,u}(\cdot)].
$$
By uniqueness of the solution to
\rf{ol-feedback-homogeneous-test}, we have
$
\mathcal X_{\rm h}^{s,\xi,u}(\cdot)
=\mathcal X_{\rm h}^{s,\xi,\bar{\hTh},v}(\cdot).
$
Since {\bf(RC)} holds for every initial time
$s\in[t,T)$, the argument leading to
\rf{ol-feedback-riccati-cost} applies on each
subinterval $[s,T]$. Consequently, we obtain
\bel{homogeneous-square}
2J_{\rm h}(s,\xi;u(\cdot))
=\dbE\Big[
\lan\dbP(s)\xi,\xi\ran+\int_s^T
\big\lan\widetilde{\dbR}(\dbP)
\big[u(\cdot)-\bar{\hTh}
[\mathcal X_{\rm h}^{s,\xi,u}(\cdot)]\big](r),
u(r)-\bar{\hTh}[\mathcal X_{\rm h}^{s,\xi,u}(\cdot)](r)
\big\ran \mathrm{d}r
\Big].
\ee
By {\bf(UP)}, it follows that
\bel{Jh>=}
J_{\rm h}(s,\xi;u(\cdot))
\ges\frac12\dbE\lan\dbP(s)\xi,\xi\ran,
\q \forall u(\cdot)\in\sU[s,T].
\ee
Let $\mathcal X_{\rm h}^{s,\xi,\bar{\hTh},0}(\cdot)$
be the unique solution to
\rf{ol-feedback-homogeneous-test} with initial pair
$(s,\xi)$ and zero additional control, and set
$
\bar u(\cdot)
:=\bar{\hTh}[\mathcal X_{\rm h}^{s,\xi,\bar{\hTh},0}(\cdot)].
$
By uniqueness of the solution to \rf{homogeneous-state},
$
\mathcal X_{\rm h}^{s,\xi,\bar u}(\cdot)
=\mathcal X_{\rm h}^{s,\xi,\bar{\hTh},0}(\cdot).
$
Hence, equality in \eqref{Jh>=} is attained
by $\bar u(\cdot)$. Since $s$ and $\xi$ are arbitrary,
$(\bar{\hTh},0)$ is a closed-loop optimal strategy
for Problem (OLQ)$_{\rm h}$ on $[t,T]$, and
\bel{generalized-homogeneous-value-1}
V_{\rm h}(s,\xi)
=\inf_{u(\cdot)\in\sU[s,T]}
J_{\rm h}(s,\xi;u(\cdot))
=\frac12\dbE\lan\dbP(s)\xi,\xi\ran.
\ee
This proves {\rm (i)}.

\ss

{\rm (ii)} By Proposition~\ref{homogeneous-reduction},
Problem (OLQ) is closed-loop solvable on $[t,T]$,
with a closed-loop optimal strategy given by
\rf{optimal-feedback}.
Moreover, by Proposition~\ref{ol-feedback-riccati}
applied at $(t,0)$ and the uniqueness of the
open-loop optimal pair, we have
$$
\bar u^0(\cdot)-\bar{\hTh}[\bar X^0(\cdot)]
=-\widetilde{\dbR}(\dbP)^{-1}
[\ell^{\bar{\hTh}}(\cdot)].
$$
Thus, the additional control in \rf{optimal-feedback}
coincides with that in
\rf{ol-feedback-explicit-representation}.

For any $s\in[t,T)$ and
$\xi\in L^2_{\cF_s}(\O;\dbR^n)$, taking the infimum
over $u(\cdot)\in\sU[s,T]$ in
\rf{nonhomogeneous-decomposition} and using
\rf{generalized-homogeneous-value-1}, we obtain
$$
\begin{aligned}
V(s,\xi)
=&J(s,\bar X^0(s);\bar u^0(\cdot))
+\dbE\lan\bar Y^0(s),\xi-\bar X^0(s)\ran
+V_{\rm h}(s,\xi-\bar X^0(s))\\
=&J(s,\bar X^0(s);\bar u^0(\cdot))
+\dbE\lan\bar Y^0(s),\xi-\bar X^0(s)\ran
+\frac12\dbE\lan
\dbP(s)(\xi-\bar X^0(s)),\xi-\bar X^0(s)\ran.
\end{aligned}
$$

\ms

{\rm (iii)} For any $s\in[t,T)$ and
$(\xi,u(\cdot))\in
L^2_{\cF_s}(\O;\dbR^n)\times\sU[s,T]$,
let $X^{s,\xi,u}(\cdot)$ be the corresponding
solution to \rf{MFSDE2}. Set
$$
\Delta X(\cdot):=X^{s,\xi,u}(\cdot)-\bar X^0(\cdot),\q
\Delta u(\cdot):=u(\cdot)-\bar u^0(\cdot).
$$
As in the proof of Proposition~\ref{homogeneous-reduction},
$\Delta X(\cdot)$ satisfies \rf{homogeneous-state}
on $[s,T]$ with initial state $\xi-\bar X^0(s)$
and control $\Delta u(\cdot)$.
Applying \rf{homogeneous-square} to this pair, we obtain
$$
\begin{aligned}
J_{\rm h}(s,\xi-\bar X^0(s);\Delta u(\cdot))
=&\frac12\dbE\lan
\dbP(s)(\xi-\bar X^0(s)),\xi-\bar X^0(s)\ran\\
&+\frac12\dbE\int_s^T
\big\lan\widetilde{\dbR}(\dbP)
\big[\Delta u(\cdot)-\bar{\hTh}[\Delta X(\cdot)]\big](r),
\Delta u(r)-\bar{\hTh}[\Delta X(\cdot)](r)
\big\ran \mathrm{d}r.
\end{aligned}
$$
By \rf{optimal-feedback} and the linearity of
$\bar{\hTh}$, we have
$$
\Delta u(\cdot)-\bar{\hTh}[\Delta X(\cdot)]
=u(\cdot)-\bar u^0(\cdot)
-\bar{\hTh}\big[X^{s,\xi,u}(\cdot)-\bar X^0(\cdot)\big]
=u(\cdot)-\bar{\hTh}[X^{s,\xi,u}(\cdot)]
-\bar v(\cdot).
$$
Combining the above identities with
\rf{nonhomogeneous-decomposition} and the value
function representation in {\rm (ii)} yields
\rf{nonhomogeneous-square}.

\endpf

\ms

We next investigate under what conditions closed-loop
solvability implies the solvability of $\text{\bf(GOBE)}_{\rm Ric}$. To this end, we introduce a feedback update mapping.
For any $t\in[0,T)$ and $\hTh\in\ThSpace[t,T]$, let
$(\dbP^{\hTh},\dbL^{\hTh},\dbK^{\hTh})$
be the unique generalized transposition solution to
$\text{\bf(GOBE)}_{\hTh}$ on $[t,T]$.
Under {\bf(H1)--(H3)}, as shown in
Section~\ref{subsec:closed-loop-characterization},
$
\dbP^{\hTh}(s)\ges0,$ $ s\in[t,T].
$
Hence, by {\bf(H3)} and the positivity of $\fD$,
$
\widetilde{\dbR}(\dbP^{\hTh})
\ges\dbR\ges\d I.
$
Consequently, the following feedback update mapping
\bel{ob-policy-map}
\mathcal I(\hTh)
:=-\widetilde{\dbR}(\dbP^{\hTh})^{-1}
\widetilde{\dbS}(\dbP^{\hTh})
\ee
is well defined from $\ThSpace[t,T]$ into itself.

 For any $s\in[t,T)$ and
$(\xi,v(\cdot))\in L^2_{\cF_s}(\O;\dbR^n)\times\sU[s,T]$,
recall that $\mathcal X_{\rm h}^{s,\xi,\hTh,v}(\cdot)$
is the solution to \rf{closed-loop-test} with
$a(\cdot)=\dbB[v(\cdot)]$ and $c(\cdot)=\dbD[v(\cdot)]$.
The generalized transposition solution
$(\dbP^{\hTh},\dbL^{\hTh},\dbK^{\hTh})$ to
$\text{\bf(GOBE)}_{\hTh}$ is said to satisfy the
{\it diffusion compatibility condition}
${\bf(RC)}_{\hTh}$ if, for every $s\in[t,T)$ and
$(\xi,v(\cdot))\in L^2_{\cF_s}(\O;\dbR^n)\times\sU[s,T]$,
\bel{ob-policy-diffusion-compatibility}
\begin{aligned}
&\dbE\int_s^T\Big(
2\big\lan\dbL_s^{\hTh}[\xi,\dbB[v(\cdot)]](r),
\dbD[v(\cdot)](r)\big\ran
+\big\lan\dbK_s^{\hTh}[\dbD[v(\cdot)]](r),
\dbD[v(\cdot)](r)\big\ran\Big)\mathrm{d}r\\
&=\dbE\int_s^T\Big(
2\big\lan(\fD(\dbP^{\hTh})\widehat{\dbC}^{\hTh})
[\mathcal X_{\rm h}^{s,\xi,\hTh,v}(\cdot)](r),
\dbD[v(\cdot)](r)\big\ran
+\big\lan\fD(\dbP^{\hTh})[\dbD[v(\cdot)]](r),
\dbD[v(\cdot)](r)\big\ran\Big)\mathrm{d}r.
\end{aligned}
\ee
Condition ${\bf(RC)}_{\hTh}$ is the counterpart of
{\bf(RC)} for the linear equation
$\text{\bf(GOBE)}_{\hTh}$ and is automatically
satisfied when $\dbD=0$.

\ms

The following lemma establishes a quadratic cost identity
and the policy improvement property of the mapping
$\mathcal I$ under ${\bf(RC)}_{\hTh}$.

\bl{ob-policy-cost-identity}\sl
Let {\bf(H1)--(H3)} hold and fix $t\in[0,T)$.
Suppose that ${\bf(RC)}_{\hTh}$ holds for some
$\hTh\in\ThSpace[t,T]$.
Then the following assertions hold.

\ss

{\rm (i)}
For every $s\in[t,T)$ and
$(\xi,v(\cdot))\in
L^2_{\cF_s}(\O;\dbR^n)\times\sU[s,T]$,
\bel{ob-policy-cost-formula}
\begin{aligned}
&2J_{\rm h}\big(s,\xi;\hTh[\mathcal X_{\rm h}^{s,\xi,\hTh,v}(\cdot)]
+v(\cdot)\big)
-\dbE\lan\dbP^{\hTh}(s)\xi,\xi\ran\\
&=\dbE\int_s^T\Big(
2\big\lan\big(\widetilde{\dbS}(\dbP^{\hTh})
+\widetilde{\dbR}(\dbP^{\hTh})\hTh\big)
[\mathcal X_{\rm h}^{s,\xi,\hTh,v}(\cdot)](r),v(r)\big\ran
+\big\lan\widetilde{\dbR}(\dbP^{\hTh})[v(\cdot)](r),v(r)\big\ran
\Big)\mathrm{d}r.
\end{aligned}
\ee

\ss

{\rm (ii)}
Let $\Psi:=\mathcal I(\hTh)$ be given by
\rf{ob-policy-map}. Then, for every $s\in[t,T)$ and
$\xi\in L^2_{\cF_s}(\O;\dbR^n)$, we have
\bel{ob-policy-improvement}
\dbE\lan(\dbP^{\hTh}(s)-\dbP^\Psi(s))\xi,\xi\ran
=\dbE\int_s^T
\big\lan\big[(\Psi-\hTh)^*\widetilde{\dbR}(\dbP^{\hTh})
(\Psi-\hTh)\big][\mathcal X_{\rm h}^{s,\xi,\Psi,0}(\cdot)](r),
\mathcal X_{\rm h}^{s,\xi,\Psi,0}(r)\big\ran \mathrm{d}r\ges0.
\ee
Consequently,
$
0\les\dbP^\Psi(s)\les\dbP^{\hTh}(s),$ $s\in[t,T].
$
\el

\it Proof. \rm
{\rm (i)} Taking $\xi_i=\xi$, $a_i(\cdot)=\dbB[v(\cdot)]$
and $c_i(\cdot)=\dbD[v(\cdot)]$, $i=1,2$, in
\rf{closed-loop-transposition}, as in the derivation of
\rf{ol-feedback-homogeneous-cost}, we obtain
$$
\begin{aligned}
&2J_{\rm h}\big(s,\xi;
\hTh[\mathcal X_{\rm h}^{s,\xi,\hTh,v}(\cdot)]+v(\cdot)\big)
-\dbE\lan\dbP^{\hTh}(s)\xi,\xi\ran\\
&=\dbE\int_s^T\Big(
2\big\lan(\dbB^*\dbP^{\hTh}+\widehat{\dbS}^{\hTh})
[\mathcal X_{\rm h}^{s,\xi,\hTh,v}(\cdot)](r),v(r)\big\ran
+\big\lan\dbR[v(\cdot)](r),v(r)\big\ran\\
&\qq\qq
+2\big\lan\dbL_s^{\hTh}[\xi,\dbB[v(\cdot)]](r),
\dbD[v(\cdot)](r)\big\ran
+\big\lan\dbK_s^{\hTh}[\dbD[v(\cdot)]](r),
\dbD[v(\cdot)](r)\big\ran\Big)\mathrm{d}r\\
&=
\dbE\int_s^T\Big(
2\big\lan(\dbB^*\dbP^{\hTh}+\dbD^*{\fD(\dbP^{\hTh})}
\widehat{\dbC}^{\hTh}+\widehat{\dbS}^{\hTh})
[\mathcal X_{\rm h}^{s,\xi,\hTh,v}(\cdot)](r),v(r)\big\ran
+\big\lan\widetilde{\dbR}(\dbP^{\hTh})
[v(\cdot)](r),v(r)\big\ran\Big)\mathrm{d}r\\
&=\dbE\int_s^T\Big(
2\big\lan\big(\widetilde{\dbS}(\dbP^{\hTh})
+\widetilde{\dbR}(\dbP^{\hTh})\hTh\big)
[\mathcal X_{\rm h}^{s,\xi,\hTh,v}(\cdot)](r),v(r)\big\ran
+\big\lan\widetilde{\dbR}(\dbP^{\hTh})
[v(\cdot)](r),v(r)\big\ran\Big)\mathrm{d}r,
\end{aligned}
$$
where the second equality follows from
${\bf(RC)}_{\hTh}$ and the adjoint relations,
and the last one follows from the definitions of
$\widehat{\dbC}^{\hTh}$, $\widehat{\dbS}^{\hTh}$,
$\widetilde{\dbS}(\dbP^{\hTh})$ and
$\widetilde{\dbR}(\dbP^{\hTh})$.
This proves \rf{ob-policy-cost-formula}.

\ms

(ii) Let $\Psi:=\mathcal I(\hTh)$ and take
$
v(\cdot):=(\Psi-\hTh)
[\mathcal X_{\rm h}^{s,\xi,\Psi,0}(\cdot)].
$
By the uniqueness of the state equation, we have
$
\mathcal X_{\rm h}^{s,\xi,\hTh,v}(\cdot)
=\mathcal X_{\rm h}^{s,\xi,\Psi,0}(\cdot),
$
and hence
$$
\hTh[\mathcal X_{\rm h}^{s,\xi,\hTh,v}(\cdot)]+v(\cdot)
=\Psi[\mathcal X_{\rm h}^{s,\xi,\Psi,0}(\cdot)].
$$
By \rf{ob-linear-representation} applied to
$\text{\bf(GOBE)}_{\Psi}$ and the definition of
$\widehat{\dbQ}^\Psi$, we have
$$
\begin{aligned}
&\dbE\lan\dbP^\Psi(s)\xi,\xi\ran=\dbE\Big[
\big\lan\dbG \mathcal X_{\rm h}^{s,\xi,\Psi,0}(T),
\mathcal X_{\rm h}^{s,\xi,\Psi,0}(T)\big\ran
+\int_s^T
\big\lan\widehat{\dbQ}^\Psi
[\mathcal X_{\rm h}^{s,\xi,\Psi,0}(\cdot)](r),
\mathcal X_{\rm h}^{s,\xi,\Psi,0}(r)\big\ran \mathrm{d}r
\Big]\\
&=2J_{\rm h}\big(s,\xi;
\Psi[\mathcal X_{\rm h}^{s,\xi,\Psi,0}(\cdot)]\big).
\end{aligned}
$$

Moreover, by the definition of $\Psi$,
$
\widetilde{\dbS}(\dbP^{\hTh})
+\widetilde{\dbR}(\dbP^{\hTh})\hTh
=-\widetilde{\dbR}(\dbP^{\hTh})(\Psi-\hTh).
$
Substituting the above identities into
\rf{ob-policy-cost-formula} and recalling that
$v(\cdot)=(\Psi-\hTh)[\mathcal X_{\rm h}^{s,\xi,\Psi,0}(\cdot)]$,
we obtain
$$
\begin{aligned}
&\dbE\lan(\dbP^\Psi(s)-\dbP^{\hTh}(s))\xi,\xi\ran=-\dbE\int_s^T
\big\lan\big[(\Psi-\hTh)^*
\widetilde{\dbR}(\dbP^{\hTh})(\Psi-\hTh)\big]
[\mathcal X_{\rm h}^{s,\xi,\Psi,0}(\cdot)](r),
\mathcal X_{\rm h}^{s,\xi,\Psi,0}(r)\big\ran \mathrm{d}r
\les0,
\end{aligned}
$$
which gives \rf{ob-policy-improvement}.
By the arbitrariness of $\xi$, the nonnegativity
of $\dbP^\Psi(s)$ and the common terminal condition
$\dbP^\Psi(T)=\dbP^{\hTh}(T)=\dbG$, we obtain
$$
0\les\dbP^\Psi(s)\les\dbP^{\hTh}(s),\q s\in[t,T].
$$
\endpf

 For any $M\in\sP[t,T]$ and $\hTh\in\ThSpace[t,T]$, define
\bel{ob-policy-affine-generator}
\BF_{\hTh}(M):=\dbQ+\widetilde{\dbS}(M)^*\hTh
+\hTh^*\widetilde{\dbS}(M)
+\hTh^*\widetilde{\dbR}(M)\hTh.
\ee
By the linearity of $\fD$, $\BF_{\hTh}$ is an affine
mapping from $\sP[t,T]$ into itself. Consequently,
the mapping
$
M\longmapsto\mathcal P_{\dbG}(\BF_{\hTh}(M))
$
is well defined on $\sP[t,T]$, where $\mathcal P_{\dbG}$
is the solution mapping defined in
\rf{ob-linear-solution-map}, associated with the original
coefficient operators $(\dbA,\dbC)$ on $[t,T]$.
The following lemma provides a fixed-point
representation of $\dbP^{\hTh}$ under
${\bf(RC)}_{\hTh}$.

\bl{ob-policy-representation}\sl
Let {\bf(H1)--(H3)} hold and fix $t\in[0,T)$.
For any $\hTh\in\ThSpace[t,T]$, let
$(\dbP^{\hTh},\dbL^{\hTh},\dbK^{\hTh})$
be the unique generalized transposition solution to
$\text{\bf(GOBE)}_{\hTh}$.
If ${\bf(RC)}_{\hTh}$ holds, then
\bel{ob-policy-open-representation}
\dbP^{\hTh}
=\mathcal P_{\dbG}(\BF_{\hTh}(\dbP^{\hTh})).
\ee
\el

\it Proof. \rm\
For any $s\in[t,T)$ and
$\xi\in L^2_{\cF_s}(\O;\dbR^n)$, let
$\mathcal X^{s,\xi}(\cdot)$ be the homogeneous test
process associated with the original coefficient
operators $(\dbA,\dbC)$, and take
$
v(\cdot):=-\hTh[\mathcal X^{s,\xi}(\cdot)].
$
By uniqueness of the solutions to the corresponding
state equations, we have
$$
\mathcal X_{\rm h}^{s,\xi,\hTh,v}(\cdot)
=\mathcal X^{s,\xi}(\cdot),\q
\hTh[\mathcal X_{\rm h}^{s,\xi,\hTh,v}(\cdot)]+v(\cdot)=0.
$$
Consequently, substituting the above identities into
\rf{ob-policy-cost-formula}, using the adjoint
relations and \rf{ob-policy-affine-generator}, we obtain
$$
\begin{aligned}
&\q 2J_{\rm h}(s,\xi;0)
-\dbE\lan\dbP^{\hTh}(s)\xi,\xi\ran\\
&=\dbE\int_s^T\Big(
-2\big\lan
\big(\widetilde{\dbS}(\dbP^{\hTh})
+\widetilde{\dbR}(\dbP^{\hTh})\hTh\big)
[\mathcal X^{s,\xi}(\cdot)](r),
\hTh[\mathcal X^{s,\xi}(\cdot)](r)\big\ran
+\big\lan
(\widetilde{\dbR}(\dbP^{\hTh})\hTh)
[\mathcal X^{s,\xi}(\cdot)](r),
\hTh[\mathcal X^{s,\xi}(\cdot)](r)\big\ran
\Big)\mathrm{d}r\\
&=-\dbE\int_s^T
\big\lan
\big(
\widetilde{\dbS}(\dbP^{\hTh})^*\hTh
+\hTh^*\widetilde{\dbS}(\dbP^{\hTh})
+\hTh^*\widetilde{\dbR}(\dbP^{\hTh})\hTh
\big)
[\mathcal X^{s,\xi}(\cdot)](r),
\mathcal X^{s,\xi}(r)\big\ran \mathrm{d}r\\
&=\dbE\int_s^T
\big\lan
\big(\dbQ-\BF_{\hTh}(\dbP^{\hTh})\big)
[\mathcal X^{s,\xi}(\cdot)](r),
\mathcal X^{s,\xi}(r)\big\ran \mathrm{d}r,
\end{aligned}
$$
where the last equality follows from
\rf{ob-policy-affine-generator}.
By the definition of $J_{\rm h}$, it follows that
$$
\dbE\lan\dbP^{\hTh}(s)\xi,\xi\ran
=\dbE\Big[
\lan\dbG\mathcal X^{s,\xi}(T),
\mathcal X^{s,\xi}(T)\ran
+\int_s^T
\big\lan\BF_{\hTh}(\dbP^{\hTh})
[\mathcal X^{s,\xi}(\cdot)](r),
\mathcal X^{s,\xi}(r)\big\ran \mathrm{d}r
\Big].
$$
By the definition of $\mathcal P_{\dbG}$ in
\rf{ob-linear-solution-map} and the representation
formula \rf{ob-linear-representation}, we have
$$
\dbE\lan\dbP^{\hTh}(s)\xi,\xi\ran
=\dbE\big\lan
\big[\mathcal P_{\dbG}
(\BF_{\hTh}(\dbP^{\hTh}))\big](s)\xi,\xi
\big\ran,
$$
for every $s\in[t,T)$ and
$\xi\in L^2_{\cF_s}(\O;\dbR^n)$.
By the self-adjointness of both operators,
the polarization identity and the common terminal
condition, we obtain
$$
\dbP^{\hTh}(s)
=\big[\mathcal P_{\dbG}
(\BF_{\hTh}(\dbP^{\hTh}))\big](s),
\q s\in[t,T].
$$
This yields \rf{ob-policy-open-representation}
for the induced process operators.

\endpf

\medskip

Before turning to the necessity result, we first
establish uniqueness of the generalized transposition
solution to $\text{\bf(GOBE)}_{\rm Ric}$.
For any $R_0,\e>0$ and $[a,b]\subseteq[0,T]$, set
$$
\mathcal D_{R_0,\e}[a,b]
:=\big\{M\in\sP[a,b]\mid \|M\|\les R_0,\
\widetilde{\dbR}(M)\ges\e I\big\}.
$$
For any $M\in\sP[a,b]$ such that
$\widetilde{\dbR}(M)$ is uniformly positive,
define
$$
\Phi(M):=-\widetilde{\dbR}(M)^{-1}
\widetilde{\dbS}(M).
$$
Then the feedback update mapping
\rf{ob-policy-map} can be written as
$
\mathcal I(\hTh)=\Phi(\dbP^{\hTh}).
$

\bl{ob-rational-Lip}\sl
Let {\bf(H1)--(H2)} hold.
For any $R_0,\e>0$, the Riccati generator $\BF$ defined by
\rf{Riccati-generator} and the feedback map $\Phi$ are bounded
and Lipschitz on $\mathcal D_{R_0,\e}[a,b]$,
uniformly over all subintervals $[a,b]\subseteq[0,T]$.

Consequently, for any fixed terminal operator
$\Gamma\in\cS(L^2_{\cF_b}(\O;\dbR^n))$,
there is at most one generalized transposition solution
to $\text{\bf(GOBE)}_{\rm Ric}$ on $[a,b]$ satisfying
{\bf(UP)}.
\el

\it Proof. \rm\
For any $M,N\in\mathcal D_{R_0,\e}[a,b]$, we have
$$
\begin{aligned}
&\|\widetilde{\dbR}(M)^{-1}\|\les\e^{-1},\q
\|\widetilde{\dbS}(M)\|
\les(\|\dbB\|+L_{\fD}\|\dbD\|\|\dbC\|)R_0+\|\dbS\|,\\
&\|\widetilde{\dbR}(M)^{-1}
-\widetilde{\dbR}(N)^{-1}\|
\les\e^{-2}L_{\fD}\|\dbD\|^2\|M-N\|,\\
&\|\widetilde{\dbS}(M)-\widetilde{\dbS}(N)\|
\les(\|\dbB\|+L_{\fD}\|\dbD\|\|\dbC\|)\|M-N\|.
\end{aligned}
$$
Consequently, by the definitions of $\BF$ and $\Phi$,
$$
\begin{aligned}
&\|\BF(M)\|+\|\Phi(M)\|\les K,\\
&\|\BF(M)-\BF(N)\|+\|\Phi(M)-\Phi(N)\|
\les K\|M-N\|,
\end{aligned}
$$
where $K$ depends only on $R_0,\e,L_{\fD}$ and
the coefficient bounds, independently of $[a,b]$.

Let $(\dbP_j,\dbL_j,\dbK_j)$, $j=1,2$, be two
generalized transposition solutions to
$\text{\bf(GOBE)}_{\rm Ric}$ on $[a,b]$ with the
same terminal operator $\Gamma$.
By {\bf(UP)}, we may choose $R_0,\e>0$ such that
$\dbP_1,\dbP_2\in\mathcal D_{R_0,\e}[a,b]$.
Then their restrictions to $[r,b]$ belong to
$\mathcal D_{R_0,\e}[r,b]$ for every $r\in[a,b)$.

By the definition of a generalized transposition
solution to $\text{\bf(GOBE)}_{\rm Ric}$,
$$
\dbP_j=\mathcal P_\Gamma(\BF(\dbP_j)),\q j=1,2.
$$
Hence, by Lemma~\ref{ob-linear-volterra},
the restriction compatibility \rf{ob-diffusion-map-restriction}
and the above Lipschitz estimate,
$$
\|(\dbP_1-\dbP_2)|_{[s,b]}\|
 \les K\int_s^b
\|(\BF(\dbP_1)-\BF(\dbP_2))|_{[r,b]}\|\mathrm{d}r \les K\int_s^b
\|(\dbP_1-\dbP_2)|_{[r,b]}\|\mathrm{d}r,
\q s\in[a,b).
$$
By the backward Gronwall inequality, we obtain
$
\dbP_1=\dbP_2
$
as process operators, and hence
$\BF(\dbP_1)=\BF(\dbP_2)$.
By the uniqueness of the linear generalized
transposition solution established in
Proposition~\ref{ob-generalized-existence}, it follows that
 $
(\dbP_1,\dbL_1,\dbK_1)
=(\dbP_2,\dbL_2,\dbK_2).
$

\endpf

\medskip

We now establish a converse to
Theorem~\ref{closed-loop-explicit} under the diffusion
compatibility condition associated with an optimal
feedback operator.

\bt{ob-policy-riccati-necessity}\sl
Let {\bf(H1)--(H3)} hold and fix $t\in[0,T)$.
Suppose that Problem (OLQ) admits a closed-loop optimal
strategy $(\bar{\hTh},\bar v(\cdot))$ on $[t,T]$
such that the diffusion compatibility condition
${\bf(RC)}_{\bar{\hTh}}$ holds.
Then $\text{\bf(GOBE)}_{\rm Ric}$ admits a unique
generalized transposition solution
$(\dbP,\dbL,\dbK)$ on $[t,T]$.
Moreover, this solution satisfies {\bf(RC)} and
$
\dbP=\dbP^{\bar{\hTh}},
$
and the optimal feedback operator $\bar{\hTh}$ satisfies
\bel{ob-policy-full-stationarity}
\widetilde{\dbS}(\dbP^{\bar{\hTh}})
+\widetilde{\dbR}(\dbP^{\bar{\hTh}})\bar{\hTh}=0
\ee
as an operator identity on the state process space
over $[t,T]$.
\et

\it Proof. \rm
{\rm (i)} We first establish \rf{ob-policy-full-stationarity}.
By Proposition~\ref{homogeneous-reduction},
$(\bar{\hTh},0)$ is a closed-loop optimal strategy
for Problem (OLQ)$_{\rm h}$ on $[t,T]$.
Set
$
\Psi:=\mathcal I(\bar{\hTh}).
$
Then, for every $s\in[t,T)$ and
$\xi\in L^2_{\cF_s}(\O;\dbR^n)$,
$$
\dbE\lan
(\dbP^{\bar{\hTh}}(s)-\dbP^\Psi(s))\xi,\xi\ran
=2J_{\rm h}\big(s,\xi;
\bar{\hTh}[\mathcal X_{\rm h}^{s,\xi,\bar{\hTh},0}(\cdot)]\big)
-2J_{\rm h}\big(s,\xi;
\Psi[\mathcal X_{\rm h}^{s,\xi,\Psi,0}(\cdot)]\big)
\les0,
$$
where the equality follows from
\rf{ob-linear-representation} and the inequality
from the closed-loop optimality of $(\bar{\hTh},0)$.
On the other hand, since ${\bf(RC)}_{\bar{\hTh}}$
holds, by \rf{ob-policy-improvement} and the uniform
positivity of $\widetilde{\dbR}(\dbP^{\bar{\hTh}})$,
we have
$$
\begin{aligned}
0&\ges
\dbE\lan
(\dbP^{\bar{\hTh}}(s)-\dbP^\Psi(s))\xi,\xi\ran
=\dbE\int_s^T
\big\lan
\big[(\Psi-\bar{\hTh})^*
\widetilde{\dbR}(\dbP^{\bar{\hTh}})
(\Psi-\bar{\hTh})\big]
[\mathcal X_{\rm h}^{s,\xi,\Psi,0}(\cdot)](r),
\mathcal X_{\rm h}^{s,\xi,\Psi,0}(r)\big\ran \mathrm{d}r\\
&\ges\d\dbE\int_s^T
\big|(\Psi-\bar{\hTh})
[\mathcal X_{\rm h}^{s,\xi,\Psi,0}(\cdot)](r)\big|^2\mathrm{d}r
\ges0.
\end{aligned}
$$
Consequently,
$$
(\Psi-\bar{\hTh})
[\mathcal X_{\rm h}^{s,\xi,\Psi,0}(\cdot)]=0
\quad\hbox{in }\sU[s,T],\q
\forall s\in[t,T),\q
\xi\in L^2_{\cF_s}(\O;\dbR^n).
$$

We next extend this identity from homogeneous
closed-loop trajectories to the entire state
process space. To this end, let
$\ds
\f(\cdot):=\sum_{j=0}^{N-1}
\xi_j I_{[s_j,s_{j+1})}(\cdot)
$
be an adapted step process, with
$t=s_0<\cdots<s_N=T$ and
$\xi_j\in L^2_{\cF_{s_j}}(\O;\dbR^n)$.
Refining the partition to mesh size at most $h$
while retaining the step values, and using the same
notation for the refined partition, set
$$
\f_h(\cdot):=\sum_{j=0}^{N-1}
I_{[s_j,s_{j+1})}(\cdot)
\mathcal X_{\rm h}^{s_j,\xi_j,\Psi,0}(\cdot).
$$
By the time-locality of $\Psi-\bar{\hTh}$ and
the preceding identity,
$
(\Psi-\bar{\hTh})[\f_h(\cdot)]=0.
$
Moreover, by \rf{ob-flow-est} applied to the
closed-loop coefficients associated with $\Psi$,
$$
\begin{aligned}
&\dbE\int_t^T|\f_h(r)-\f(r)|^2\mathrm{d}r
 =\sum_{j=0}^{N-1}\dbE\int_{s_j}^{s_{j+1}}
|\mathcal X_{\rm h}^{s_j,\xi_j,\Psi,0}(r)-\xi_j|^2\mathrm{d}r\\
&\les K(h+h^2)\sum_{j=0}^{N-1}
(s_{j+1}-s_j)\dbE|\xi_j|^2=K(h+h^2)\dbE\int_t^T|\f(r)|^2\mathrm{d}r.
\end{aligned}
$$
Letting $h\downarrow0$ and using the boundedness
of $\Psi-\bar{\hTh}$, we obtain
$
(\Psi-\bar{\hTh})[\f(\cdot)]=0.
$
Since adapted step processes are dense in the
state process space, we conclude that
$\Psi=\bar{\hTh}$. Therefore, by the definition
of $\mathcal I$,
$$
\bar{\hTh}
=\mathcal I(\bar{\hTh})
=\Phi(\dbP^{\bar{\hTh}})
=-\widetilde{\dbR}(\dbP^{\bar{\hTh}})^{-1}
\widetilde{\dbS}(\dbP^{\bar{\hTh}}),
$$
which proves \rf{ob-policy-full-stationarity}.

\ms

{\rm (ii)} We next construct a generalized transposition
solution to $\text{\bf(GOBE)}_{\rm Ric}$.
By \rf{ob-policy-affine-generator},
\rf{ob-policy-full-stationarity} and
\rf{Riccati-generator}, we have
$$
\begin{aligned}
\BF_{\bar{\hTh}}(\dbP^{\bar{\hTh}})
&=\dbQ+
\widetilde{\dbS}(\dbP^{\bar{\hTh}})^*\bar{\hTh}
+\bar{\hTh}^*\widetilde{\dbS}(\dbP^{\bar{\hTh}})
+\bar{\hTh}^*\widetilde{\dbR}(\dbP^{\bar{\hTh}})
\bar{\hTh}
=\dbQ-
\bar{\hTh}^*\widetilde{\dbR}(\dbP^{\bar{\hTh}})
\bar{\hTh}\\
&=\dbQ-
\widetilde{\dbS}(\dbP^{\bar{\hTh}})^*
\widetilde{\dbR}(\dbP^{\bar{\hTh}})^{-1}
\widetilde{\dbS}(\dbP^{\bar{\hTh}})
=\BF(\dbP^{\bar{\hTh}}).
\end{aligned}
$$
Since ${\bf(RC)}_{\bar{\hTh}}$ holds,
Lemma~\ref{ob-policy-representation} yields
$$
\dbP^{\bar{\hTh}}
=\mathcal P_{\dbG}
\big(\BF_{\bar{\hTh}}(\dbP^{\bar{\hTh}})\big)
=\mathcal P_{\dbG}
\big(\BF(\dbP^{\bar{\hTh}})\big).
$$
By Proposition~\ref{ob-generalized-existence},
the linear {\bf(GOBE)} associated with
$(\dbA,\dbC,\dbG,\BF(\dbP^{\bar{\hTh}}))$
admits a unique generalized transposition solution
$(\dbP,\dbL,\dbK)$ on $[t,T]$, whose first component
satisfies
$$
\dbP=\mathcal P_{\dbG}
\big(\BF(\dbP^{\bar{\hTh}})\big)
=\dbP^{\bar{\hTh}}.
$$
Consequently, $\dbP\ges0$,
$\widetilde{\dbR}(\dbP)\ges\d I$, and
$\BF(\dbP^{\bar{\hTh}})=\BF(\dbP)$.
Thus, $(\dbP,\dbL,\dbK)$ is a generalized
transposition solution to
$\text{\bf(GOBE)}_{\rm Ric}$.
The uniqueness follows from
Lemma~\ref{ob-rational-Lip}.

\ms

{\rm (iii)} We finally verify {\bf(RC)}.
For any $s\in[t,T)$ and
$(\xi,u(\cdot))\in
L^2_{\cF_s}(\O;\dbR^n)\times\sU[s,T]$,
let $\mathcal X_{\rm h}^{s,\xi,u}(\cdot)$ be the
corresponding solution to \rf{homogeneous-state},
and take
$
v(\cdot):=u(\cdot)
-\bar{\hTh}[\mathcal X_{\rm h}^{s,\xi,u}(\cdot)].
$
By uniqueness of the solutions to the corresponding
state equations, we have
$$
\mathcal X_{\rm h}^{s,\xi,\bar{\hTh},v}(\cdot)
=\mathcal X_{\rm h}^{s,\xi,u}(\cdot).
$$
Applying \rf{ob-policy-cost-formula} with
$\hTh=\bar{\hTh}$ and using
\rf{ob-policy-full-stationarity} and
$\dbP=\dbP^{\bar{\hTh}}$, we obtain
\bel{ob-necessity-square}
2J_{\rm h}(s,\xi;u(\cdot))
=\dbE\Big[
\lan\dbP(s)\xi,\xi\ran
+\int_s^T
\big\lan\widetilde{\dbR}(\dbP)
[v(\cdot)](r),v(r)\big\ran \mathrm{d}r
\Big].
\ee
Substituting the definition of $v(\cdot)$ into
\rf{ob-necessity-square}, expanding the quadratic term
and using the identities
$$
\widetilde{\dbR}(\dbP)\bar{\hTh}
=-\widetilde{\dbS}(\dbP),\q
\bar{\hTh}^*\widetilde{\dbR}(\dbP)\bar{\hTh}
=\dbQ-\BF(\dbP),
$$
we obtain
$$
\begin{aligned}
&2J_{\rm h}(s,\xi;u(\cdot))
-\dbE\lan\dbP(s)\xi,\xi\ran =\dbE\int_s^T\Big(
\big\lan(\dbQ-\BF(\dbP))
[\mathcal X_{\rm h}^{s,\xi,u}(\cdot)](r),
\mathcal X_{\rm h}^{s,\xi,u}(r)\big\ran\\
&\qq\qq
+2\big\lan\widetilde{\dbS}(\dbP)
[\mathcal X_{\rm h}^{s,\xi,u}(\cdot)](r),u(r)\big\ran
+\big\lan\widetilde{\dbR}(\dbP)[u(\cdot)](r),
u(r)\big\ran
\Big)\mathrm{d}r.
\end{aligned}
$$
On the other hand, taking
$\xi_i=\xi$, $a_i(\cdot)=\dbB[u(\cdot)]$ and
$c_i(\cdot)=\dbD[u(\cdot)]$, $i=1,2$, in the
transposition identity of $\text{\bf(GOBE)}_{\rm Ric}$,
we obtain
$$
\begin{aligned}
&2J_{\rm h}(s,\xi;u(\cdot))
-\dbE\lan\dbP(s)\xi,\xi\ran=\dbE\int_s^T\Big(
\big\lan(\dbQ-\BF(\dbP))
[\mathcal X_{\rm h}^{s,\xi,u}(\cdot)](r),
\mathcal X_{\rm h}^{s,\xi,u}(r)\big\ran\\
&\qq\qq
+2\big\lan(\dbB^*\dbP+\dbS)
[\mathcal X_{\rm h}^{s,\xi,u}(\cdot)](r),u(r)\big\ran
+\big\lan\dbR[u(\cdot)](r),u(r)\big\ran\\
&\qq\qq
+2\big\lan\dbL_s[\xi,\dbB[u(\cdot)]](r),
\dbD[u(\cdot)](r)\big\ran
+\big\lan\dbK_s[\dbD[u(\cdot)]](r),
\dbD[u(\cdot)](r)\big\ran
\Big)\mathrm{d}r.
\end{aligned}
$$
Comparing the above two identities and using
\rf{Riccati-weights} and the adjoint relations,
we obtain
$$
\begin{aligned}
&\dbE\int_s^T\Big(
2\big\lan\dbL_s[\xi,\dbB[u(\cdot)]](r),
\dbD[u(\cdot)](r)\big\ran
+\big\lan\dbK_s[\dbD[u(\cdot)]](r),
\dbD[u(\cdot)](r)\big\ran\Big)\mathrm{d}r\\
&=\dbE\int_s^T\Big(
2\big\lan(\fD(\dbP)\dbC)
[\mathcal X_{\rm h}^{s,\xi,u}(\cdot)](r),
\dbD[u(\cdot)](r)\big\ran
+\big\lan\fD(\dbP)[\dbD[u(\cdot)]](r),
\dbD[u(\cdot)](r)\big\ran\Big)\mathrm{d}r.
\end{aligned}
$$
Since $s$, $\xi$ and $u(\cdot)$ are arbitrary,
\rf{diffusion-compatibility} holds.
Thus, the constructed generalized transposition
solution satisfies {\bf(RC)}.
This completes the proof.

\endpf

\subsection{Global solvability of $\mathbf{(GOBE)}_{\rm Ric}$
via policy iteration}
\label{sec:riccati-policy-iteration}

We now investigate the global solvability of
$\text{\bf(GOBE)}_{\rm Ric}$ on $[0,T]$ under
{\bf(H1)--(H3)}, without assuming closed-loop
solvability in advance.
Our approach is based on the linear equations
$\text{\bf(GOBE)}_{\hTh}$, the policy improvement
mapping \rf{ob-policy-map} and the Volterra estimate
\rf{ob-volterra-est}, in the spirit of the Lyapunov
iteration in \cite{Mei-Wei-Yong 2024}.

To ensure diffusion compatibility at each step
of the policy iteration, we introduce the following
structural assumption.

\ms

\no{\bf(PI)} There exists a set
$\mathcal C\subseteq\ThSpace[0,T]$ such that
$
0\in\mathcal C,$ $
\mathcal I(\mathcal C)\subseteq\mathcal C,
$
and ${\bf(RC)}_{\hTh}$ holds for every
$\hTh\in\mathcal C$.

\ms

Condition {\bf(PI)} requires only the diffusion
compatibility of the linear generalized transposition
solutions associated with a class of feedback
operators invariant under $\mathcal I$.
In particular, neither the solvability of
$\text{\bf(GOBE)}_{\rm Ric}$ nor the closedness
of $\mathcal C$ is assumed.
When $\dbD=0$, {\bf(PI)} is automatically satisfied
by taking $\mathcal C=\ThSpace[0,T]$.

Under {\bf(PI)}, the policy iteration yields the
following global solvability result for
$\text{\bf(GOBE)}_{\rm Ric}$.

\bt{ob-riccati-global}\sl
Let {\bf(H1)--(H3)} and {\bf(PI)} hold.
Then $\text{\bf(GOBE)}_{\rm Ric}$ admits a unique
generalized transposition solution $(\dbP,\dbL,\dbK)$
on $[0,T]$.
Moreover, the solution satisfies {\bf(RC)} and
\begin{equation*}
0\les\dbP(s)\les\overline{\dbP}(s),\q s\in[0,T],
\qquad \widetilde{\dbR}(\dbP)\ges\d I,
\end{equation*}
where $\overline{\dbP}:=\dbP^0=\mathcal P_{\dbG}(\dbQ)$
is the first component of the unique generalized
transposition solution to $\text{\bf(GOBE)}_0$ on $[0,T]$.
\et

\it Proof. \rm
{\rm (i)} {\it Policy iteration and convergence in the operator norm.}
Set $\hTh_0:=0$. For each $k\ges0$, let
$(\dbP_k,\dbL_k,\dbK_k)$ be the unique generalized
transposition solution to $\text{\bf(GOBE)}_{\hTh_k}$
on $[0,T]$, and define
\bel{ob-rational-global-iteration}
\hTh_{k+1}:=\mathcal I(\hTh_k)
=\Phi(\dbP_k)
=-\widetilde{\dbR}(\dbP_k)^{-1}
\widetilde{\dbS}(\dbP_k).
\ee
By {\bf(PI)}, $\hTh_k\in\mathcal C$ and
${\bf(RC)}_{\hTh_k}$ holds for every $k\ges0$.
Consequently, Lemma~\ref{ob-policy-cost-identity}(ii) yields
$$
0\les\dbP_{k+1}(s)\les\dbP_k(s)
\les\dbP_0(s)=\overline{\dbP}(s),\q
s\in[0,T],\q k\ges0.
$$
Combining this with \rf{ob-P-bound}, we obtain
$$
\sup_{k\ges0}\|\dbP_k\|
\les\sup_{k\ges0}\sup_{s\in[0,T]}\|\dbP_k(s)\|
\les\sup_{s\in[0,T]}\|\overline{\dbP}(s)\|
\les K(\|\dbG\|+T\|\dbQ\|).
$$
Moreover, by the nonnegativity of $\dbP_k$,
the positivity of $\fD$ and {\bf(H3)},
$$
\widetilde{\dbR}(\dbP_k)
=\dbR+\dbD^*\fD(\dbP_k)\dbD\ges\d I,\q k\ges0.
$$
Hence, by \rf{ob-rational-global-iteration}
and \rf{Riccati-weights},
$$
\|\hTh_{k+1}\|
\les\d^{-1}\|\widetilde{\dbS}(\dbP_k)\|
\les\d^{-1}\Big[
(\|\dbB\|+L_{\fD}\|\dbD\|\|\dbC\|)\|\dbP_k\|
+\|\dbS\|\Big].
$$
Consequently,
$\ds
\sup_{k\ges0}\|\hTh_k\|<\infty.
$
It follows from \rf{closed-loop-coefficients} that
the coefficient operators
$\widehat{\dbA}^{\hTh_k}$,
$\widehat{\dbC}^{\hTh_k}$ and the running operators
$\widehat{\dbQ}^{\hTh_k}$ are uniformly bounded in $k$.

\ss

We next establish the convergence of the sequences
$\{\dbP_k\}_{k\ges0}$ and $\{\hTh_k\}_{k\ges0}$
in the operator norm.
For $k\ges0$, set
$$
\BF_k:=(\hTh_{k+1}-\hTh_k)^*
\widetilde{\dbR}(\dbP_k)(\hTh_{k+1}-\hTh_k).
$$
To estimate the difference between two successive
iterates, we consider the linear {\bf(GOBE)} associated
with $(\widehat{\dbA}^{\hTh_{k+1}},
\widehat{\dbC}^{\hTh_{k+1}};0,\BF_k)$.
By Proposition~\ref{ob-generalized-existence},
it admits a unique generalized transposition solution
$(\Delta\dbP_k,\Delta\dbL_k,\Delta\dbK_k)$.
More precisely, for any $s\in[0,T)$ and admissible
test data $(\xi_i,a_i(\cdot),c_i(\cdot))$, $i=1,2$,
let $\mathcal X_i(\cdot)$ be the corresponding
solution to
$$
\left\{\begin{aligned}
&\mathrm{d}\mathcal X_i(r)=\big(
\widehat{\dbA}^{\hTh_{k+1}}[\mathcal X_i(\cdot)](r)
+a_i(r)\big)\mathrm{d}r
+\big(
\widehat{\dbC}^{\hTh_{k+1}}[\mathcal X_i(\cdot)](r)
+c_i(r)\big)\mathrm{d}W(r),\\
&\mathcal X_i(s)=\xi_i.
\end{aligned}\right.
$$
Then $(\Delta\dbP_k,\Delta\dbL_k,\Delta\dbK_k)$
satisfies
\bel{ob-policy-difference-equation}
\left\{\begin{aligned}
&\dbE\int_s^T
\lan\BF_k[\mathcal X_1(\cdot)](r),\mathcal X_2(r)\ran \mathrm{d}r\\
&=\dbE\Big[
\lan\Delta\dbP_k(s)\xi_1,\xi_2\ran
+\int_s^T\Big(
\lan\Delta\dbP_k[a_1(\cdot)](r),\mathcal X_2(r)\ran
+\lan\Delta\dbP_k[\mathcal X_1(\cdot)](r),a_2(r)\ran
\Big)\mathrm{d}r\\
&\q
+\int_s^T\Big(
\lan\Delta\dbL_{k,s}[\xi_1,a_1(\cdot)](r),c_2(r)\ran
+\lan c_1(r),\Delta\dbL_{k,s}
[\xi_2,a_2(\cdot)](r)\ran
+\lan\Delta\dbK_{k,s}[c_1(\cdot)](r),c_2(r)\ran
\Big)\mathrm{d}r
\Big],\\
&\Delta\dbP_k(T)=0.
\end{aligned}\right.
\ee
In particular, taking $a_i(\cdot)=c_i(\cdot)=0$
and $\xi_i=\xi$, $i=1,2$, in
\rf{ob-policy-difference-equation}, we obtain
$$
\dbE\lan\Delta\dbP_k(s)\xi,\xi\ran
=\dbE\int_s^T
\big\lan\BF_k
[\mathcal X_{\rm h}^{s,\xi,\hTh_{k+1},0}(\cdot)](r),
\mathcal X_{\rm h}^{s,\xi,\hTh_{k+1},0}(r)\big\ran \mathrm{d}r
=\dbE\lan(\dbP_k(s)-\dbP_{k+1}(s))\xi,\xi\ran,
$$
where the last equality follows from
\rf{ob-policy-improvement} and the definition of
$\BF_k$.
By the self-adjointness of the corresponding operators
and the polarization identity, we have
$$
\Delta\dbP_k(s)=\dbP_k(s)-\dbP_{k+1}(s),
\q s\in[0,T).
$$
The same identity holds at $s=T$, since
$\Delta\dbP_k(T)=0$ and
$\dbP_k(T)=\dbP_{k+1}(T)=\dbG$.
Consequently, applying the Volterra estimate
\rf{ob-volterra-est} to
\rf{ob-policy-difference-equation}, we obtain
$$
\|(\dbP_{k+1}-\dbP_k)|_{[s,T]}\|
=\|\Delta\dbP_k|_{[s,T]}\|
\les K\int_s^T\|\BF_k|_{[r,T]}\|\mathrm{d}r,
\q s\in[0,T),
$$
where $K$ is independent of $k$ by the uniform
estimates established above.

For $k\ges1$, by the definition of $\BF_k$,
\rf{ob-rational-global-iteration}, the restriction
compatibility \rf{ob-diffusion-map-restriction} and
Lemma~\ref{ob-rational-Lip}, we have
$$
\begin{aligned}
\|\BF_k|_{[r,T]}\|
&\les K\|(\hTh_{k+1}-\hTh_k)|_{[r,T]}\|^2\\
&\les K\|(\dbP_k-\dbP_{k-1})|_{[r,T]}\|^2
\les K\|(\dbP_k-\dbP_{k-1})|_{[r,T]}\|,
\end{aligned}
$$
where the last inequality follows from the uniform
boundedness of $\{\dbP_k\}_{k\ges0}$.
Consequently,
\bel{ob-policy-iteration-volterra}
\|(\dbP_{k+1}-\dbP_k)|_{[s,T]}\|
\les K\int_s^T
\|(\dbP_k-\dbP_{k-1})|_{[r,T]}\|\mathrm{d}r,
\q k\ges1.
\ee
Iterating \rf{ob-policy-iteration-volterra}, we obtain
$$
\|(\dbP_{k+1}-\dbP_k)|_{[s,T]}\|
\les\frac{K^k(T-s)^k}{k!}\|\dbP_1-\dbP_0\|,
\q k\ges0.
$$
In particular, taking $s=0$ yields
$$
\sum_{k=0}^\infty\|\dbP_{k+1}-\dbP_k\|
\les
\|\dbP_1-\dbP_0\|
\sum_{k=0}^\infty\frac{(KT)^k}{k!}
=e^{KT}\|\dbP_1-\dbP_0\|<\infty.
$$
Thus, by the completeness of $\sP[0,T]$,
there exists $\dbP\in\sP[0,T]$ such that
$\ds
\lim_{k\to\infty}\|\dbP_k-\dbP\|=0.
$
By the closedness of the cone of nonnegative
operators in the operator norm, the positivity
of $\fD$ and {\bf(H3)}, we have
$$
\dbP\ges0,\qquad
\widetilde{\dbR}(\dbP)
=\dbR+\dbD^*\fD(\dbP)\dbD\ges\d I.
$$
Set
$
\bar{\hTh}:=\Phi(\dbP)\in\ThSpace[0,T].
$
By \rf{ob-rational-global-iteration} and
Lemma~\ref{ob-rational-Lip}, we have
$$
\|\hTh_{k+1}-\bar{\hTh}\|
=\|\Phi(\dbP_k)-\Phi(\dbP)\|
\les K\|\dbP_k-\dbP\|
\longrightarrow0,\qq k\to\i .
$$
Consequently, as $k\to\i $,
$
\dbP_k\longrightarrow\dbP,$ $
\hTh_k\longrightarrow\bar{\hTh}
$ in the operator norm.

\ms

 (ii) {\it Construction of a generalized transposition
solution to $\text{\bf(GOBE)}_{\rm Ric}$.}
Since ${\bf(RC)}_{\hTh_k}$ holds for every $k\ges0$,
by \rf{ob-policy-open-representation},
$$
\dbP_k=\mathcal P_{\dbG}(\BF_{\hTh_k}(\dbP_k)),
\q k\ges0.
$$
By the convergence established in (i),
{\rf{ob-diffusion-map-bound} and}
\rf{ob-policy-affine-generator}, we have
$$
\BF_{\hTh_k}(\dbP_k)
\longrightarrow\BF_{\bar{\hTh}}(\dbP)
\quad\hbox{in the operator norm}.
$$
Moreover, by the definition of $\bar{\hTh}$,
$$
\begin{aligned}
\BF_{\bar{\hTh}}(\dbP)
&=\dbQ+\widetilde{\dbS}(\dbP)^*\bar{\hTh}
+\bar{\hTh}^*\widetilde{\dbS}(\dbP)
+\bar{\hTh}^*\widetilde{\dbR}(\dbP)\bar{\hTh}=\dbQ-\bar{\hTh}^*
\widetilde{\dbR}(\dbP)\bar{\hTh}\\
&=\dbQ-\widetilde{\dbS}(\dbP)^*
\widetilde{\dbR}(\dbP)^{-1}
\widetilde{\dbS}(\dbP)
=\BF(\dbP).
\end{aligned}
$$
Consequently,
$$
\lim_{k\to\infty}
\|\BF_{\hTh_k}(\dbP_k)-\BF(\dbP)\|=0.
$$
By \rf{ob-transposition-stability} and the definition
of $\mathcal P_{\dbG}$, we have
$$
 \|\dbP_k-\mathcal P_{\dbG}(\BF(\dbP))\| =\|\mathcal P_{\dbG}(\BF_{\hTh_k}(\dbP_k))
-\mathcal P_{\dbG}(\BF(\dbP))\| \les KT\|\BF_{\hTh_k}(\dbP_k)-\BF(\dbP)\|
\longrightarrow0.
$$
Since $\dbP_k\longrightarrow\dbP$ in the operator norm,
it follows that
$
\dbP=\mathcal P_{\dbG}(\BF(\dbP)).
$

Consider the linear {\bf(GOBE)} associated with
$(\dbA,\dbC;\dbG,\BF(\dbP))$ on $[0,T]$.
By Proposition~\ref{ob-generalized-existence},
it admits a unique generalized transposition solution
$(\dbP^{\sharp},\dbL,\dbK)$.
By the definition of $\mathcal P_{\dbG}$ and the
fixed-point identity established above, we have
$$
\dbP^{\sharp}=\mathcal P_{\dbG}(\BF(\dbP))=\dbP
$$
as process operators.
Consequently, $\BF(\dbP^{\sharp})=\BF(\dbP)$,
and {\bf(UP)}, established for $\dbP$ in part {\rm (i)},
also holds for $\dbP^{\sharp}$.
Hence $(\dbP^{\sharp},\dbL,\dbK)$ is a generalized
transposition solution to $\text{\bf(GOBE)}_{\rm Ric}$.
Hereafter, we denote the operator family
$\{\dbP^{\sharp}(s)\}_{s\in[0,T]}$ by
$\{\dbP(s)\}_{s\in[0,T]}$ and write the constructed
solution as $(\dbP,\dbL,\dbK)$.

Furthermore, by \rf{ob-transposition-stability},
$$
\sup_{s\in[0,T]}\|\dbP_k(s)-\dbP(s)\|
\les KT\|\BF_{\hTh_k}(\dbP_k)-\BF(\dbP)\|
\longrightarrow0.
$$
Passing to the limit in the operator inequalities
established in part {\rm (i)}, we obtain
 $
0\les\dbP(s)\les\overline{\dbP}(s),$ $ s\in[0,T].
 $

\ms

{\rm (iii)} {\it Verification of {\bf(RC)}.}
For any $s\in[0,T)$,
$\xi\in L^2_{\cF_s}(\O;\dbR^n)$ and
$u(\cdot)\in\sU[s,T]$, set
$$
v_k(\cdot):=u(\cdot)
-\hTh_k[\mathcal X_{\rm h}^{s,\xi,u}(\cdot)],\q
v(\cdot):=u(\cdot)
-\bar{\hTh}[\mathcal X_{\rm h}^{s,\xi,u}(\cdot)].
$$
By uniqueness of the solutions to the corresponding
state equations, we have
$$
\mathcal X_{\rm h}^{s,\xi,\hTh_k,v_k}(\cdot)
=\mathcal X_{\rm h}^{s,\xi,u}(\cdot),\qquad
\hTh_k[\mathcal X_{\rm h}^{s,\xi,\hTh_k,v_k}(\cdot)]
+v_k(\cdot)=u(\cdot).
$$
Since ${\bf(RC)}_{\hTh_k}$ holds for every $k\ges0$,
applying \rf{ob-policy-cost-formula} with
$\hTh=\hTh_k$ and $v(\cdot)=v_k(\cdot)$ yields
$$
\begin{aligned}
&\q 2J_{\rm h}(s,\xi;u(\cdot))
-\dbE\lan\dbP_k(s)\xi,\xi\ran\\
&=\dbE\int_s^T\Big(
2\big\lan
\big(\widetilde{\dbS}(\dbP_k)
+\widetilde{\dbR}(\dbP_k)\hTh_k\big)
[\mathcal X_{\rm h}^{s,\xi,u}(\cdot)](r),v_k(r)\big\ran
+\big\lan\widetilde{\dbR}(\dbP_k)
[v_k(\cdot)](r),v_k(r)\big\ran
\Big)\mathrm{d}r.
\end{aligned}
$$
By the convergence established in {\rm (i)},
\rf{ob-diffusion-map-bound} and \rf{Riccati-weights},
we have
$$
\widetilde{\dbR}(\dbP_k)
\longrightarrow\widetilde{\dbR}(\dbP),\qq
\widetilde{\dbS}(\dbP_k)
+\widetilde{\dbR}(\dbP_k)\hTh_k
\longrightarrow
\widetilde{\dbS}(\dbP)
+\widetilde{\dbR}(\dbP)\bar{\hTh}=0
$$
in the operator norm.
Moreover, as $k\to\i$,
$$
\dbE\int_s^T|v_k(r)-v(r)|^2\mathrm{d}r
=\dbE\int_s^T
\big|(\hTh_k-\bar{\hTh})
[\mathcal X_{\rm h}^{s,\xi,u}(\cdot)](r)\big|^2\mathrm{d}r
\les\|\hTh_k-\bar{\hTh}\|^2
\dbE\int_s^T|\mathcal X_{\rm h}^{s,\xi,u}(r)|^2\mathrm{d}r
\longrightarrow0.
$$
Consequently, passing to the limit in the above
cost identity and using the uniform convergence
of $\dbP_k(s)$ established in {\rm (ii)}, we obtain
\bel{ob-policy-limit-square}
\begin{aligned}
2J_{\rm h}(s,\xi;u(\cdot))
=\dbE\Big[
&\lan\dbP(s)\xi,\xi\ran
+\int_s^T
\big\lan\widetilde{\dbR}(\dbP)
[v(\cdot)](r),v(r)\big\ran \mathrm{d}r
\Big].
\end{aligned}
\ee
Note that
$
\widetilde{\dbR}(\dbP)\bar{\hTh}
=-\widetilde{\dbS}(\dbP),$ $
\bar{\hTh}^*\widetilde{\dbR}(\dbP)\bar{\hTh}
=\dbQ-\BF(\dbP).
$
Expanding the quadratic term in
\rf{ob-policy-limit-square} and comparing the resulting
identity with the transposition identity
\rf{ob-transposition} with $\BF=\BF(\dbP)$, exactly
as in part {\rm (iii)} of the proof of
Theorem~\ref{ob-policy-riccati-necessity},
we obtain \rf{diffusion-compatibility}.
Since $(s,\xi,u(\cdot))$ is arbitrary, the constructed
generalized transposition solution satisfies {\bf(RC)}.
The uniqueness follows from Lemma~\ref{ob-rational-Lip}.

\endpf

 \ms

 Combining Theorems~\ref{ob-riccati-global}
and \ref{closed-loop-explicit}, we obtain the
following global closed-loop solvability result.

\bc{ob-global-closed-loop-solvability}\sl
Let {\bf(H1)--(H3)} and {\bf(PI)} hold.
Then Problem (OLQ) is closed-loop solvable on $[0,T]$
in the sense of Definition~\ref{closed-loop}.
A closed-loop optimal strategy on $[0,T]$ is given by
\rf{optimal-feedback} with $t=0$, where the feedback
operator is given by
$$
\bar{\hTh}=\Phi(\dbP)=-\widetilde{\dbR}(\dbP)^{-1}
\widetilde{\dbS}(\dbP),
$$
and $(\dbP,\dbL,\dbK)$ is the unique generalized
transposition solution to $\text{\bf(GOBE)}_{\rm Ric}$
on $[0,T]$ satisfying {\bf(RC)}.
For every $t\in[0,T)$, the restriction of this
strategy to $[t,T]$ remains closed-loop optimal.
The corresponding value function and cost decomposition
are given in Theorem~\ref{closed-loop-explicit}.
\ec

\subsection{On the diffusion compatibility conditions}
\label{subsec:diffusion-compatibility-discussion}

We now examine the roles and limitations of the
diffusion compatibility conditions {\bf(RC)} and
${\bf(RC)}_{\hTh}$ and the structural condition
{\bf(PI)} for policy iteration, distinguishing
between control-independent and control-dependent
diffusion.

\ms

\no{\it Control-independent diffusion.}
When $\dbD=0$, both sides of
\rf{diffusion-compatibility} and
\rf{ob-policy-diffusion-compatibility} vanish.
Hence, {\bf(RC)} holds for every generalized
transposition solution to
$\text{\bf(GOBE)}_{\rm Ric}$, and
${\bf(RC)}_{\hTh}$ holds for every
$\hTh\in\ThSpace[t,T]$.
Consequently, {\bf(PI)} is satisfied with
$\mathcal C=\ThSpace[0,T]$.

In this case,
$
\widetilde{\dbR}(M)=\dbR,$ $
\widetilde{\dbS}(M)=\dbB^*M+\dbS,
$
and the Riccati generator reduces to
$$
\BF(M)
=\dbQ-(\dbB^*M+\dbS)^*
\dbR^{-1}(\dbB^*M+\dbS).
$$
Thus, the Riccati-type equation is independent
of the choice of the diffusion-weight mapping
$\fD$.

Under {\bf(H1)--(H3)}, Theorems
\ref{closed-loop-explicit} and
\ref{ob-policy-riccati-necessity} yield the
equivalence between the closed-loop solvability
of Problem (OLQ) and the solvability of
$\text{\bf(GOBE)}_{\rm Ric}$ on $[t,T]$.
Moreover, by Theorem~\ref{ob-riccati-global}
and Corollary~\ref{ob-global-closed-loop-solvability},
$\text{\bf(GOBE)}_{\rm Ric}$ is globally well posed
and Problem (OLQ) is closed-loop solvable on $[0,T]$,
with the optimal feedback operator given by
$$
\bar{\hTh}=\Phi(\dbP)
=-\dbR^{-1}(\dbB^*\dbP+\dbS).
$$

\ms

\no{\it Control-dependent diffusion.}
When $\dbD\ne0$, the diffusion compatibility
conditions are no longer automatic and may depend
on the choice of the diffusion-weight mapping
$\fD$.
Under {\bf(H1)--(H3)}, the conditions {\bf(RC)},
${\bf(RC)}_{\hTh}$ and {\bf(PI)} play different
roles in the Riccati theory.

\begin{itemize}

\item
Condition {\bf(RC)} is imposed on a generalized
transposition solution $(\dbP,\dbL,\dbK)$ to
$\text{\bf(GOBE)}_{\rm Ric}$.
It yields the completion-of-squares identity
\rf{nonhomogeneous-square} and hence the closed-loop
solvability of Problem (OLQ), with the optimal
feedback operator given by
$\bar{\hTh}=\Phi(\dbP)$, as established in
Theorem~\ref{closed-loop-explicit}.

\item
For a prescribed feedback operator $\hTh$,
condition ${\bf(RC)}_{\hTh}$ is imposed on the
generalized transposition solution to the linear
equation $\text{\bf(GOBE)}_{\hTh}$.
It yields the cost identity
\rf{ob-policy-cost-formula}, the policy improvement
identity \rf{ob-policy-improvement}, and the
fixed-point representation
\rf{ob-policy-open-representation}.
In particular, if ${\bf(RC)}_{\bar{\hTh}}$ holds
for an optimal feedback operator $\bar{\hTh}$,
then $\text{\bf(GOBE)}_{\rm Ric}$ admits a unique
generalized transposition solution satisfying
{\bf(RC)}, by
Theorem~\ref{ob-policy-riccati-necessity}.

\item
Condition {\bf(PI)} ensures that
${\bf(RC)}_{\hTh_k}$ holds at each step of the
policy iteration \rf{ob-rational-global-iteration}.
Under this condition, Theorem~\ref{ob-riccati-global}
establishes the global well-posedness of
$\text{\bf(GOBE)}_{\rm Ric}$ without assuming
closed-loop solvability in advance.
Moreover, the resulting solution satisfies
{\bf(RC)}.

\end{itemize}

 None of these conditions is required for the
well-posedness of the linear equations
$\text{\bf(GOBE)}_{\hTh}$.

 \ss

The following example shows that, in the absence
of {\bf(RC)}, the feedback operator given in
Theorem~\ref{closed-loop-explicit} need not be
optimal, even when Problem (OLQ) is closed-loop
solvable and $\text{\bf(GOBE)}_{\rm Ric}$ admits
a unique generalized transposition solution.

\begin{example}\label{diffusion-compatibility-remark}\sl
Let $n=m=1$, set $H(r)=1+W(r)$, and take
$
\dbA=\dbB=\dbC=\dbQ=\dbS=0,$ $
\dbD=\dbR=I,$ $
\dbG\xi=H(T)\dbE[H(T)\xi],
$
with all inhomogeneous terms zero.
Since $\dbG$ is a nonnegative self-adjoint rank-one
operator with $\|\dbG\|=\dbE[H(T)^2]=1+T$,
{\bf(H1)--(H3)} hold.

\ss

For any $s\in[0,T)$ and
$(\xi,u(\cdot))\in L^2_{\cF_s}(\O;\dbR)\times\sU[s,T]$,
the state equation and cost functional reduce to
$$
\mathrm{d}X(r)=u(r)\mathrm{d}W(r),\q r\in[s,T],\q X(s)=\xi,
$$
and
$$
J_{\rm h}(s,\xi;u(\cdot))
=\frac12\big|\dbE[H(T)X(T)]\big|^2
+\frac12\dbE\int_s^T|u(r)|^2\mathrm{d}r,
$$
respectively.
This is a special case of Problem (MF-LQ)
with a randomly weighted terminal mean.

Since $H(T)=H(s)+W(T)-W(s)$, the It\^o isometry gives
$$
\dbE[H(T)X(T)]
=\dbE[H(s)\xi]+\dbE\int_s^T u(r)\mathrm{d}r,
$$
and
$$
2J_{\rm h}(s,\xi;u(\cdot))
=\Big(\dbE[H(s)\xi]+\dbE\int_s^T u(r)\mathrm{d}r\Big)^2
+\dbE\int_s^T|u(r)|^2\mathrm{d}r.
$$
The stationarity condition for this uniformly convex
functional is
$$
\bar u(r)+\dbE[H(s)\xi]
+\dbE\int_s^T\bar u(\tau)\mathrm{d}\tau=0,
\q \hbox{a.e. }r\in[s,T],\ \hbox{a.s.}
$$
It follows that $\bar u(\cdot)$ is deterministic
and constant in time. Solving the above equation
and substituting the resulting control into the
cost functional yield
$$
\bar u(r)=-\frac{\dbE[H(s)\xi]}{1+T-s},\q
V_{\rm h}(s,\xi)
=\frac{|\dbE[H(s)\xi]|^2}{2(1+T-s)}.
$$

Along the optimal state trajectory,
$$
\dbE[H(r)\bar X(r)]
=\dbE[H(s)\xi]+\dbE\int_s^r\bar u(\tau)\mathrm{d}\tau
=\frac{1+T-r}{1+T-s}\dbE[H(s)\xi].
$$
It follows that $\bar u(\cdot)=\bar{\hTh}[\bar X(\cdot)]$,
where
$$
\bar{\hTh}[\f(\cdot)](r)
=-\frac{\dbE[H(r)\f(r)]}{1+T-r}.
$$
The operator $\bar{\hTh}$ is time-local, and the
Cauchy--Schwarz inequality gives
$\|\bar{\hTh}\|\les\sqrt{1+T}$.
Since the same feedback operator applies to every
initial pair $(s,\xi)$, $(\bar{\hTh},0)$ is a
closed-loop optimal strategy on $[0,T]$.

\ss

Now fix any diffusion-weight mapping $\fD$ satisfying
\rf{ob-diffusion-weight-map} and
\rf{ob-diffusion-map-restriction}.
Since
$
\widetilde{\dbS}(M)=0,$ $
\widetilde{\dbR}(M)=I+\fD(M),
$
the Riccati generator vanishes throughout its domain.
Let $(\dbP,\dbL,\dbK)$ be the unique generalized
transposition solution to the linear {\bf(GOBE)}
with zero running operator.
For the test data $(\xi_i,0,c_i(\cdot))$, $i=1,2$,
the same calculation as above gives
$$
\dbE\lan\dbG\mathcal X_1(T),\mathcal X_2(T)\ran
=\prod_{i=1}^2\Big(
\dbE[H(s)\xi_i]+\dbE\int_s^T c_i(r)\mathrm{d}r\Big).
$$
Comparing the terms in this product with
\rf{ob-transposition} yields
\bel{Ex-sol}
 \dbP(s)\xi=H(s)\dbE[H(s)\xi],\q \dbL_s[\xi,0](r)=\dbE[H(s)\xi],\q
\dbK_s[u(\cdot)](r)=\dbE\int_s^T u(\tau)\mathrm{d}\tau.
\ee
Since $\dbP\ges0$, we have
$\widetilde{\dbR}(\dbP)=I+\fD(\dbP)\ges I$.
Thus, $(\dbP,\dbL,\dbK)$ is also the unique generalized
transposition solution to $\text{\bf(GOBE)}_{\rm Ric}$
on $[0,T]$.

Since $\dbC=0$, the right-hand side of
\rf{diffusion-compatibility} is even in $u(\cdot)$.
On the other hand, for $s=0$ and $\xi=1$, using
$\dbB=0$, $\dbD=I$ and \rf{Ex-sol}, we obtain
$$
\begin{aligned}
&\dbE\int_0^T\Big[
2\big\lan\dbL_0[1,\dbB[u(\cdot)]](r),
\dbD[u(\cdot)](r)\big\ran
+\big\lan\dbK_0[\dbD[u(\cdot)]](r),
\dbD[u(\cdot)](r)\big\ran
\Big]\mathrm{d}r\\
&=\dbE\int_0^T\Big[
2\dbL_0[1,0](r)u(r)
+\dbK_0[u(\cdot)](r)u(r)
\Big]\mathrm{d}r\\
&=\dbE\int_0^T\Big[
2u(r)+\Big(\dbE\int_0^T u(\tau)\mathrm{d}\tau\Big)u(r)
\Big]\mathrm{d}r=2\dbE\int_0^T u(r)\mathrm{d}r
+\Big(\dbE\int_0^T u(r)\mathrm{d}r\Big)^2.
\end{aligned}
$$
This expression takes the values $T^2+2T$ and
$T^2-2T$ for $u(\cdot)\equiv1$ and $u(\cdot)\equiv-1$,
respectively. Hence, {\bf(RC)} fails for every
admissible choice of $\fD$.

The resulting feedback operator
$\Phi(\dbP)=-\widetilde{\dbR}(\dbP)^{-1}
\widetilde{\dbS}(\dbP)=0$
is not optimal, since
$$
J_{\rm h}(0,1;0)=\frac12
>\frac{1}{2(1+T)}=V_{\rm h}(0,1).
$$
\end{example}

Although the diffusion compatibility conditions
introduced above do not hold automatically in
the general operator framework, they are consistent
with the classical theory of mean-field LQ control
with deterministic coefficients.
In the next section, we construct a diffusion-weight
mapping $\fD$ for this class of problems and show
that the required compatibility conditions hold
under {\bf(H1)--(H3)} alone, even when the control
enters the diffusion term.
With this choice of $\fD$, the Riccati-type equation
$\text{\bf(GOBE)}_{\rm Ric}$ reduces to the classical
coupled matrix Riccati equations.

\section{Recovery of classical mean-field LQ theory
with deterministic coefficients}

Consider Problem (OLQ) with coefficient and weighting
operators of the form
$$
\begin{aligned}
&\dbM[\f(\cdot)](r)
=M(r)\f(r)+\widehat M(r)\dbE[\f(r)],
\q M=A,B,C,D,Q,S,R,\\
&\dbG\xi=G\xi+\widehat G\dbE[\xi].
\end{aligned}
$$
All matrices are deterministic, and the time-dependent
ones are essentially bounded. The matrices $Q$,
$\widehat Q$, $R$, $\widehat R$, $G$ and $\widehat G$
are symmetric.
This formulation includes the mean-field LQ problem
of Yong \cite{Yong 2013} and allows for state--control
cross terms in the cost functional as in
\cite{Li-Sun-Yong 2016,Sun 2017}.

On the state and control process spaces, define
$$
\Pi_2[\f(\cdot)](r):=\dbE[\f(r)],\q
\Pi_1:=I-\Pi_2.
$$
Thus, $\Pi_2$ and $\Pi_1$ are the orthogonal projections
onto the subspaces of deterministic and centered
processes, respectively.
We use the same notation for the corresponding
projections on the spaces of random variables at
each fixed time.

Identifying deterministic matrix-valued functions
with the corresponding multiplication operators,
we obtain
\bel{ob-policy-mf-structure}
\begin{aligned}
&\dbM=M_1\Pi_1+M_2\Pi_2,\q M=A,B,C,D,Q,S,R,\\
&\dbG=G_1\Pi_1+G_2\Pi_2,
\end{aligned}
\ee
where
$
M_1:=M,$ $M_2:=M+\widehat M,$
$G_1:=G,$ $G_2:=G+\widehat G.
$
By this orthogonal decomposition, {\bf(H3)} is
equivalent to the existence of a constant $\d>0$
such that
$$
G_i\ges0,\q R_i\ges\d I,\q
Q_i-S_i^\top R_i^{-1}S_i\ges0,\q i=1,2,
$$
where the inequalities involving the running
weights hold a.e. on $[0,T]$.

\ms
To recover the classical mean-field Riccati equations,
we seek an appropriate diffusion-weight mapping $\fD$.
Since the It\^o integral has zero mean, the centered
state has the same diffusion coefficient as the
state itself. Consequently, for a value operator
of the form $\dbP=P_1\Pi_1+P_2\Pi_2$, the quadratic
variation terms are weighted solely by $P_1$.
We are thus led to require
$$
\fD(P_1\Pi_1+P_2\Pi_2)=P_1.
$$
The following lemma provides such a mapping on
the entire operator space $\sP[0,T]$, satisfying
\rf{ob-diffusion-weight-map}--\rf{ob-diffusion-map-bound}.

\begin{lemma}\label{ob-mf-diffusion-map-construction}\sl
There exists a bounded positive linear mapping
$
\fD_{\rm mf}:\sP[0,T]\longrightarrow\sP[0,T]
$
with the following properties.

\ss

{\rm (i)} For every $M\in\sP[0,T]$, $\fD_{\rm mf}(M)$
is the operator of multiplication by an essentially
bounded deterministic symmetric matrix-valued
function, and
$$
\|\fD_{\rm mf}(M)\|\les\|M\|.
$$

{\rm (ii)} The mapping $\fD_{\rm mf}$ is compatible
with restrictions in the sense of
\rf{ob-diffusion-map-restriction}.

\ss

{\rm (iii)} For any essentially bounded deterministic
symmetric matrix-valued functions $N_1(\cdot)$ and
$N_2(\cdot)$, we have
\bel{ob-mf-diffusion-map-block}
\fD_{\rm mf}(N_1\Pi_1+N_2\Pi_2)=N_1.
\ee
\end{lemma}

\it Proof. \rm
Let $\zeta(r):=W(r)/\sqrt r$ for $r>0$, and set
$\zeta(0):=0$. Then
$$
\dbE[\zeta(r)]=0,\q
\dbE|\zeta(r)|^2=1,\q r>0.
$$
For any $M\in\sP[0,T]$, define a deterministic
matrix-valued function $m_M(\cdot)$ by
$$
m_M(r)x
:=\dbE\big[\zeta(r)M[\zeta(\cdot)x](r)\big],
\q x\in\dbR^n,\q \mbox{a.e. } r\in[0,T].
$$

By the time-locality of $M$, for any interval
$J\subseteq[0,T]$ and $x,y\in\dbR^n$, we have
$$
\int_J\lan m_M(r)x,y\ran \mathrm{d}r
 =\dbE\int_J
\lan M[\zeta(\cdot)x](r),\zeta(r)y\ran \mathrm{d}r =\dbE\int_0^T
\lan M[\mathbf1_J(\cdot)\zeta(\cdot)x](r),
\mathbf1_J(r)\zeta(r)y\ran \mathrm{d}r.
$$
Consequently, by the boundedness and self-adjointness
of $M$,
$$
 \Big|\int_J\lan m_M(r)x,y\ran \mathrm{d}r\Big|
\les\|M\||J||x||y|,\q \int_J\lan m_M(r)x,y\ran \mathrm{d}r
=\int_J\lan x,m_M(r)y\ran \mathrm{d}r.
$$
Moreover, if $M\ges0$, then
$$
\int_J\lan m_M(r)x,x\ran \mathrm{d}r\ges0.
$$
Applying the Lebesgue differentiation theorem,
first for $x,y$ in a countable dense subset of
$\dbR^n$ and then by continuity, we obtain
$$
|m_M(r)|_{\rm op}\les\|M\|,\q
m_M(r)^\top=m_M(r),
$$
and, whenever $M\ges0$,
$
m_M(r)\ges0,
$
for a.e. $r\in[0,T]$.

We now define
\begin{equation*}
\fD_{\rm mf}(M)[\f(\cdot)](r)
:=m_M(r)\f(r),\q M\in\sP[0,T].
\end{equation*}
By the linearity of $M\mapsto m_M$ and the above
properties, $\fD_{\rm mf}$ is a bounded positive
linear mapping satisfying {\rm (i)}.

For any deterministic subinterval $I\subseteq[0,T]$,
we use the same construction with $\zeta$ restricted
to $I$. By the time-locality of $M$,
$$
(M|_I)[\zeta|_I(\cdot)x](r)
=M[\mathbf1_I(\cdot)\zeta(\cdot)x](r)
=M[\zeta(\cdot)x](r),
$$
for a.e. $r\in I$. Consequently,
$$
\fD_{\rm mf}(M)|_I
=\fD_{{\rm mf},I}(M|_I),
$$
which proves {\rm (ii)}.

Finally, let $M=N_1\Pi_1+N_2\Pi_2$.
Since
$
\Pi_1[\zeta(\cdot)x]=\zeta(\cdot)x,$ $
\Pi_2[\zeta(\cdot)x]=0,
$
we have
$$
m_M(r)x
=\dbE\big[|\zeta(r)|^2N_1(r)x\big]
=N_1(r)x,
$$
for a.e. $r\in[0,T]$. Hence
\rf{ob-mf-diffusion-map-block} follows.
This completes the proof.

\endpf

\ms
In what follows, we take $\fD=\fD_{\rm mf}$ in
\rf{Riccati-weights} and the associated diffusion
compatibility conditions.

The following proposition shows that, with this
choice of $\fD$, the required compatibility
conditions hold under {\bf(H1)--(H3)} alone
for mean-field LQ problems with deterministic
coefficients. Moreover, $\text{\bf(GOBE)}_{\rm Ric}$
reduces to the classical coupled matrix Riccati
equations, and the corresponding optimal feedback
operator is obtained explicitly.

\bp{ob-policy-mf-compatibility}\sl
Let {\bf(H1)--(H3)} hold and suppose that the coefficient
and weighting operators have the mean-field structure
\rf{ob-policy-mf-structure} with deterministic matrices.
Set
$$
\mathcal C:=\big\{
\hTh=\hTh_1\Pi_1+\hTh_2\Pi_2\mid
\hTh_i\in L^\infty(0,T;\dbR^{m\times n}),\ i=1,2
\big\}.
$$
Then the following assertions hold.

\ss

{\rm (i)} Condition ${\bf(RC)}_{\hTh}$ holds for every
$\hTh\in\mathcal C$.

\ss

{\rm (ii)} Condition {\bf(PI)} holds with the feedback
class $\mathcal C$. Hence,
$\text{\bf(GOBE)}_{\rm Ric}$ admits a unique generalized
transposition solution $(\dbP,\dbL,\dbK)$ on $[0,T]$,
which satisfies {\bf(RC)}.

\ss

{\rm (iii)} The value component $\dbP$ admits the
representation
$
\dbP(r)=P_1(r)\Pi_1+P_2(r)\Pi_2,$ $ r\in[0,T],
$
where $(P_1,P_2)$ is the unique nonnegative symmetric
absolutely continuous solution to the coupled matrix
Riccati equations
\bel{ob-mf-deterministic-riccati}
\left\{\begin{aligned}
&\dot P_i+P_iA_i+A_i^\top P_i+C_i^\top P_1C_i+Q_i
-\mathcal S_i^\top\mathcal R_i^{-1}\mathcal S_i=0,
\q i=1,2,\\
&P_i(T)=G_i,\q i=1,2,
\end{aligned}\right.
\ee
with
\bel{ob-mf-deterministic-riccati-weights}
\mathcal R_i:=R_i+D_i^\top P_1D_i,\q
\mathcal S_i:=B_i^\top P_i+D_i^\top P_1C_i+S_i,
\q i=1,2.
\ee
Moreover, $\mathcal R_i\ges\d I$, $i=1,2$, a.e. on
$[0,T]$.

Consequently, Problem (OLQ) is closed-loop solvable
on $[0,T]$, with a closed-loop optimal strategy
given by \rf{optimal-feedback}, in which the feedback
operator is explicitly given by
\bel{ob-mf-deterministic-feedback}
\bar{\hTh}
=-\mathcal R_1^{-1}\mathcal S_1\Pi_1
-\mathcal R_2^{-1}\mathcal S_2\Pi_2.
\ee
\ep

\it Proof. \rm\
{\rm (i)} Fix any
$\hTh=\hTh_1\Pi_1+\hTh_2\Pi_2\in\mathcal C$.
For $i=1,2$, set
$$
A_i^{\hTh_i}:=A_i+B_i\hTh_i,\q
C_i^{\hTh_i}:=C_i+D_i\hTh_i,\q
Q_i^{\hTh_i}:=Q_i+S_i^\top\hTh_i
+\hTh_i^\top S_i+\hTh_i^\top R_i\hTh_i.
$$
By \rf{closed-loop-coefficients} and
\rf{ob-policy-mf-structure}, we have
$$
\widehat{\dbA}^{\hTh}
=A_1^{\hTh_1}\Pi_1+A_2^{\hTh_2}\Pi_2,\q
\widehat{\dbC}^{\hTh}
=C_1^{\hTh_1}\Pi_1+C_2^{\hTh_2}\Pi_2,\q
\widehat{\dbQ}^{\hTh}
=Q_1^{\hTh_1}\Pi_1+Q_2^{\hTh_2}\Pi_2.
$$
For any $s\in[0,T)$ and
$(\xi,v(\cdot))\in
L^2_{\cF_s}(\O;\dbR^n)\times\sU[s,T]$, set
$$
\mathcal X_i(\cdot):=
\Pi_i[\mathcal X_{\rm h}^{s,\xi,\hTh,v}(\cdot)],
\q v_i(\cdot):=\Pi_i[v(\cdot)],\q
\xi_i:=\Pi_i\xi,\q i=1,2.
$$
By \rf{ol-feedback-homogeneous-test} and the
deterministic nature of the coefficient matrices,
we obtain
$$
\left\{\begin{aligned}
&\mathrm{d}\mathcal X_1(r)=(A_1^{\hTh_1}\mathcal X_1+B_1v_1)\mathrm{d}r
+(C_1^{\hTh_1}\mathcal X_1+C_2^{\hTh_2}\mathcal X_2
+D_1v_1+D_2v_2)\mathrm{d}W(r),\\
&\mathrm{d}\mathcal X_2(r)=(A_2^{\hTh_2}\mathcal X_2+B_2v_2)\mathrm{d}r,\\
&\mathcal X_i(s)=\xi_i,\q i=1,2,
\end{aligned}\right.
$$
where the time arguments on the right-hand side
are suppressed.

Let $(P_1^{\hTh},P_2^{\hTh})$, abbreviated to
$(P_1,P_2)$ in {\rm (i)--(ii)}, be the unique
symmetric absolutely continuous solution to the
following coupled linear Lyapunov equations:
\bel{ob-policy-mf-lyapunov}
\left\{\begin{aligned}
&\dot P_i(r)=-\big(P_i A_i^{\hTh_i}
+(A_i^{\hTh_i})^\top P_i
+(C_i^{\hTh_i})^\top P_1 C_i^{\hTh_i}
+Q_i^{\hTh_i}\big)(r),\q i=1,2,\\
&P_i(T)=G_i,\q i=1,2.
\end{aligned}\right.
\ee
Note that the first equation is linear in $P_1$,
and the second is linear in $P_2$ once $P_1$ is
determined. The existence and uniqueness of bounded
symmetric solutions on $[0,T]$ therefore follow
from the standard theory of linear ODEs.

\ss

We next identify the first component $\dbP^{\hTh}$
of the generalized transposition solution to
$\text{\bf(GOBE)}_{\hTh}$.
Applying It\^o's formula to
$\lan P_1\mathcal X_1,\mathcal X_1\ran
+\lan P_2\mathcal X_2,\mathcal X_2\ran$,
using \rf{ob-policy-mf-lyapunov} and noting that
$\dbE\mathcal X_1=\dbE v_1=0$ while
$\mathcal X_2,v_2$ are deterministic, we obtain
$$
\begin{aligned}
&\dbE\Big[\sum_{i=1}^2\lan G_i\mathcal X_i(T),\mathcal X_i(T)\ran
+\int_s^T\sum_{i=1}^2
\big\lan Q_i^{\hTh_i}\mathcal X_i,\mathcal X_i\big\ran \mathrm{d}r\Big]\\
&=\dbE\Big[\sum_{i=1}^2\lan P_i(s)\xi_i,\xi_i\ran
+\int_s^T\Big(
2\sum_{i=1}^2\big\lan P_iB_iv_i,\mathcal X_i\big\ran
+2\big\lan P_1(C_1^{\hTh_1}\mathcal X_1+C_2^{\hTh_2}\mathcal X_2),
D_1v_1+D_2v_2\big\ran\\
&\qq\qq\qq\qq\qq\qq
+\big\lan P_1(D_1v_1+D_2v_2),
D_1v_1+D_2v_2\big\ran
\Big)\mathrm{d}r\Big].
\end{aligned}
$$

In particular, taking $v(\cdot)=0$ and using
\rf{ob-linear-representation} together with the
orthogonality of $\Pi_1$ and $\Pi_2$, we have
$$
\dbE\lan\dbP^{\hTh}(s)\xi,\xi\ran
=\dbE\sum_{i=1}^2\lan P_i(s)\xi_i,\xi_i\ran
=\dbE\lan(P_1(s)\Pi_1+P_2(s)\Pi_2)\xi,\xi\ran.
$$
Since $s$ and $\xi$ are arbitrary, by the
polarization identity and the common terminal
condition, we obtain
\bel{ob-policy-mf-P-representation}
\dbP^{\hTh}(r)=P_1(r)\Pi_1+P_2(r)\Pi_2,
\q r\in[0,T].
\ee
Consequently, by \rf{ob-mf-diffusion-map-block},
$
\fD(\dbP^{\hTh})=P_1.
$

\ss

We now verify ${\bf(RC)}_{\hTh}$.
By \rf{ob-policy-mf-P-representation} and the
orthogonality of the projections, we have
$$
\dbE\int_s^T
2\sum_{i=1}^2\big\lan P_iB_iv_i,\mathcal X_i\big\ran \mathrm{d}r
=2\dbE\int_s^T
\big\lan(\dbP^{\hTh}\dbB)[v(\cdot)](r),
\mathcal X_{\rm h}^{s,\xi,\hTh,v}(r)\big\ran \mathrm{d}r.
$$
Moreover, noting that
$$
\widehat{\dbC}^{\hTh}
[\mathcal X_{\rm h}^{s,\xi,\hTh,v}(\cdot)]
=C_1^{\hTh_1}\mathcal X_1(\cdot)+C_2^{\hTh_2}\mathcal X_2(\cdot),
\q \dbD[v(\cdot)]
=D_1v_1(\cdot)+D_2v_2(\cdot),
$$
and $\fD(\dbP^{\hTh})=P_1$, the diffusion terms
in the above It\^o identity can be written as
$$
\begin{aligned}
&\dbE\int_s^T\Big(
2\big\lan P_1(C_1^{\hTh_1}\mathcal X_1+C_2^{\hTh_2}\mathcal X_2),
D_1v_1+D_2v_2\big\ran
+\big\lan P_1(D_1v_1+D_2v_2),
D_1v_1+D_2v_2\big\ran\Big)\mathrm{d}r\\
&=\dbE\int_s^T\Big(
2\big\lan
(\fD(\dbP^{\hTh})\widehat{\dbC}^{\hTh})
[\mathcal X_{\rm h}^{s,\xi,\hTh,v}(\cdot)](r),
\dbD[v(\cdot)](r)\big\ran
+\big\lan\fD(\dbP^{\hTh})[\dbD[v(\cdot)]](r),
\dbD[v(\cdot)](r)\big\ran\Big)\mathrm{d}r.
\end{aligned}
$$
On the other hand, applying
\rf{closed-loop-transposition} with the same
test data $(\xi,\dbB[v(\cdot)],\dbD[v(\cdot)])$
in both slots, we obtain
$$
\begin{aligned}
&\dbE\Big[
\big\lan\dbG\mathcal X_{\rm h}^{s,\xi,\hTh,v}(T),
\mathcal X_{\rm h}^{s,\xi,\hTh,v}(T)\big\ran
+\int_s^T
\big\lan\widehat{\dbQ}^{\hTh}
[\mathcal X_{\rm h}^{s,\xi,\hTh,v}(\cdot)](r),
\mathcal X_{\rm h}^{s,\xi,\hTh,v}(r)\big\ran \mathrm{d}r
\Big]\\
&=\dbE\Big[
\lan\dbP^{\hTh}(s)\xi,\xi\ran
+\int_s^T\Big(
2\big\lan(\dbP^{\hTh}\dbB)[v(\cdot)](r),
\mathcal X_{\rm h}^{s,\xi,\hTh,v}(r)\big\ran
+2\big\lan\dbL_s^{\hTh}[\xi,\dbB[v(\cdot)]](r),
\dbD[v(\cdot)](r)\big\ran\\
&\qq\qq\qq\qq\qq\qq
+\big\lan\dbK_s^{\hTh}[\dbD[v(\cdot)]](r),
\dbD[v(\cdot)](r)\big\ran
\Big)\mathrm{d}r\Big].
\end{aligned}
$$
Comparing this identity with the above It\^o identity
and using the representation
\rf{ob-policy-mf-P-representation}, we obtain
$$
\begin{aligned}
&\dbE\int_s^T\Big(
2\big\lan\dbL_s^{\hTh}[\xi,\dbB[v(\cdot)]](r),
\dbD[v(\cdot)](r)\big\ran
+\big\lan\dbK_s^{\hTh}[\dbD[v(\cdot)]](r),
\dbD[v(\cdot)](r)\big\ran\Big)\mathrm{d}r\\
&=\dbE\int_s^T\Big(
2\big\lan
(\fD(\dbP^{\hTh})\widehat{\dbC}^{\hTh})
[\mathcal X_{\rm h}^{s,\xi,\hTh,v}(\cdot)](r),
\dbD[v(\cdot)](r)\big\ran
+\big\lan\fD(\dbP^{\hTh})[\dbD[v(\cdot)]](r),
\dbD[v(\cdot)](r)\big\ran\Big)\mathrm{d}r.
\end{aligned}
$$
Since $(s,\xi,v(\cdot))$ is arbitrary,
\rf{ob-policy-diffusion-compatibility} holds.
Thus, ${\bf(RC)}_{\hTh}$ holds for every
$\hTh\in\mathcal C$.

\ms

{\rm (ii)} We next verify {\bf(PI)}.
Clearly, $0\in\mathcal C$. In view of {\rm (i)},
it remains to show that
$\mathcal I(\mathcal C)\subseteq\mathcal C$.

Fix any $\hTh\in\mathcal C$.
By the nonnegativity of $\dbP^{\hTh}(r)$ and
\rf{ob-policy-mf-P-representation}, for any
$x\in\dbR^n$ and $r\in(0,T]$, we have
$$
\begin{aligned}
0&\les\dbE\lan
\dbP^{\hTh}(r)(W(r)x),W(r)x\ran
=r\lan P_1(r)x,x\ran,\\
0&\les\dbE\lan\dbP^{\hTh}(r)x,x\ran
=\lan P_2(r)x,x\ran.
\end{aligned}
$$
Thus, $P_i(r)\ges0$, $i=1,2$, for every $r\in(0,T]$.
By continuity, the same inequalities hold at $r=0$.

By \rf{Riccati-weights},
\rf{ob-policy-mf-P-representation} and
\rf{ob-mf-diffusion-map-block}, we have
$$
\widetilde{\dbR}(\dbP^{\hTh})
=\sum_{i=1}^2
(R_i+D_i^\top P_1D_i)\Pi_i,\q
\widetilde{\dbS}(\dbP^{\hTh})
=\sum_{i=1}^2
(B_i^\top P_i+D_i^\top P_1C_i+S_i)\Pi_i.
$$
Moreover, by {\bf(H3)} and $P_1\ges0$,
$$
R_i+D_i^\top P_1D_i\ges\d I,\q i=1,2,
\q \hbox{a.e. on }[0,T].
$$
Consequently, by \rf{ob-policy-map},
$$
\mathcal I(\hTh)
=-\widetilde{\dbR}(\dbP^{\hTh})^{-1}
\widetilde{\dbS}(\dbP^{\hTh})
=-\sum_{i=1}^2
(R_i+D_i^\top P_1D_i)^{-1}
(B_i^\top P_i+D_i^\top P_1C_i+S_i)\Pi_i
\in\mathcal C.
$$
Here the last inclusion follows from the boundedness
and deterministic nature of the matrices involved,
together with the uniform positivity of
$R_i+D_i^\top P_1D_i$, $i=1,2$.
Hence, $\mathcal I(\mathcal C)\subseteq\mathcal C$.
This, together with {\rm (i)} and $0\in\mathcal C$,
implies {\bf(PI)}.

The existence and uniqueness of the generalized
transposition solution to $\text{\bf(GOBE)}_{\rm Ric}$
satisfying {\bf(RC)} then follow from
Theorem~\ref{ob-riccati-global}.

\ms
{\rm (iii)} We now identify the resulting
$\text{\bf(GOBE)}_{\rm Ric}$ with the classical
coupled matrix Riccati equations.

Let $(\dbP,\dbL,\dbK)$ be the generalized
transposition solution obtained in {\rm (ii)}, and let
$\{\dbP_k\}_{k\ges0}$ and $\{\hTh_k\}_{k\ges0}$
be the sequences constructed in the proof of
Theorem~\ref{ob-riccati-global}.
By {\rm (i)--(ii)}, $\hTh_k\in\mathcal C$ and
$$
\dbP_k=P_{1,k}\Pi_1+P_{2,k}\Pi_2,\q k\ges0,
$$
with bounded deterministic nonnegative symmetric
matrix functions $P_{i,k}(\cdot)$, $i=1,2$.

We first show that the limit $\dbP$ retains the
mean-field structure. By the orthogonality of
$\Pi_1$ and $\Pi_2$, and by testing on deterministic
processes $f(\cdot)$ and centered processes of the
form $\zeta(\cdot)f(\cdot)$, we have
$$
\|N_1\Pi_1+N_2\Pi_2\|
=\max_{i=1,2}
\mathop{\rm ess\,sup}_{r\in[0,T]}|N_i(r)|_{\rm op},
$$
for any $N_i\in L^\infty(0,T;\mathbb S^n)$, $i=1,2$.
Consequently, the space
$
\big\{
N_1\Pi_1+N_2\Pi_2\mid
N_i\in L^\infty(0,T;\mathbb S^n),\ i=1,2
\big\}
$
is a closed subspace of $\sP[0,T]$.
Since $\dbP_k\longrightarrow\dbP$ in the operator
norm, there exist bounded deterministic symmetric
matrix functions $P_1(\cdot),P_2(\cdot)$ such that
$
\dbP=P_1\Pi_1+P_2\Pi_2.
$
Moreover,
$$
\lim_{k\to\infty}
\mathop{\rm ess\,sup}_{r\in[0,T]}
|P_{i,k}(r)-P_i(r)|_{\rm op}=0,\q i=1,2,
$$
and hence $P_i(r)\ges0$, $i=1,2$, a.e. on $[0,T]$.

\ss

We next derive the equations satisfied by
$(P_1,P_2)$.
By \rf{Riccati-weights} and
\rf{ob-mf-diffusion-map-block}, we have
$$
\begin{aligned}
\widetilde{\dbR}(\dbP)
&=\sum_{i=1}^2
(R_i+D_i^\top P_1D_i)\Pi_i
=\mathcal R_1\Pi_1+\mathcal R_2\Pi_2,\\
\widetilde{\dbS}(\dbP)
&=\sum_{i=1}^2
(B_i^\top P_i+D_i^\top P_1C_i+S_i)\Pi_i
=\mathcal S_1\Pi_1+\mathcal S_2\Pi_2,
\end{aligned}
$$
where $\mathcal R_i$ and $\mathcal S_i$ are defined
in \rf{ob-mf-deterministic-riccati-weights}.
Since $P_1\ges0$ a.e., by {\bf(H3)},
$\mathcal R_i\ges\d I$, $i=1,2$, a.e. on $[0,T]$.
Consequently, by \rf{Riccati-generator},
$$
\BF(\dbP)
=\dbQ-\widetilde{\dbS}(\dbP)^*
\widetilde{\dbR}(\dbP)^{-1}
\widetilde{\dbS}(\dbP)
=\sum_{i=1}^2
(Q_i-\mathcal S_i^\top\mathcal R_i^{-1}
\mathcal S_i)\Pi_i.
$$
Consider the coupled linear matrix ODEs
$$
\left\{\begin{aligned}
&\dot{\widehat P}_i+
\widehat P_iA_i+A_i^\top\widehat P_i
+C_i^\top\widehat P_1C_i
+Q_i-\mathcal S_i^\top\mathcal R_i^{-1}
\mathcal S_i=0,\q i=1,2,\\
&\widehat P_i(T)=G_i,\q i=1,2.
\end{aligned}\right.
$$
Here, $\mathcal R_i$ and $\mathcal S_i$ are regarded
as prescribed bounded matrix functions.
By the same argument as in {\rm (i)}, applied to
the linear {\bf(GOBE)} associated with
$(\dbA,\dbC;\dbG,\BF(\dbP))$, we obtain
$$
\big[\mathcal P_{\dbG}(\BF(\dbP))\big](r)
=\widehat P_1(r)\Pi_1+\widehat P_2(r)\Pi_2,
\q r\in[0,T].
$$
Note that this representation does not require
the nonnegativity of the running operator.

Since $(\dbP,\dbL,\dbK)$ is a generalized
transposition solution to
$\text{\bf(GOBE)}_{\rm Ric}$, we have
$
\dbP=\mathcal P_{\dbG}(\BF(\dbP)).
$
Consequently,
$
P_1\Pi_1+P_2\Pi_2
=\widehat P_1\Pi_1+\widehat P_2\Pi_2
$
as process operators, which, by the above norm
identity, implies
$$
P_i(r)=\widehat P_i(r),\q i=1,2,
\q \hbox{a.e. }r\in[0,T].
$$
Taking the absolutely continuous versions of
$P_i(\cdot)$, $i=1,2$, we conclude that
$$
\dbP(r)=P_1(r)\Pi_1+P_2(r)\Pi_2,\q r\in[0,T],
$$
and that $(P_1,P_2)$ satisfies
\rf{ob-mf-deterministic-riccati}.
Moreover, by continuity, $P_i(r)\ges0$ for every
$r\in[0,T]$, $i=1,2$.

\ss

The uniqueness of the nonnegative symmetric
solution to \rf{ob-mf-deterministic-riccati}
follows from the local Lipschitz continuity of
the Riccati right-hand sides with respect to
$(P_1,P_2)$ on bounded sets where
$\mathcal R_i$ are uniformly positive, together
with the backward Gronwall inequality.

Finally, by Theorem~\ref{closed-loop-explicit},
Problem (OLQ) is closed-loop solvable on $[0,T]$,
with the optimal feedback operator given by
$$
\bar{\hTh}
=-\widetilde{\dbR}(\dbP)^{-1}
\widetilde{\dbS}(\dbP)
=-\mathcal R_1^{-1}\mathcal S_1\Pi_1
-\mathcal R_2^{-1}\mathcal S_2\Pi_2,
$$
which proves \rf{ob-mf-deterministic-feedback}.

\endpf

\medskip
The preceding proposition recovers the classical
coupled matrix Riccati equations and the associated
optimal feedback representation
\cite{Yong 2013,Li-Sun-Yong 2016,Sun 2017}.
Note that, although the value operator is given by
$\dbP=P_1\Pi_1+P_2\Pi_2$, the quadratic variation
terms in both Riccati equations are weighted solely
by $P_1$.
In particular, taking $\fD$ to be the identity
mapping would replace $D_2^\top P_1D_2$ in
$\mathcal R_2$ by $D_2^\top P_2D_2$ and would,
in general, lead to a different Riccati system.

\section{Mean-field LQ control problems with random coefficients}
\label{sec:mf-application}

We now return to Problem (MF-LQ) introduced in
Section~\ref{subsec:motivating-mf-lq} and apply
the preceding results to characterize its open-loop
and closed-loop solvability.

The mean-field terms in \rf{MFSDE} and \rf{MFCOST}
involve finitely many randomly weighted expectations
of the state and control. In particular, for almost
every $s\in[0,T]$, the control weighting operator on
$L^2_{\cF_s}(\O;\dbR^m)$ is a finite-rank perturbation
of multiplication by $R(s)$.
Under suitable positivity conditions, this structure
allows us to express $\dbR^{-1}$ in terms of
finite-dimensional matrix inverses. The resulting
formula yields explicit expressions for the open-loop
optimal control and the feedback stationarity condition.

\subsection{State dynamics and coefficient assumptions}

For $M=A,B,C,D$ in \rf{MFSDE}, define
\bel{expectation-kernel-operators}
\BM[\f(\cdot)](s):=\widehat M(s)\dbE[\widetilde M(s)\f(s)],\q
\dbM[\f(\cdot)](s):=M(s)\f(s)+\BM[\f(\cdot)](s).
\ee
Then \rf{MFSDE} takes the operator form \rf{MFSDE2}.
Set
$$
k_M(s):=\big(\dbE|\widehat M(s)|^2\big)^{\frac12}
\big(\dbE|\widetilde M(s)|^2\big)^{\frac12}.
$$
We impose the following assumption.

\ms

\no{\bf(H4)}
{\rm (i)} The matrix-valued processes $A,B,C,D$ satisfy
$$
A,C\in L^\i_\dbF(\O;L^\i(0,T;\dbR^{n\times n})),\q
B,D\in L^\i_\dbF(\O;L^\i(0,T;\dbR^{n\times m})).
$$

{\rm (ii)} For $M=A,B,C,D$, the processes
$\widehat M$ and $\widetilde M$ are $\dbF$-progressively
measurable, with finite second moments for a.e.
$s\in[0,T]$, and $k_M(\cdot)\in L^\i(0,T)$.

{\rm (iii)} The nonhomogeneous terms satisfy
$
b(\cdot)\in L^2_\dbF(\O;L^1(0,T;\dbR^n)),
$
$
\si(\cdot)\in L^2_\dbF(\O;L^2(0,T;\dbR^n)).
$

\ms

Under {\bf(H4)}, the operators in
\rf{expectation-kernel-operators} are bounded
and time-local. Indeed, by the Cauchy--Schwarz
inequality,
\bel{mf-process-bound}
\begin{aligned}
\dbE\int_t^T|\BM[\f(\cdot)](s)|^2ds
&\les\int_t^T\dbE|\widehat M(s)|^2
\big|\dbE[\widetilde M(s)\f(s)]\big|^2ds\\
&\les\int_t^Tk_M(s)^2\dbE|\f(s)|^2ds
\les\|k_M\|_{L^\i(0,T)}^2
\dbE\int_t^T|\f(s)|^2ds.
\end{aligned}
\ee
Progressive measurability and time-locality follow
directly from \rf{expectation-kernel-operators}.
Moreover, the identity
$$
\begin{aligned}
&\dbE\int_t^T\lan\BM[\f(\cdot)](s),\psi(s)\ran ds
=\int_t^T\lan\dbE[\widetilde M(s)\f(s)],
\dbE[\widehat M(s)^\top\psi(s)]\ran ds\\
&=\dbE\int_t^T\lan\f(s),
\widetilde M(s)^\top\dbE[\widehat M(s)^\top\psi(s)]\ran ds
\end{aligned}
$$
yields
\bel{mf-kernel-adjoint}
\BM^*[\psi(\cdot)](s)
=\widetilde M(s)^\top\dbE[\widehat M(s)^\top\psi(s)],
\ee
and hence
\begin{equation*}
\dbM^*[\psi(\cdot)](s)
=M(s)^\top\psi(s)
+\widetilde M(s)^\top\dbE[\widehat M(s)^\top\psi(s)].
\end{equation*}
In particular,
$$
\|\dbM^*\|=\|\dbM\|
\les\|M\|_{L^\i}+\|k_M\|_{L^\i(0,T)}.
$$
Thus, {\bf(H4)} ensures {\bf(H1)}, {\bf(H2)}(i),
and the conditions on $b(\cdot)$ and $\si(\cdot)$
in {\bf(H2)}(iii).
By Proposition~\ref{state-wellposed} and
\rf{controlled-state-estimate}, for every admissible
initial pair and control, the state equation
\rf{MFSDE} admits a unique solution in
$L^2_\dbF(\O;C([t,T];\dbR^n))$.

\medskip

\subsection{Cost functional and weighting assumptions}

For terminal factors $(\widehat M,\widetilde M)$, define
\bel{mf-terminal-kernel-operator}
\BM\xi:=\widehat M\dbE[\widetilde M\xi],\q
k_M:=\big(\dbE|\widehat M|^2\big)^{\frac12}
\big(\dbE|\widetilde M|^2\big)^{\frac12}.
\ee
Similarly to \rf{mf-kernel-adjoint}, we have
\begin{equation*}
\BM^*\eta=\widetilde M^\top\dbE[\widehat M^\top\eta].
\end{equation*}
To express the quadratic terms in \rf{MFCOST} in
bilinear form, let $\eta_1,\eta_2$ be terminal random
variables and $(X_i(\cdot),u_i(\cdot))$, $i=1,2$,
be state--control pairs. Define
\bel{expectation-terminal-pairing}
\begin{aligned}
\mathcal G_T(\eta_1,\eta_2)
:={}&\lan G\eta_1,\eta_2\ran
+\lan\eta_1,\widehat G_1\dbE[\widetilde G_1\eta_2]\ran
+\lan\widehat G_1\dbE[\widetilde G_1\eta_1],\eta_2\ran
+\lan G_2\widehat G_2\dbE[\widetilde G_2\eta_1],
\widehat G_2\dbE[\widetilde G_2\eta_2]\ran,
\end{aligned}
\ee
and
\bel{expectation-running-pairing}
\begin{aligned}
&\mathcal W(X_1,u_1;X_2,u_2)(s)\\
&:=\lan QX_1,X_2\ran
+\lan Q_1X_1,\widehat Q_1\dbE[\widetilde Q_1X_2]\ran
+\lan\widehat Q_1\dbE[\widetilde Q_1X_1],Q_1X_2\ran
+\lan Q_2\widehat Q_2\dbE[\widetilde Q_2X_1],
\widehat Q_2\dbE[\widetilde Q_2X_2]\ran\\
&\q +\sum_{\substack{i,j=1\\i\ne j}}^2
\Big(
\lan SX_i,u_j\ran
+\lan S_1\widehat S_1\dbE[\widetilde S_1X_i],u_j\ran
+\lan S_2X_i,\widehat S_2\dbE[\widetilde S_2u_j]\ran
+\lan S_3\widehat S_3\dbE[\widetilde S_3X_i],
\widehat S_4\dbE[\widetilde S_4u_j]\ran
\Big)\\
&\q +\lan Ru_1,u_2\ran
+\lan R_1u_1,\widehat R_1\dbE[\widetilde R_1u_2]\ran
+\lan\widehat R_1\dbE[\widetilde R_1u_1],R_1u_2\ran
+\lan R_2\widehat R_2\dbE[\widetilde R_2u_1],
\widehat R_2\dbE[\widetilde R_2u_2]\ran.
\end{aligned}
\ee
Here the time argument $s$ is suppressed on the
right-hand side of \rf{expectation-running-pairing}.
Evaluating \rf{expectation-terminal-pairing} and
\rf{expectation-running-pairing} on the diagonal,
we can write the cost functional \rf{MFCOST} as
\bel{expectation-cost}
\begin{aligned}
&J(t,\xi;u(\cdot))
={1\over2}\dbE\Big[
\mathcal G_T(X(T),X(T))
+2\lan g,X(T)\ran
+2\lan g_1,\widehat g_1\dbE[\widetilde g_1 X(T)]\ran\\
&\qq\q+\int_t^T\Big(
\mathcal W(X,u;X,u)(s)
+2\big\lan q,X\big\ran
+2\big\lan q_1,\widehat q_1\dbE[\widetilde q_1X]\big\ran
+2\big\lan r,u\big\ran
+2\big\lan r_1,\widehat r_1\dbE[\widetilde r_1u]\big\ran
\Big)ds
\Big].
\end{aligned}
\ee

Let $\BG_1,\BG_2,\Bg_1$ be the terminal operators
defined by \rf{mf-terminal-kernel-operator}, and
$\BQ_i,\BR_i$ ($i=1,2$), $\BS_j$ ($j=1,\ldots,4$),
$\Bq_1,\Br_1$ the running operators defined by
\rf{expectation-kernel-operators}.
Set
\bel{mf-cost-operators}
\begin{aligned}
&\dbG:=G+\BG_1+\BG_1^*+\BG_2^*G_2\BG_2,\q
\mathbbm{g}:=g+\Bg_1^*g_1,\\
&\dbQ:=Q+Q_1^\top\BQ_1+\BQ_1^*Q_1
+\BQ_2^*Q_2\BQ_2,\q
\dbS:=S+S_1\BS_1+\BS_2^*S_2+\BS_4^*S_3\BS_3,\\
&\dbR:=R+R_1^\top\BR_1+\BR_1^*R_1
+\BR_2^*R_2\BR_2,\q
\mathbbm{q}(\cdot):=q(\cdot)+\Bq_1^*[q_1(\cdot)],\q
\mathbbm{r}(\cdot):=r(\cdot)+\Br_1^*[r_1(\cdot)].
\end{aligned}
\ee
We impose the following assumption on the weighting
matrices and vectors in \rf{MFCOST}.

\ms

\no{\bf(H5)}
{\rm (i)} The terminal matrices and vectors satisfy
$
G,G_2\in L^\i_{\cF_T}(\O;\dbS^n),$
$g,g_1\in L^2_{\cF_T}(\O;\dbR^n).
$

{\rm (ii)} For $M=G_1,G_2,g_1$, the terminal factors
$\widehat M,\widetilde M$ are $\cF_T$-measurable and
square-integrable.

{\rm (iii)} The running matrices and vectors satisfy
$$
\begin{aligned}
&Q,Q_2\in L^\i_\dbF(\O;L^\i(0,T;\dbS^n)),\q
Q_1\in L^\i_\dbF(\O;L^\i(0,T;\dbR^{n\times n})),\\
&R,R_2\in L^\i_\dbF(\O;L^\i(0,T;\dbS^m)),\q
R_1\in L^\i_\dbF(\O;L^\i(0,T;\dbR^{m\times m})),\\
&S,S_i\in L^\i_\dbF(\O;L^\i(0,T;\dbR^{m\times n})),
\q i=1,2,3,\\
&q,q_1\in L^2_\dbF(\O;L^2(0,T;\dbR^n)),\q
r,r_1\in L^2_\dbF(\O;L^2(0,T;\dbR^m)).
\end{aligned}
$$

{\rm (iv)} For $M=Q_1,Q_2,R_1,R_2,S_1,S_2,S_3,S_4,q_1,r_1$,
the running factors $(\widehat M,\widetilde M)$ satisfy
the conditions in {\bf(H4)}(ii).

\ms

By \rf{mf-process-bound} and its terminal analogue,
$$
\|\BM\|\les\|k_M\|_{L^\i(0,T)}\quad\hbox{and}\quad
\|\BM\|\les k_M,
$$
for the running and terminal operators, respectively.
Thus, under {\bf(H5)}, the operators in
\rf{mf-cost-operators} are bounded, with
$\dbG,\dbQ,\dbR$ being self-adjoint and
$\dbQ,\dbS,\dbR$ being time-local. In particular,
\begin{equation*}
\dbS^*
=S^\top+\BS_1^*S_1^\top+S_2^\top\BS_2
+\BS_3^*S_3^\top\BS_4.
\end{equation*}
Moreover, by the boundedness of the expectation-type
operators and their adjoints,
$\mathbbm{g},\mathbbm{q}(\cdot),\mathbbm{r}(\cdot)$
belong to the corresponding $L^2$ spaces.
 Together with {\bf(H4)}(iii), these estimates
give {\bf(H2)}(ii)--(iii).

By the adjoint relations and \rf{mf-cost-operators},
$
\dbE[\mathcal G_T(\eta_1,\eta_2)]
=\dbE\lan\dbG\eta_1,\eta_2\ran,
$
and
\begin{equation*}
\dbE\int_t^T
\mathcal W(X_1,u_1;X_2,u_2)(s)ds
=\dbE\int_t^T\Big(
\big\lan\dbQ[X_1],X_2\big\ran
+\big\lan\dbS[X_1],u_2\big\ran
+\big\lan\dbS[X_2],u_1\big\ran
+\big\lan\dbR[u_1],u_2\big\ran
\Big)ds.
\end{equation*}
Similarly,
$$
\begin{aligned}
&\dbE\big[\lan g,\eta\ran+\lan g_1,\Bg_1\eta\ran\big]
=\dbE\lan\mathbbm{g},\eta\ran,\\
&\dbE\int_t^T\big(
\lan q,X\ran+\lan q_1,\Bq_1[X]\ran
+\lan r,u\ran+\lan r_1,\Br_1[u]\ran\big)ds
=\dbE\int_t^T\big(
\lan\mathbbm{q},X\ran+\lan\mathbbm{r},u\ran\big)ds.
\end{aligned}
$$
Applying these identities to \rf{expectation-cost},
we obtain the operator representation
\rf{operator-cost}.

With the above operator representations, Problem
(MF-LQ) introduced in Section~1 is a particular case
of Problem (OLQ). Its open-loop and closed-loop
solvability are understood in the sense of
Definitions~\ref{open-loop} and \ref{closed-loop},
respectively.

\begin{remark}\label{rem:radon-mean-field}\rm
The expectation-type operator $\BM$ in
\rf{expectation-kernel-operators} can be generalized
by integrating a family of weighted expectations
against a nonnegative Radon measure $\m$ on a
compact interval $[\a,\b]$. For example, consider
\bel{Radon-kernel-operator}
\mathcal K_{\m}[\f(\cdot)](s)
:=\int_\a^\b
\widehat M(s,\theta)
\dbE[\widetilde M(s,\theta)\f(s)]\m(\mathrm{d}\theta).
\ee
For simplicity, take $\widehat M$ and $\widetilde M$
to be bounded and measurable with respect to the
product of the $\dbF$-progressive $\sigma$-field
and $\cB([\a,\b])$.
Each $\theta$ indexes a population statistic
$\dbE[\widetilde M(s,\theta)\f(s)]$, whose contribution
is weighted by $\widehat M(s,\theta)$. Since $\m([\a,\b])<\infty$, the Cauchy--Schwarz inequality
and Fubini's theorem give a bounded time-local operator.
Applying \rf{mf-kernel-adjoint} under the integral gives
its Hilbert space adjoint
$$
\mathcal K_{\m}^*[\psi(\cdot)](s)
=\int_\a^\b\widetilde M(s,\theta)^\top
\dbE[\widehat M(s,\theta)^\top\psi(s)]\,\m(\mathrm{d}\theta).
$$

A unit Dirac measure gives a single expectation-type
term, and a finitely supported measure gives a finite
sum of such terms. When $\m$ has infinite support,
the nonlocal operator at a fixed time need not have
finite rank. The matrix inversion formula in the
next subsection relies on this finite-rank property.
\end{remark}

\subsection{Positivity and inversion of the control weight}

 We impose the following positivity conditions on
the original matrix coefficients.
For the running operators, set $K_M:=\|k_M(\cdot)\|_{L^\i(0,T)}$,
and for the terminal operators, set $K_M:=k_M$.
Denote by $H^-$ the negative part of a symmetric
matrix $H$. Define
\begin{equation*}
\begin{aligned}
\gamma_G
&:=2K_{G_1}+\|G_2^-\|_{L^\i}K_{G_2}^2,\\
\gamma_Q
&:=2\|Q_1\|_{L^\i}K_{Q_1}
+\|Q_2^-\|_{L^\i}K_{Q_2}^2,\\
\gamma_R
&:=2\|R_1\|_{L^\i}K_{R_1}
+\|R_2^-\|_{L^\i}K_{R_2}^2,\\
\gamma_S
&:=\|S_1\|_{L^\i}K_{S_1}
+\|S_2\|_{L^\i}K_{S_2}
+\|S_3\|_{L^\i}K_{S_3}K_{S_4}.
\end{aligned}
\end{equation*}

\ms

\no{\bf(H6)}
There exist constants $\delta>0$ and $\lambda>0$ such that
\bel{mf-matrix-positivity}
\begin{aligned}
&G\ges\gamma_G I_n,\q R(s)\ges(\gamma_R+\delta)I_m,\\
&\begin{pmatrix}
Q(s)&S(s)^\top\\
S(s)&R(s)
\end{pmatrix}
\ges
\begin{pmatrix}
(\gamma_Q+\lambda\gamma_S)I_n&0\\
0&(\gamma_R+\lambda^{-1}\gamma_S)I_m
\end{pmatrix},
\end{aligned}
\ee
where the terminal inequality holds a.s. and the running
inequalities hold $ds\otimes d{\MFrev\Prob}$-a.e.

\ms

\bp{mf-positive-weights}\sl
  Under {\bf(H4)--(H6)}, the induced operator
problem satisfies {\bf(H1)--(H3)}.
\ep

\it Proof. \rm
 As shown in the preceding two subsections,
{\bf(H4)--(H5)} imply {\bf(H1)--(H2)}.
It remains to verify {\bf(H3)}.
By \rf{mf-cost-operators} and the preceding bounds,
$$
\dbG-G\ges-\gamma_G I_n,\q
\dbQ-Q\ges-\gamma_Q I_n,\q
\dbR-R\ges-\gamma_R I_m,\q
\|\dbS-S\|\les\gamma_S.
$$
In particular, {\bf(H6)} yields
$
\dbG\ges0,$ $ \dbR\ges\delta I_m.
$
By Young's inequality, for any state and control
processes in the corresponding $L^2$ spaces,
$$
2\dbE\int_0^T\lan(\dbS-S)[X(\cdot)](s),u(s)\ran ds
\ges-\gamma_S\dbE\int_0^T
\big(\lambda|X(s)|^2+\lambda^{-1}|u(s)|^2\big)ds.
$$
Consequently, by \rf{mf-matrix-positivity},
$$
\begin{aligned}
\begin{pmatrix}\dbQ&\dbS^*\\\dbS&\dbR\end{pmatrix}
&\ges\begin{pmatrix}Q&S^\top\\S&R\end{pmatrix}
-\begin{pmatrix}
(\gamma_Q+\lambda\gamma_S)I_n&0\\
0&(\gamma_R+\lambda^{-1}\gamma_S)I_m
\end{pmatrix}\ges0.
\end{aligned}
$$
Since $\dbR\ges\delta I_m$, the Schur complement gives
$\dbQ-\dbS^*\dbR^{-1}\dbS\ges0$.

\endpf

\medskip

\no{\it Explicit representation of the inverse control
weighting operator.}
By \rf{mf-cost-operators},
\rf{expectation-kernel-operators} and
\rf{mf-kernel-adjoint}, we have
\bel{expectation-control-weight}
\dbR[u]
= Ru
+R_1^\top\widehat R_1\dbE[\widetilde R_1u]
+\widetilde R_1^\top
\dbE[\widehat R_1^\top R_1u]
+\widetilde R_2^\top
\dbE[\widehat R_2^\top R_2\widehat R_2]
\dbE[\widetilde R_2u].
\ee
Introduce
$$
F_R:=
\begin{pmatrix}
\widetilde R_1^\top&
R_1^\top\widehat R_1&
\widetilde R_2^\top
\end{pmatrix},
\q
\Lambda_R:=
\begin{pmatrix}
0&I&0\\
I&0&0\\
0&0&\dbE[\widehat R_2^\top R_2\widehat R_2]
\end{pmatrix},
$$
where the identity and zero matrices are of
compatible dimensions. Then
\rf{expectation-control-weight} becomes
\bel{expectation-control-weight-factorization}
\dbR[u]=Ru+F_R\Lambda_R\dbE[F_R^\top u].
\ee
  Under {\bf(H6)}, the matrix $R(s)$ is uniformly
positive. The factorization \rf{expectation-control-weight-factorization}
then reduces the inversion of $\dbR$ to a
finite-dimensional problem at almost every time.

\bp{expectation-inverse-R}\sl
Suppose that {\bf(H4)--(H6)} hold.
Let $d$ be the number of columns of $F_R$ and set
$
M_R(s):=\dbE[F_R(s)^\top R(s)^{-1}F_R(s)].
$
Then $I_d+M_R(s)\Lambda_R(s)$ is invertible
for a.e. $s\in[0,T]$. Moreover, for every
$t\in[0,T)$ and $\f(\cdot)\in\sU[t,T]$,
\bel{expectation-inverse-R-formula}
\begin{aligned}
\dbR^{-1}[\f(\cdot)](s)
={}&R(s)^{-1}\f(s)-R(s)^{-1}F_R(s)\Lambda_R(s)
\big(I_d+M_R(s)\Lambda_R(s)\big)^{-1}
\dbE[F_R(s)^\top R(s)^{-1}\f(s)]
\end{aligned}
\ee
for a.e. $s\in[t,T]$.
\ep

{\it Proof.}
For a.e. $s\in[0,T]$, define an operator on
$L^2_{\cF_s}(\O;\dbR^m)$ by
$$
\mathcal R_s\xi
:=R(s)\xi+F_R(s)\Lambda_R(s)\dbE[F_R(s)^\top\xi].
$$
 By {\bf(H5)}, $\mathcal R_s$ is bounded and
self-adjoint. Applying the Cauchy--Schwarz inequality
to the weighted expectations in \rf{expectation-control-weight}
at time $s$ and using {\bf(H6)}, we obtain
$$
\dbE\lan\mathcal R_s\xi,\xi\ran
\ges\dbE\lan R(s)\xi,\xi\ran-\gamma_R\dbE|\xi|^2
\ges\delta\dbE|\xi|^2,
\q \forall\xi\in L^2_{\cF_s}(\O;\dbR^m).
$$
Fix such an $s$ and suppress the time argument.

Now suppose that $(I_d+M_R\Lambda_R)z=0$
for some $z\in\dbR^d$. Set
$v_z:=R^{-1}F_R\Lambda_R z$.
Then $v_z\in L^2_{\cF_s}(\O;\dbR^m)$ and
$$
\dbE[F_R^\top v_z]=M_R\Lambda_R z=-z,\q
\mathcal R_s v_z=Rv_z+F_R\Lambda_R\dbE[F_R^\top v_z]=0.
$$
The lower bound for $\mathcal R_s$ gives $v_z=0$,
and hence $z=0$. Thus $I_d+M_R\Lambda_R$ is invertible.

 By Proposition~\ref{mf-positive-weights}, $\dbR$
has a bounded inverse on $\sU[t,T]$ with
$\|\dbR^{-1}\|\les\delta^{-1}$.
For $\f(\cdot)\in\sU[t,T]$, let
$u(\cdot):=\dbR^{-1}[\f(\cdot)]$.
For a.e. $s\in[t,T]$, suppressing the time argument,
we have
$$
u=R^{-1}\f-R^{-1}F_R\Lambda_R\dbE[F_R^\top u].
$$
Multiplying by $F_R^\top$ and taking expectations yields
$$
(I_d+M_R\Lambda_R)\dbE[F_R^\top u]
=\dbE[F_R^\top R^{-1}\f].
$$
Solving for $\dbE[F_R^\top u]$ and substituting
the result into the expression for $u$ gives
\rf{expectation-inverse-R-formula}.

\endpf

 \subsection{Open-loop and closed-loop solvability}

For later use, define
\bel{expectation-stationary-term}
\begin{aligned}
&\mathcal H(X,Y,Z)
:=\dbB^*[Y]+\dbD^*[Z]+\dbS[X]\\
&=B^\top Y+\widetilde B^\top
\dbE[\widehat B^\top Y]
+D^\top Z+\widetilde D^\top
\dbE[\widehat D^\top Z]\\
&\qq+SX+S_1\widehat S_1\dbE[\widetilde S_1X]
+\widetilde S_2^\top
\dbE[\widehat S_2^\top S_2X]
+\widetilde S_4^\top
\dbE[\widehat S_4^\top S_3\widehat S_3]
\dbE[\widetilde S_3X].
\end{aligned}
\ee
%

\ss

\no{\it Open-loop solvability.}
We first specialize the open-loop optimality system
in Theorem~\ref{open-loop-FBSDE} to the present
mean-field model.

\bp{expectation-open-loop-control}\sl
\label{mf-open-loop-existence}
Let {\bf(H4)--(H6)} hold.
Then for any $t\in[0,T]$ and
$\xi\in L^2_{\cF_t}(\O;\dbR^n)$, the following optimality
system
\bel{expectation-open-loop-system}
\left\{\begin{aligned}
&d\bar X(s)
=\big(
A\bar X+\widehat A\dbE[\widetilde A\bar X]
+B\bar u+\widehat B\dbE[\widetilde B\bar u]+b
\big)ds\\
&\qq\qq+\big(
C\bar X+\widehat C\dbE[\widetilde C\bar X]
+D\bar u+\widehat D\dbE[\widetilde D\bar u]+\si
\big)dW(s),\\
&d\bar Y(s)
=-\Big(
A^\top\bar Y
+\widetilde A^\top\dbE[\widehat A^\top\bar Y]
+C^\top\bar Z
+\widetilde C^\top\dbE[\widehat C^\top\bar Z]
+Q\bar X
+Q_1^\top\widehat Q_1\dbE[\widetilde Q_1\bar X]
+\widetilde Q_1^\top
\dbE[\widehat Q_1^\top Q_1\bar X]\\
&\qq\qq
+\widetilde Q_2^\top
\dbE[\widehat Q_2^\top Q_2\widehat Q_2]
\dbE[\widetilde Q_2\bar X]
+S^\top\bar u
+\widetilde S_1^\top
\dbE[\widehat S_1^\top S_1^\top\bar u]
+S_2^\top\widehat S_2
\dbE[\widetilde S_2\bar u]\\
&\qq\qq
+\widetilde S_3^\top
\dbE[\widehat S_3^\top S_3^\top\widehat S_4]
\dbE[\widetilde S_4\bar u]
+q+\widetilde q_1^\top
\dbE[\widehat q_1^\top q_1]
\Big)ds+\bar Z(s)dW(s),\\
&\bar X(t)=\xi,\\
&\bar Y(T)=G\bar X(T)
+\widehat G_1\dbE[\widetilde G_1\bar X(T)]
+\widetilde G_1^\top
\dbE[\widehat G_1^\top\bar X(T)]
+\widetilde G_2^\top
\dbE[\widehat G_2^\top G_2\widehat G_2]
\dbE[\widetilde G_2\bar X(T)]\\
&\qq\qq
+g+\widetilde g_1^\top
\dbE[\widehat g_1^\top g_1],\\
&0=R\bar u
+F_R\Lambda_R\dbE[F_R^\top\bar u]
+\mathcal H(\bar X,\bar Y,\bar Z)
+r+\widetilde r_1^\top
\dbE[\widehat r_1^\top r_1],
\end{aligned}\right.
\ee
 admits a unique adapted solution
$
(\bar X(\cdot),\bar Y(\cdot),\bar Z(\cdot),\bar u(\cdot))
\in\big[L^2_\dbF(\O;C([t,T];\dbR^n))\big]^2
\times L^2_\dbF(\O;L^2(t,T;\dbR^n))\times\sU[t,T].
$
Moreover, $\bar u(\cdot)$ is the unique open-loop
optimal control of Problem (MF-LQ) at $(t,\xi)$ and
satisfies
\bel{mf-open-loop-control}
\bar u(\cdot)=-\dbR^{-1}[\mathcal H_0(\cdot)],\q
\mathcal H_0:=\mathcal H(\bar X,\bar Y,\bar Z)+r+\widetilde r_1^\top
\dbE[\widehat r_1^\top r_1].
\ee
 Substituting \rf{expectation-inverse-R-formula} into
\rf{mf-open-loop-control} gives, with $d$ as in
Proposition~\ref{expectation-inverse-R},
\bel{expectation-optimal-control}
\begin{aligned}
\bar u
={}&-R^{-1}\mathcal H_0+R^{-1}F_R\Lambda_R
(I_d+M_R\Lambda_R)^{-1}
\dbE[F_R^\top R^{-1}\mathcal H_0].
\end{aligned}
\ee
\ep

\it Proof. \rm\
Substituting the expectation-type operators and their
adjoints into \rf{FBSDE}--\rf{stationary} yields
\rf{expectation-open-loop-system}.
 Propositions~\ref{mf-positive-weights} and
\ref{convex} give the uniform convexity of
$J^0(t;\cdot)$.
Hence, by Proposition~\ref{open-loop-existence},
Theorem~\ref{open-loop-FBSDE}, and the well-posedness
of the state and adjoint equations,
\rf{expectation-open-loop-system} admits a unique solution,
with $\bar u(\cdot)$ being the unique open-loop optimal control.
  Applying \rf{expectation-inverse-R-formula}
to \rf{mf-open-loop-control} gives
\rf{expectation-optimal-control}.

\endpf

\medskip

\no{\it Characterization of closed-loop solvability.}
Fix $t\in[0,T)$ and $\hTh\in\ThSpace[t,T]$.
For any $s\in[t,T)$ and test data
$(\xi_i,a_i(\cdot),c_i(\cdot))$, $i=1,2$, as in
\rf{closed-loop-test}, the test equations become
\bel{expectation-closed-loop-test}
\left\{\begin{aligned}
&d\mathcal X_i(r)
=\big(
A\mathcal X_i+\widehat A\dbE[\widetilde A\mathcal X_i]
+Bu_i+\widehat B\dbE[\widetilde Bu_i]+a_i
\big)dr\\
&\qq+\big(
C\mathcal X_i+\widehat C\dbE[\widetilde C\mathcal X_i]
+Du_i+\widehat D\dbE[\widetilde Du_i]+c_i
\big)dW(r),\\
&\mathcal X_i(s)=\xi_i,
\end{aligned}\right.
\ee
where $u_i(\cdot)=\hTh[\mathcal X_i(\cdot)]$,
$i=1,2$, and the time argument is suppressed.
By \rf{mf-cost-operators} and
\rf{closed-loop-coefficients}, the linear
$\text{\bf(GOBE)}_{\hTh}$ takes the form
\bel{mf-closed-loop-transposition}
\left\{\begin{aligned}
&\dbE\Big[
\mathcal G_T(\mathcal X_1(T),\mathcal X_2(T))
+\int_s^T\mathcal W(\mathcal X_1,u_1;\mathcal X_2,u_2)(r)dr
\Big]\\
&=\dbE\Big[
\lan\dbP^{\hTh}(s)\xi_1,\xi_2\ran
+\int_s^T\Big(
\big\lan\dbP^{\hTh}[a_1(\cdot)](r),\mathcal X_2(r)\big\ran
+\big\lan\dbP^{\hTh}[\mathcal X_1(\cdot)](r),a_2(r)\big\ran
\Big)dr\\
&\qquad+\int_s^T\Big(
\big\lan\dbL_s^{\hTh}[\xi_1,a_1(\cdot)](r),
c_2(r)\big\ran
+\big\lan c_1(r),
\dbL_s^{\hTh}[\xi_2,a_2(\cdot)](r)\big\ran
+\big\lan\dbK_s^{\hTh}[c_1(\cdot)](r),
c_2(r)\big\ran
\Big)dr
\Big],\\[2mm]
&\dbP^{\hTh}(T)
=G+\BG_1+\BG_1^*+\BG_2^*G_2\BG_2,
\end{aligned}\right.
\ee
where $\mathcal G_T$ and $\mathcal W$ are defined by
\rf{expectation-terminal-pairing} and
\rf{expectation-running-pairing}, respectively.

Under {{\bf(H4)--(H6)}}, let
$(\dbP^{\hTh},\dbL^{\hTh},\dbK^{\hTh})$
be the unique generalized transposition solution
to \rf{mf-closed-loop-transposition}.
For $s\in[t,T)$ and $\xi\in L^2_{\cF_s}(\O;\dbR^n)$,
let $\widehat{\mathcal X}^{s,\xi}(\cdot)$ denote the
solution to \rf{expectation-closed-loop-test} with
$(\xi_i,a_i(\cdot),c_i(\cdot))=(\xi,0,0)$.
By \rf{ob-homogeneous-adjoint-pair}, the associated
closed-loop adjoint pair is given by
$$
\widehat Y^{s,\xi}(\cdot)
=\dbP^{\hTh}[\widehat{\mathcal X}^{s,\xi}(\cdot)],\q
\widehat Z^{s,\xi}(\cdot)=\dbL_s^{\hTh}[\xi,0].
$$
Set
$
\widehat{\mathcal H}^{s,\xi}
:=\mathcal H(\widehat{\mathcal X}^{s,\xi},
\widehat Y^{s,\xi},\widehat Z^{s,\xi}).
$
By \rf{expectation-stationary-term} and
$\widehat{\dbS}^{\hTh}=\dbS+\dbR\hTh$,
the feedback stationarity condition
\rf{generalized-feedback-stationary} becomes
\bel{mf-closed-loop-stationary}
\dbR\hTh[\widehat{\mathcal X}^{s,\xi}(\cdot)]
+\widehat{\mathcal H}^{s,\xi}=0,\q
\hbox{in }\sU[s,T],\q
\forall s\in[t,T),\ \xi\in L^2_{\cF_s}(\O;\dbR^n).
\ee

\bt{expectation-closed-loop-characterization}\sl
\label{mf-closed-loop-characterization}
Let { \bf(H4)--(H6)} hold and fix $t\in[0,T)$.
Let $(\bar X^0(\cdot),\bar Y^0(\cdot),
\bar Z^0(\cdot),\bar u^0(\cdot))$ be the unique
solution to \rf{expectation-open-loop-system}
at $(t,0)$.
Then the following assertions hold.

\ss

{\rm (i)} Problem (MF-LQ) is closed-loop solvable
on $[t,T]$ if and only if there exists a feedback
operator $\hTh\in\ThSpace[t,T]$ satisfying
\rf{mf-closed-loop-stationary}.
For each $\hTh\in\ThSpace[t,T]$,
\rf{mf-closed-loop-stationary} is equivalent to
\bel{expectation-optimal-feedback}
\begin{aligned}
\hTh[\widehat{\mathcal X}^{s,\xi}]
={}&-R^{-1}\widehat{\mathcal H}^{s,\xi}
+R^{-1}F_R\Lambda_R
(I_d+M_R\Lambda_R)^{-1}
\dbE[F_R^\top R^{-1}\widehat{\mathcal H}^{s,\xi}]
\end{aligned}
\ee
in $\sU[s,T]$ for every $s\in[t,T)$ and
$\xi\in L^2_{\cF_s}(\O;\dbR^n)$, where $d$ is
the number of columns of $F_R$.

\ss

{\rm (ii)} If Problem (MF-LQ) is closed-loop solvable
on $[t,T]$, its closed-loop optimal strategies are
precisely the pairs
\begin{equation*}
\big(\bar{\hTh},\bar u^0(\cdot)
-\bar{\hTh}[\bar X^0(\cdot)]\big),
\end{equation*}
where $\bar{\hTh}$ ranges over all feedback operators
in $\ThSpace[t,T]$ satisfying
\rf{mf-closed-loop-stationary}.

\ss

{\rm (iii)} For any $\bar{\hTh}$ as in {\rm (ii)},
the value function is given by
$$
V(s,\xi)=\frac12\dbE\lan
\dbP^{\bar{\hTh}}(s)(\xi-\bar X^0(s)),
\xi-\bar X^0(s)\ran
+\dbE\lan\bar Y^0(s),\xi-\bar X^0(s)\ran
+J(s,\bar X^0(s);\bar u^0|_{[s,T]})
$$
for every $s\in[t,T)$ and
$\xi\in L^2_{\cF_s}(\O;\dbR^n)$.
\et

{\it Proof.}
 The characterization in {\rm (i)} follows from
Proposition~\ref{mf-positive-weights} and
Theorem~\ref{closed-loop-characterization}.
Applying \rf{expectation-inverse-R-formula} to
$
\hTh[\widehat{\mathcal X}^{s,\xi}]
=-\dbR^{-1}[\widehat{\mathcal H}^{s,\xi}]
$
yields \rf{expectation-optimal-feedback}.
Assertions {\rm (ii)} and {\rm (iii)} follow from
Theorem~\ref{closed-loop-representation}.

\endpf

\ss

Equation \rf{expectation-optimal-feedback} specifies
the action of $\hTh$ along homogeneous closed-loop
trajectories. Since both $\widehat{\mathcal X}^{s,\xi}$
and $\widehat{\mathcal H}^{s,\xi}$ depend on $\hTh$,
the equation remains implicit in $\hTh$.

 \ms

\no{\it Riccati equation and optimal feedback strategies.}
Fix a diffusion-weight mapping $\fD$ satisfying
\rf{ob-diffusion-weight-map} and \rf{ob-diffusion-map-restriction}.
For $t\in[0,T)$, consider a triple $(\dbP,\dbL,\dbK)$
on $[t,T]$ satisfying {\bf(UP)} and the operator and
boundedness requirements of Definition~\ref{ob-generalized-solution}.
Since $\mathcal H(0,0,Z)=\dbD^*[Z]$ by
\rf{expectation-stationary-term}, the effective weighting
operators in \rf{Riccati-weights} take the form
\bel{mf-riccati-weights}
\begin{aligned}
\widetilde{\dbS}(\dbP)[X]
&=\mathcal H\big(X,\dbP[X],
\fD(\dbP)[CX+\widehat C\dbE[\widetilde CX]]\big),\\
\widetilde{\dbR}(\dbP)[u]
&=Ru+F_R\Lambda_R\dbE[F_R^\top u]
+\mathcal H\big(0,0,\fD(\dbP)[Du+\widehat D\dbE[\widetilde Du]]\big),
\end{aligned}
\ee
where we have used \rf{expectation-control-weight-factorization}.

For $s\in[t,T)$ and any two sets of test data
$(\xi_i,a_i(\cdot),c_i(\cdot))$, $i=1,2$, as in \rf{ob-test},
let $\mathcal X_i$ solve
\bel{mf-riccati-test}
\left\{\begin{aligned}
&d\mathcal X_i(r)
 =\big(A\mathcal X_i+\widehat A\dbE[\widetilde A\mathcal X_i]+a_i\big)dr+\big(C\mathcal X_i+\widehat C\dbE[\widetilde C\mathcal X_i]+c_i\big)dW(r),
\q r\in[s,T],\\
&\mathcal X_i(s) =\xi_i.
\end{aligned}\right.
\ee
By \rf{Riccati-generator} and the adjoint relation on the
process spaces, $(\dbP,\dbL,\dbK)$ is a generalized
transposition solution to $\text{\bf(GOBE)}_{\rm Ric}$
on $[t,T]$ if and only if, for every $s\in[t,T)$ and
every pair of tests in \rf{mf-riccati-test},
\bel{mf-riccati-transposition}
\left\{\begin{aligned}
&\dbE\Big[\mathcal G_T(\mathcal X_1(T),\mathcal X_2(T))
+\int_s^T\mathcal W(\mathcal X_1,0;\mathcal X_2,0)(r)dr\Big] -\dbE\int_s^T\big\lan
\big(\widetilde{\dbR}(\dbP)^{-1}\widetilde{\dbS}(\dbP)\big)
[\mathcal X_1](r),\widetilde{\dbS}(\dbP)[\mathcal X_2](r)
\big\ran dr\\
&=\dbE\lan\dbP(s)\xi_1,\xi_2\ran
+\dbE\int_s^T\Big(
\big\lan\dbP[a_1](r),\mathcal X_2(r)\big\ran
+\big\lan\dbP[\mathcal X_1](r),a_2(r)\big\ran\Big)dr\\
&\quad+\dbE\int_s^T\Big(
\big\lan\dbL_s[\xi_1,a_1](r),c_2(r)\big\ran
+\big\lan c_1(r),\dbL_s[\xi_2,a_2](r)\big\ran
+\big\lan\dbK_s[c_1](r),c_2(r)\big\ran\Big)dr,\\[1mm]
&\dbP(T)=G+\BG_1+\BG_1^*+\BG_2^*G_2\BG_2.
\end{aligned}\right.
\ee
Here $\mathcal G_T$ and $\mathcal W$ are given by
\rf{expectation-terminal-pairing} and \rf{expectation-running-pairing}.
Taking $\hTh=0$ in \rf{expectation-closed-loop-test}
gives $u_1=u_2=0$ and hence \rf{mf-riccati-test}.
The control coefficients enter through \rf{mf-riccati-weights}.

\bc{mf-riccati-solvability}\sl
Let  {\bf(H4)--(H6)}  hold.

\ss

{\rm (i)} If \rf{mf-riccati-transposition} admits a generalized
transposition solution on $[t,T]$ satisfying {\bf(RC)}, then
Problem (MF-LQ) is closed-loop solvable on $[t,T]$.
A closed-loop optimal strategy is given by
\bel{mf-riccati-feedback}
\bar{\hTh}[\f]=-\widetilde{\dbR}(\dbP)^{-1}
\big[\mathcal H\big(\f,\dbP[\f],
\fD(\dbP)[C\f+\widehat C\dbE[\widetilde C\f]]\big)\big],\q
\bar v(\cdot)=\bar u^0(\cdot)-\bar{\hTh}[\bar X^0(\cdot)],
\ee
where $\f(\cdot)\in L^2_\dbF(\O;L^2(t,T;\dbR^n))$ is arbitrary
and $(\bar X^0,\bar u^0)$ is the open-loop optimal pair
at $(t,0)$.

\ss

{\rm (ii)} Under {\bf(PI)}, equation \rf{mf-riccati-transposition}
admits a unique generalized transposition solution on $[0,T]$.
This solution satisfies {\bf(RC)}. Consequently,
\rf{mf-riccati-feedback} with $t=0$ defines a closed-loop
optimal strategy whose restriction to every $[t,T]$ remains optimal.
\ec

{\it Proof.}
  Proposition~\ref{mf-positive-weights} ensures that
the hypotheses of the general theory hold.  Since \rf{mf-riccati-transposition} is
\rf{ob-transposition} with $\BF=\BF(\dbP)$,
Theorem~\ref{closed-loop-explicit} gives {\rm (i)}.
Under {\bf(PI)}, Theorem~\ref{ob-riccati-global} yields
the unique global solution by policy iteration and
ensures that it satisfies {\bf(RC)}.
The optimality of the restricted strategy follows from
Corollary~\ref{ob-global-closed-loop-solvability}.

\endpf

\ms

In particular, when $\dbD=0$, condition {\bf(PI)}
holds automatically.
Hence, under  {\bf(H4)--(H6)}  alone,
\rf{mf-riccati-transposition} admits a unique
generalized transposition solution on $[0,T]$,
and Problem (MF-LQ) is closed-loop solvable,
with the optimal feedback operator given by
$$
\bar{\hTh}[\f]
=-\dbR^{-1}[\mathcal H(\f,\dbP[\f],0)],
$$
where $\dbR^{-1}$ is given explicitly by
\rf{expectation-inverse-R-formula}.
This conclusion holds even when the mean-field
terms involve random matrix weights both inside
and outside the expectations, without requiring
a mean--centered decomposition or a particular
conditional filtration structure.

 \section{Conclusion}
\label{sec:conclusion}

In this paper, we have extended the classical
theory of mean-field stochastic LQ control to
problems with randomly weighted interactions
within an operator framework.
As in the classical setting, open-loop solvability
is characterized in terms of the associated FBSDE
and the convexity of the cost functional.
For closed-loop solvability, we have developed
a generalized transposition formulation of the
Lyapunov--Riccati theory, through which necessary
and sufficient conditions for closed-loop solvability
and representations of optimal feedback strategies
are obtained.
Under suitable structural conditions, global
well-posedness in the Riccati case is established
in the sense of generalized transposition solutions
by policy iteration.
For deterministic coefficients, the classical
coupled matrix Riccati equations are recovered.

Two directions for further research arise from
the present work.
The first concerns the extension of the
Lyapunov--Riccati theory to indefinite mean-field
LQ problems by replacing the positivity conditions
in {\bf(H3)} with uniform convexity of the cost
functional in the control.
Of particular interest are the conditions ensuring
the global well-posedness of the generalized
Riccati equation and the corresponding closed-loop
solvability.
The second is motivated by the construction of
$\fD_{\rm mf}$ for mean-field LQ problems with
deterministic coefficients.
A natural question is whether and how suitable
diffusion-weight mappings can be constructed for
randomly weighted mean-field models, and how their
existence depends on the structure of the random
coefficients.

\end{document}